\documentclass[10pt,a4paper]{article}
\newif\ifregularity
\ifdefined\WellPosednessOnly\regularityfalse\else\regularitytrue\fi
\ifdefined\pdfgentounicode
  \IfFileExists{glyphtounicode.tex}{\input{glyphtounicode.tex}\pdfgentounicode=1}{}
\fi
\usepackage{graphicx,latexsym,euscript,makeidx,color,bm}
\usepackage{amsmath,amsfonts,amssymb,amsthm,thmtools,mathtools,mathrsfs}
\usepackage{enumitem,needspace}
\usepackage{hyperref}
\hypersetup{pdfborder={0 0 0},pdfborderstyle={},
  pdfauthor={Qi L\"u, Bowen Ma, Hanxiao Wang, Jiongmin Yong},
  pdftitle={Global Well-Posedness of Fully Nonlinear Equilibrium HJB Equations},
  pdfsubject={Time-inconsistent stochastic optimal control with controlled diffusion},
  pdfkeywords={equilibrium HJB equation, global well-posedness, controlled diffusion, regularity}}

\usepackage{geometry}
\allowdisplaybreaks[4]
\newcommand{\ms}{\medskip}

\newcommand{\no}{\noindent}
\newcommand{\deq}{\triangleq}
\newcommand{\dbE}{\mathbb E}
\newcommand{\dbP}{\mathbb P}

\newtheoremstyle{thry}{}{}{\sl}{}{\bf}{.}{.5em}{}
\theoremstyle{thry}
\newtheorem{theorem}{Theorem}[section]
\newtheorem{proposition}[theorem]{Proposition}
\newtheorem{corollary}[theorem]{Corollary}
\newtheorem{lemma}[theorem]{Lemma}

\theoremstyle{definition}
\newtheorem{definition}[theorem]{Definition}

\theoremstyle{remark}
\newtheorem{remark}[theorem]{Remark}

\newtheoremstyle{dotless}{}{}{\rm}{}{\bf}{}{.5em}{}
\theoremstyle{dotless}
\newtheorem{taggedassumptionx}{}
\newenvironment{taggedassumption}[1]
 {\renewcommand\thetaggedassumptionx{#1}\taggedassumptionx}
 {\endtaggedassumptionx}

\makeatletter

\@addtoreset{equation}{section}

\makeatother

\newcommand{\R}{\mathbb R}
\newcommand{\Ssym}{\mathbb S}
\newcommand{\tr}{\operatorname{tr}}
\newcommand{\diag}{\operatorname{diag}}
\newcommand{\norm}[1]{\left\lVert#1\right\rVert}

\newcommand{\HH}{\mathcal H}
\newcommand{\LL}{\mathcal L}
\newcommand{\BB}{\mathcal B}
\newcommand{\Q}{\mathcal Q}
\newcommand{\D}{{\Delta_T}}
\newcommand{\jett}{\mathfrak j}
\newcommand{\Y}[1]{Y_{#1}}
\newcommand{\X}[1]{X_{#1}}

\begin{document}

\title{\bf Global Well-Posedness of Fully Nonlinear\\ Equilibrium HJB Equations}

\author{
Qi L\"u\thanks{School of Mathematics, Sichuan University, Chengdu 610064, China
                 (Email: {\tt lu@scu.edu.cn}).}
~~~~
Bowen Ma\thanks{School of Mathematical Sciences, Chengdu University of Technology, Chengdu 610059, China
                 (Email: {\tt albertmabowen@gmail.com}).}
~~~~
Hanxiao Wang\thanks{School of Mathematical Sciences, Shenzhen University, Shenzhen,
518060, China (Email: {\tt hxwang@szu.edu.cn}). }
}

\maketitle

\date{}

\no{\bf Abstract.}
This paper is concerned with the equilibrium Hamilton--Jacobi--Bellman equation for a time-inconsistent stochastic optimal control problem in which the control enters the diffusion coefficient.
The running and terminal costs depend on the initial time.
We assume that the data are smooth and bounded and that the diffusion is uniformly elliptic.
For bounded gradients and Hessians, the minimizer of the Hamiltonian is assumed to be unique and Lipschitz continuous in its arguments.
We prove that the equation admits a unique bounded classical solution on any finite time interval and that the solution depends continuously on the data.
The key observation is that, for a fixed strategy and a given initial pair, changing the evaluation time leaves the state process unchanged.
This enables us to estimate the derivative of the cost with respect to the evaluation time and to construct the solution by iterating its diagonal value.
The resulting strategy is Lipschitz continuous in time and state and is the unique local spike equilibrium among H\"older continuous feedback strategies.
\ifregularity
We also obtain sharp estimates for the spatial Hessian of the solution and relate its regularity off the diagonal to the discount function.
\fi

\ms
\no{\bf Key words.} Time-inconsistency, stochastic optimal control, equilibrium HJB equation, controlled diffusion, global well-posedness.

\ms
\no{\bf AMS subject classifications.} 93E20, 35K55, 49L20.

\ms

\section{Introduction}\label{sec:introduction}

Let $(\Omega,\mathcal F,\dbP)$ be a complete probability space equipped with a filtration
$\{\mathcal F_s\}_{s\geq0}$ satisfying the usual conditions, and let $W(\cdot)$ be a $d_W$-dimensional
Brownian motion with respect to this filtration. Let $T>0$ and let $U$ be a nonempty compact subset of $\R^m$.
For any given initial pair $(t,x)\in[0,T)\times\R^n$, consider the following controlled stochastic differential equation
\begin{equation}\label{eq:state}
 \begin{cases}
 dX(s)=b(s,X(s),u(s))\,ds+\sigma(s,X(s),u(s))\,dW(s),&s\in[t,T],\\
 X(t)=x,
 \end{cases}
\end{equation}
where the control $u(\cdot)$ is a progressively measurable process taking values in $U$.
The cost functional is given by
\begin{equation}\label{eq:cost}
 J(t,x;u)=\mathbb E\left[\int_t^Tg(t,s,X(s),u(s))\,ds+h(t,X(T))\right].
\end{equation}
Here $b,\sigma,g$ and $h$ are deterministic functions satisfying the conditions given in Section~\ref{sec:problem}.
Notice that only $g$ and $h$ depend explicitly on the initial time $t$.

To see the effect of this dependence, suppose, for example, that
\begin{equation}\label{eq:discount-cost}
 g(\tau,s,x,u)=\mathcal D(\tau,s)\ell(s,x,u),\qquad h(\tau,x)=\mathcal D(\tau,T)H(x),
\end{equation}
where $\mathcal D$ is smooth on a neighborhood of $\D\deq\{(\tau,s)\mid 0\leq\tau\leq s\leq T\}$ and $\mathcal D(t,t)=1$.
When strictly positive, $\mathcal D$ is called a \emph{discount function}.
It is said to be \emph{stationary} if $\mathcal D(\tau,s)=d(s-\tau)$.
Given a discount function and $\tau<t<s$, the weights assigned at $\tau$ and $t$ to a payment at $s$, relative to one at $t$, are respectively
\[
 \frac{\mathcal D(\tau,s)}{\mathcal D(\tau,t)}
 \qquad\hbox{and}\qquad
 \mathcal D(t,s).
\]
For $d(r)=(1+r)^{-1}$ and $(\tau,t,s)=(0,1,2)$, these two numbers are $2/3$ and $1/2$.
Thus, given the choice between paying $3/5$ at time $1$ and paying $1$ at time $2$, the decision maker at time $0$ prefers the former, whereas the decision maker at time $1$ prefers the latter.

In general, an optimal control for the initial pair $(\tau,\xi)$ need not remain optimal at a later time $t$ along the corresponding optimal state process.
This is the so-called \emph{time-inconsistency} of the optimal control problem.
Following Strotz~\cite{Strotz}, Pollak~\cite{Pollak} and Peleg--Yaari~\cite{PelegYaari}, one may regard the decision makers at different times as players in a game.
Each player chooses a control over a short time interval, taking the strategies of all subsequent players as given.

\subsection{The equilibrium HJB equation}

Let $\Q=[0,T]\times\R^n$.
For a given feedback strategy $v:\Q\to U$, denote by $X(\cdot)=X^{t,x;v}(\cdot)$ the solution of~\eqref{eq:state} with $u(s)=v(s,X(s))$, whenever it is well defined.
For $0\leq\tau\leq t\leq T$, let
\begin{equation}\label{eq:evaluation-cost}
 \Theta^v(\tau,t,x)\deq\dbE\left[\int_t^T g(\tau,s,X(s),v(s,X(s)))\,ds+h(\tau,X(T))\right].
\end{equation}
The two time variables in~\eqref{eq:evaluation-cost} play different roles.
The process $X(\cdot)$ starts from $x$ at time $t$, and the cost incurred over $[t,T]$ is evaluated according to the preference at time $\tau$.
In particular,
\[
 \Theta^v(t,t,x)=J(t,x;v).
\]
We call $\Theta^v$ the evaluation family of $v$.

To make the above game interpretation precise, let $u\oplus_{t+\varepsilon}v$ stand for the control which coincides with $u(\cdot)$ on $[t,t+\varepsilon]$ and follows the strategy $v$ thereafter.
\begin{definition}\label{def:equilibrium}
A deterministic feedback $v:\Q\to U$ is said to be a local spike equilibrium if the closed-loop state equation and those under the above deviations admit unique strong solutions and, for every $(t,x)\in[0,T)\times\R^n$,
\[
 \liminf_{\varepsilon\downarrow0}\ \inf_u
 \frac{J(t,x;u\oplus_{t+\varepsilon}v)-J(t,x;v)}{\varepsilon}\geq0.
\]
Here $0<\varepsilon\leq T-t$ and the infimum is taken over all admissible controls on $[t,t+\varepsilon]$.
\end{definition}

We now recall the equilibrium Hamilton--Jacobi--Bellman (HJB, for short) equation introduced by Yong~\cite{Yong} for Problem~(N).
Let $\Ssym^n$ be the space of real symmetric $n\times n$ matrices. For $(p,P)\in\R^n\times\Ssym^n$, define
\[
 \begin{aligned}
 a(t,x,u)&=\tfrac12\sigma(t,x,u)\sigma(t,x,u)^\top,\\
 \HH(\tau,t,x,u,p,P)&=\tr(a(t,x,u)P)+b(t,x,u)\cdot p+g(\tau,t,x,u),\\
 \chi(t,x,p,P)&\in\arg\min_{u\in U}\HH(t,t,x,u,p,P).
 \end{aligned}
\]
We write $D$ for spatial differentiation, $\jett w=(Dw,D^2w)$ for the spatial jet of $w$, and
\[
 \LL_t^u w=\tr(a(t,x,u)D^2w)+b(t,x,u)\cdot Dw,\qquad
 \LL_t^v w=\LL_t^{v(t,x)}w
\]
for a fixed $u\in U$ and a feedback $v$, respectively. The equilibrium HJB equation reads
\begin{equation}\label{eq:ehjb}
 \left\{\begin{aligned}
 &\Theta_t(\tau,t,x)+\LL_t^{\widehat u}\Theta(\tau,t,x)
           +g(\tau,t,x,\widehat u(t,x))=0, &&0\leq\tau\leq t<T,\\
 &\Theta(\tau,T,x)=h(\tau,x), &&0\leq\tau\leq T,\\
 &\widehat u(t,x)=\chi(t,x,\jett V(t,x)),\quad V(t,x)=\Theta(t,t,x).
 \end{aligned}\right.
\end{equation}
The subscripts $\tau$ and $t$ denote partial derivatives with respect to the first and the second time variables, respectively.
For each fixed $\tau$, we write $\Theta(\tau)=\Theta(\tau,\cdot,\cdot)$.

For a given $\widehat u$, the first two relations in~\eqref{eq:ehjb} constitute a linear parabolic equation for each $\Theta(\tau)$.
The last relation, however, determines $\widehat u(t,x)$ in terms of $DV(t,x)$ and $D^2V(t,x)$.
Consequently, a change in the second-order derivatives on the diagonal may affect the leading coefficients of \emph{all} the equations with $\tau\leq t$.
This is precisely the difficulty caused by the presence of the control in the diffusion coefficient.

\begin{definition}\label{def:solution}
A function $\Theta$ on $\D\times\R^n$ is said to be a bounded classical solution of~\eqref{eq:ehjb} if, for each $\tau<T$, $\Theta(\tau)$ is bounded,
\[
 \Theta(\tau)\in C([\tau,T]\times\R^n)\cap C^{1,2}([\tau,T)\times\R^n),
\]
and~\eqref{eq:ehjb} holds pointwise.
At $t=\tau<T$ we take the right time derivative, and at $(T,T)$ we use $\jett h(T,x)$ in the feedback formula.
\end{definition}

Note that in Definition~\ref{def:solution} no regularity in $\tau$ is required.
Even the bound on $\Theta(\tau)$ is initially allowed to depend on $\tau$.
Under the boundedness conditions below, the maximum principle gives
$\|\Theta\|_\infty\leq\|h\|_\infty+T\|g\|_\infty$.

\subsection{The well-posedness problem}

When $\sigma$ is independent of the control, Yong~\cite{Yong} established the well-posedness of the equilibrium HJB equation.
In this case the term involving $P$ in $\HH$ does not enter the minimization.
For fully nonlinear parabolic equations involving second-order derivatives on the diagonal, Lei--Pun~\cite{LP1,LP2} obtained local well-posedness.
To continue a local solution, one needs a uniform estimate in a higher order H\"older space (see~\cite[Theorem~4.2]{LP2}).
See also~\cite{LP3} for global results in certain stochastic differential games.
For controlled diffusions, Desmettre~\cite{Desmettre} studied the convergence of discrete equilibria in a neighborhood of a given smooth continuous-time equilibrium.

For~\eqref{eq:ehjb}, a direct application of the Schauder estimate to $\Theta(\tau)$ would involve the H\"older norm of $\widehat u$.
By the last relation in~\eqref{eq:ehjb}, to estimate this norm one needs a bound on the H\"older norm of $D^2\Theta(t,t,\cdot)$, which is part of the estimate we are looking for.
This leads to the following question.

\ms
\no\emph{When the control enters the diffusion coefficient, does the equilibrium HJB equation admit a unique bounded classical solution on an arbitrarily prescribed finite time interval?}
\ms

In this paper we give an affirmative answer under Assumptions~\ref{ass:data} and~\ref{ass:selector} below.
We also establish continuous dependence on the data and verify that the resulting feedback is the unique local spike equilibrium in the class of H\"older continuous strategies.
The unique minimizer may lie on the boundary of $U$ and need not be differentiable.
This last point is relevant even for quadratic running costs with box constraints.

\ifregularity
The distinction between $\Theta(\tau,t,x)$ and $V(t,x)$ persists in their regularity.
Although $D^2V$ is Lipschitz continuous in $(t,x)$, the increment of $D^2\Theta(\tau,t,\cdot)$ over a distance $r$ may be of order $r\log(1/r)$ when $\tau<t$.
We determine how this loss depends on the distance to the diagonal and, for~\eqref{eq:discount-cost}, on the relative weights of future payments.
In particular, for a class of constrained problems described in Section~\ref{sec:fixed-analysis}, spatial Lipschitz continuity near the terminal time characterizes exponential discounting among stationary discounts.
\fi

\subsection{Related work and organization of the paper}

Time-inconsistency has been studied in connection with saving and growth~\cite{EL,PhelpsPollak}, economic policy~\cite{KP}, self-control~\cite{Laibson} and portfolio selection~\cite{EMP,EP,MSN}.
Besides nonexponential discounting~\cite{EkelandLazrak06,Karp}, it may arise from a separate dependence on the initial state~\cite{BMZ,HJZ}, nonlinear functions of expectations~\cite{BC,BKM,BM,HJZ,YongMF}, or a forward--backward system~\cite{LuMa,LuMaWang,WYZ}.

Bj\"ork--Khapko--Murgoci~\cite{BKM} established a verification theorem for an extended HJB system.
Equilibrium equations have also been studied for recursive costs~\cite{WYY}, switching systems~\cite{MY}, backward stochastic Volterra integral equations~\cite{WangYong} and forward--backward stochastic differential equations~\cite[Section~2.4]{WYZ}.
Other approaches to the construction of equilibria include a modification of the running cost~\cite{HP}, policy iteration with entropy regularization~\cite{HYZ} and vanishing regularization~\cite{WYZZ}.

For nonexponential discounting, Ekeland--Lazrak~\cite{EL} studied equilibrium policies in a growth model, and Ekeland--Pirvu~\cite{EP} obtained an integral characterization of equilibrium portfolio strategies.
Mbodji--Pirvu~\cite{MP} considered a fixed point problem for a utility-weighted discount rate under power utility.
Mbodji~\cite{Mbodji} used a transformation involving marginal utility for a general utility function.
For the additive cost~\eqref{eq:cost}, our fixed point problem will be formulated in terms of the derivative of the cost with respect to the evaluation time.

The rest of this paper is organized as follows.
In Section~\ref{sec:problem} we state the main theorem and explain the main ideas of its proof.
Section~\ref{sec:reduction} reduces the problem to a fixed point equation.
In Section~\ref{sec:wellposedness} we complete the proof and give a local version of the result.
\ifregularity
In Sections~\ref{sec:endpoint} and~\ref{sec:criterion} we study the regularity of the solution and give a criterion for spatial Lipschitz continuity.
Section~\ref{sec:fixed-analysis} deals with discounted costs near the terminal time.
Examples showing the sharpness of the estimates are given in Section~\ref{sec:example}.
\fi
Some auxiliary results on parabolic equations are collected in Appendix~\ref{sec:scalar}.

\section{The Main Result}\label{sec:problem}

\subsection{Assumptions and notation}

We make the following assumptions on the data and on the minimizer of the Hamiltonian.
\begin{taggedassumption}{(H1)}\label{ass:data}
The functions
\[
 \begin{aligned}
 &(b,\sigma):[0,T]\times\R^n\times U\to\R^n\times\R^{n\times d_W},\\
 &g:\D\times\R^n\times U\to\R,\qquad h:[0,T]\times\R^n\to\R
 \end{aligned}
\]
admit $C_b^\infty$ extensions with $[0,T],\D,U$ replaced by open neighborhoods. For some $0<\lambda\leq\Lambda$,
\[
 \lambda I\leq a(t,x,u)\leq\Lambda I,\qquad (t,x,u)\in\Q\times U.
\]
\end{taggedassumption}

\begin{taggedassumption}{(H2)}\label{ass:selector}
For each $\zeta=(t,x,p,P)\in\Q\times\R^n\times\Ssym^n$, $H_d(\zeta,\cdot)=\HH(t,t,x,\cdot,p,P)$ admits a unique minimizer $\chi(\zeta)$ over $U$.
For any $R>0$, there exists $L_R>0$ such that
\[
 |\chi(\zeta)-\chi(\zeta')|
 \leq L_R\bigl(|t-t'|+|x-x'|+|p-p'|+|P-P'|\bigr)
\]
whenever $|p|+|P|,|p'|+|P'|\leq R$.
\end{taggedassumption}

For a function $w=w(t,x)$, we shall use the usual parabolic H\"older spaces. More precisely,
for a closed interval $I\subset[0,T]$ of positive length and $0<\eta<1$, let
\[
 \Y\eta(I)=C_b^{\eta/2,\eta}(I\times\R^n),\qquad
 \X\eta(I)=C_b^{1+\eta/2,2+\eta}(I\times\R^n).
\]
We omit $I$ when $I=[0,T]$. For a family of functions $F(\tau)=F(\tau,\cdot,\cdot)$, put
\[
 \|F\|_{\mathfrak X_\eta}\deq\sup_{0\leq\tau<T}\|F(\tau)\|_{\X\eta([\tau,T])}.
\]
We say that $F$ has \emph{continuous parabolic jets} if $F,DF,D^2F$ and $F_t$ extend continuously to $\D\times\R^n$.
At the endpoints, the time derivatives are understood in the one-sided sense.
Local convergence in the above spaces means convergence with $\R^n$ replaced by each closed ball $\overline B_R$.
In $\mathfrak X_\eta$ the convergence is still uniform in $\tau$.

Whenever the derivatives exist, we write $Z_j(\tau,t,x)=\partial_\tau^j\Theta(\tau,t,x)$, $j\geq0$.
In particular, $Z_0=\Theta$.
Besides the diagonal value $V(t,x)=\Theta(t,t,x)$, we shall make frequent use of the function
\[
 q(t,x)=Z_1(t,t,x)=\lim_{\varepsilon\downarrow0}
 \frac{V(t,x)-\Theta(t-\varepsilon,t,x)}{\varepsilon},\qquad 0<t\leq T .
\]
At $t=0$ we use the continuous extension. Notice that in this difference quotient the starting pair $(t,x)$ remains unchanged.

\Needspace{10\baselineskip}

\subsection{Global well-posedness}\label{sec:main}

We now state the main result of this paper.

\begin{theorem}\label{thm:main}
Suppose that Assumptions~\ref{ass:data} and~\ref{ass:selector} are satisfied.
Then the following assertions hold for any finite time horizon $T>0$.
\begin{enumerate}[label=(\roman*),leftmargin=2em]
\item \emph{Existence, uniqueness and regularity.}
The equilibrium HJB equation~\eqref{eq:ehjb} admits a unique bounded classical solution $\Theta$ in the sense of Definition~\ref{def:solution}.
For every integer $j\geq0$, $Z_j$ exists and has continuous parabolic jets.
Moreover, for any $0<\gamma<1$,
\begin{equation}\label{eq:target-bound}
 \|V\|_{\X\gamma}+\|DV\|_{\X\gamma}+\|q\|_{\X\gamma}
       +\|Z_j\|_{\mathfrak X_\gamma}\leq C_{T,j,\gamma}.
\end{equation}
\item \emph{Equilibrium strategy.}
The functions $D^2V$ and $\widehat u$ are jointly Lipschitz continuous in $(t,x)$.
The closed-loop state equation admits a unique strong solution, and $\Theta=\Theta^{\widehat u}$.
Among the feedback strategies belonging to $\Y\eta$ for some $0<\eta<1$, $\widehat u$ is the unique local spike equilibrium of Definition~\ref{def:equilibrium}.
In fact, for every admissible control $u(\cdot)$,
\begin{equation}\label{eq:spike}
 J(t,x;u\oplus_{t+\varepsilon}\widehat u)-J(t,x;\widehat u)
       \geq-C_T\varepsilon^2,\qquad 0<\varepsilon\leq T-t .
\end{equation}
\item \emph{Continuous dependence on the data.}
Let $(\sigma_k,b_k,g_k,h_k)$ converge to $(\sigma,b,g,h)$ locally in $C^\infty$, with $T,U$ and the dimensions fixed.
Suppose that the assumptions hold with common data bounds, ellipticity constants and Lipschitz constants $L_R$ for each $R$.
Denote the corresponding solutions and strategies by $\Theta_k$ and $\widehat u_k$, respectively, and define $V_k,q_k$ accordingly.
Then, for every $j$ and $\gamma$ as in (i),
\[
 \begin{aligned}
 (V_k,DV_k,q_k)&\longrightarrow(V,DV,q) &&\text{locally in }\X\gamma,\\
 \partial_\tau^j\Theta_k&\longrightarrow Z_j &&\text{locally in }\mathfrak X_\gamma,
 \end{aligned}
\]
and $\widehat u_k\to\widehat u$ locally uniformly.
\end{enumerate}
The constants in (i) and (ii) depend only on the structural quantities specified below and the indicated indices.
\end{theorem}

Notice that the uniqueness in (i) holds without any a priori regularity of the strategy.
In (ii), the error in~\eqref{eq:spike} is uniform over all deviations on $[t,t+\varepsilon]$, as required by Definition~\ref{def:equilibrium}.
Also, the estimate for $DV$ in~\eqref{eq:target-bound} gives one more spatial derivative on the diagonal, although all the equations for $\Theta(\tau)$ use the same strategy.

\Needspace{8\baselineskip}

\subsection{Main ideas of the proof}\label{sec:ideas}

We explain how to determine $\widehat u$ without first solving the whole family of equations in~\eqref{eq:ehjb}.

\ms
\no{\bf Step 1. An equation for the equilibrium value function.}
Suppose for the moment that $\Theta$ is sufficiently smooth. Since both time arguments of $\Theta(t,t,x)$ vary with $t$, we have
\[
 V_t(t,x)=\Theta_t(t,t,x)+\Theta_\tau(t,t,x).
\]
On the other hand, spatial differentiation commutes with evaluation on the diagonal.
Taking $\tau=t$ in~\eqref{eq:ehjb} and using the minimizing property of $\widehat u$, we obtain
\[
 \left\{\begin{aligned}
 &V_t(t,x)+\min_{u\in U}\big\{\LL_t^uV(t,x)+g(t,t,x,u)\big\}=q(t,x),\\
 &V(T,x)=h(T,x).
 \end{aligned}\right.
\]
If $g$ and $h$ are independent of the initial time, $q=0$ and we recover the usual HJB equation.
In general, the above equation determines $V$ and hence $\widehat u$ once $q$ is known.

\ms
\no{\bf Step 2. An estimate independent of the regularity of the strategy.}
Fix a Lipschitz continuous strategy $v$ and an initial pair $(t,x)$.
In~\eqref{eq:evaluation-cost}, the same state process $X(\cdot)$ is used for every $\tau\leq t$.
Consequently,
\[
 \Theta^v_\tau(\tau,t,x)
 =\dbE\left[\int_t^T g_\tau(\tau,s,X(s),v(s,X(s)))\,ds+h_\tau(\tau,X(T))\right].
\]
Thus $\Theta^v_\tau$ is bounded independently of $v$.
Applying the Krylov--Safonov estimate to its linear equation gives a H\"older bound in $(t,x)$ independent of the H\"older norm of $v$.
A bound for $\Theta^v_{\tau\tau}$ then allows us to take $\tau=t$.

For a solution of Definition~\ref{def:solution}, neither differentiability in $\tau$ nor solvability of the closed-loop state equation is known.
In Lemma~\ref{lem:trace} we obtain the same bound for $q$ by subtracting two equations on their common time interval.
Step~1 now gives an estimate for $D^2V$. Only then do we use the Lipschitz continuity of $\chi$ to estimate $\widehat u$.

\ms
\no{\bf Step 3. Determination of the nonhomogeneous term.}
For $q$ in the bounded subset of $\Y\beta$ specified in~\eqref{eq:trace-bound}, let $W^q$ solve the equation in Step~1 and let $u^q$ be the minimizing strategy.
Since $u^q$ is so far only H\"older continuous, we define $\Theta^{u^q}$ by the linear equation in~\eqref{eq:ehjb} with $\widehat u=u^q$. Put
\[
 (\Gamma q)(t,x)=\Theta^{u^q}_\tau(t,t,x).
\]
The difference $W^q(t,x)-\Theta^{u^q}(t,t,x)$ solves a linear equation with zero terminal value and right-hand side $q-\Gamma q$.
Hence we recover~\eqref{eq:ehjb} as soon as $q=\Gamma q$.

Assumption~\ref{ass:selector} controls differences of strategies in the supremum norm, whereas the Schauder estimate requires a H\"older norm.
To see how to proceed, let $u_i=u^{q_i}$ for $i=1,2$ and put
\[
 E_{q_1,q_2}(t)=\sup_{s\in[t,T],\,x\in\R^n}
       |\jett W^{q_1}(s,x)-\jett W^{q_2}(s,x)|.
\]
The equation for $\Theta^{u_1}_\tau-\Theta^{u_2}_\tau$ gives a H\"older estimate for its diagonal value $\Gamma q_1-\Gamma q_2$.
This is precisely the source in the equation for $W^{\Gamma q_1}-W^{\Gamma q_2}$.
Estimating the two equations together on intervals of varying lengths, we obtain
\[
 E_{\Gamma q_1,\Gamma q_2}(t)\leq C_T\int_t^T E_{q_1,q_2}(s)\,ds .
\]
Each iteration introduces one more time integral.
After $k$ iterations the factor is bounded by $(C_TT)^k/k!$, which tends to zero for every fixed $T$.
To return to the original norm, we use
\[
 E_{q_1,q_2}(0)\leq C_T\|q_1-q_2\|_{\Y\beta},\qquad
 \|\Gamma q_1-\Gamma q_2\|_{\Y\beta}\leq C_T E_{q_1,q_2}(0).
\]
These follow from linearization and Step~2, respectively. Thus a sufficiently high iterate of $\Gamma$ is a contraction for any given $T$.

\ms
\no{\bf Step 4. Regularity and verification.}
At the fixed point, the linear evaluation equations give two spatial derivatives of $q$.
We can differentiate the minimized Hamiltonian keeping the minimizing control fixed. Thus Step~1 gives one more spatial derivative of $V$ without differentiating $\chi$.
For Lipschitz continuity of $D^2V$ in time, Lemma~\ref{lem:timejet} gives a separate bound for $D^2V_t$ uniform up to $T$.

Finally, changing the evaluation time in the Hamiltonian from $t$ to $s$ introduces an error of order $s-t$.
Integration over $[t,t+\varepsilon]$ gives~\eqref{eq:spike}. Continuous dependence follows from compactness and uniqueness.

\subsection{Conventions and a sufficient condition for the selector}\label{sec:norms}

For later use, we specify the norms and the dependence of constants in Theorem~\ref{thm:main}.
We use the Euclidean norm for vectors and the Frobenius norm for matrices.
The H\"older seminorm in either variable is uniform in the other variable.
We take
\[
 \begin{aligned}
 \|f\|_{\Y\eta(I)}&=\|f\|_\infty+[f]_{t;\eta/2}+[f]_{x;\eta},\\
 \|f\|_{\X\eta(I)}&=\|f\|_\infty+\|Df\|_\infty+[Df]_{t;(1+\eta)/2}
                 +\|D^2f\|_{\Y\eta(I)}+\|f_t\|_{\Y\eta(I)} .
 \end{aligned}
\]
The spatial $C_b^{k+\eta}$ norm is $\sum_{i=0}^k\|D^if\|_\infty+[D^kf]_{x;\eta}$.

Throughout the paper, the \emph{primitive quantities} are $T,n,m,d_W$, $\sup_{u\in U}|u|$, $\lambda,\Lambda$ and finitely many bounds on the data and their derivatives in Assumption~\ref{ass:data}.
The \emph{structural quantities} also include $L_{R_*}$ for the radius $R_*$ in~\eqref{eq:V-apriori}, determined by the primitive quantities alone.
A constant $C$ or $C_T$ may vary from line to line.

We conclude this section with two familiar situations in which the condition on $\chi$ is satisfied.
\begin{remark}[Control constraints]\label{rem:selector-sufficient}
If $U$ is convex and $D^2_{uu}H_d(\zeta,u)\geq\kappa_R I$ for $u\in U$, $|p|+|P|\leq R$, with $\kappa_R>0$, then Assumption~\ref{ass:selector} holds.
Indeed, the variational inequalities for $u=\chi(\zeta)$ and $u'=\chi(\zeta')$ give
\[
 \kappa_R|u-u'|^2
 \leq\bigl(D_uH_d(\zeta',u')-D_uH_d(\zeta,u')\bigr)\cdot(u-u')
 \leq C_R|\zeta-\zeta'|\,|u-u'|.
\]
When $a,b$ are affine in $u$ and $g(t,t,x,u)=|u|^2/2+\ell(t,x)\cdot u+c(t,x)$, the selector is a projection onto $U$.
For example, let $n=m=d_W=1$, $U=[0,1]$, $b=0$, $\sigma=\sqrt{2(1+u)}$ and $g(t,t,x,u)=u^2/2-u\sin x$.
Then
\[
 \chi(t,x,p,P)=\min\{1,\max\{0,\sin x-P\}\}.
\]
Thus the Hessian enters the feedback even in this elementary example.
The selector satisfies Assumption~\ref{ass:selector} but fails to be differentiable at $\sin x-P=0$ and $\sin x-P=1$.

For general $U$, the same conclusion on Lipschitz continuity holds if the unique minimizer is interior and $D^2_{uu}H_d(\zeta,\chi(\zeta))\geq\kappa_R I$ for $|p|+|P|\leq R$.
Compactness and uniqueness give continuity.
Differentiating $D_uH_d(\zeta,\chi(\zeta))=0$ gives $|D_\zeta\chi|\leq\kappa_R^{-1}\|D_\zeta D_uH_d\|_\infty$ on this set.
\end{remark}

\section{Reduction to a Fixed Point Problem}\label{sec:reduction}

In this section, we derive an equation for the diagonal value $V$ and obtain an a priori estimate for the term $q$ appearing in this equation.
A point of some importance is that Definition~\ref{def:solution} does not require any regularity in the first time variable.
We shall therefore have to justify the differentiation of $\Theta$ along the diagonal even for a solution whose associated feedback is not known to be continuous.

\subsection{The equation for the diagonal value}\label{sec:identity}

Denote the minimum of the diagonal Hamiltonian by
\begin{equation}\label{eq:bellman-op}
 \BB(t,x,p,P)=\min_{u\in U}\HH(t,t,x,u,p,P).
\end{equation}
We first consider a given H\"older continuous feedback $v$.
For each $\tau\in[0,T)$, let $\Theta^v(\tau,\cdot,\cdot)$ solve the first two equations in~\eqref{eq:ehjb} with $\widehat u$ replaced by $v$.
Whenever the corresponding closed-loop state equation is well posed, It\^o's formula yields~\eqref{eq:evaluation-cost}, since $D\Theta^v$ and $\sigma$ are bounded.

As $\tau$ varies, the operator $\LL_t^v$ remains unchanged.
Thus each differentiation with respect to $\tau$ affects only the running and terminal costs in the linear problem.
More precisely, by Lemma~\ref{lem:fixed-feedback} in Appendix~\ref{subsec:parameter}, $Z_j^v=\partial_\tau^j\Theta^v$ satisfies, for $j\geq0$,
\begin{equation}\label{eq:Z}
 \begin{cases}
 (Z_j^v)_t+\LL^v_t Z_j^v+\partial_\tau^j g(\tau,t,x,v(t,x))=0,
                 &\tau\leq t<T,\\
 Z_j^v(\tau,T,x)=\partial_\tau^j h(\tau,x).
 \end{cases}
\end{equation}
Suppose for the moment that $\Theta$ is a solution of~\eqref{eq:ehjb} for which $\widehat u$ is H\"older continuous.
By uniqueness of the linear equation for each $\tau$, we have $\Theta=\Theta^{\widehat u}$.
Since $V(t,x)=\Theta(t,t,x)$, we see that
\[
 V_t(t,x)=Z_1(t,t,x)+\Theta_t(t,t,x),\qquad
 \jett V(t,x)=\jett\Theta(t,t,x).
\]
Taking $\tau=t$ in~\eqref{eq:ehjb} and recalling the definition of $\widehat u$, we obtain
\begin{equation}\label{eq:V}
 \begin{cases}
 V_t+\BB(t,x,\jett V)=q,\qquad q(t,x)=Z_1(t,t,x),\\
 V(T,x)=h(T,x).
 \end{cases}
\end{equation}
If $g$ and $h$ are independent of $\tau$, then $q=0$.
For exponential discounting, $\mathcal D(\tau,s)=e^{-\nu(s-\tau)}$, the identity $\Theta(\tau,t,x)=e^{-\nu(t-\tau)}V(t,x)$ gives $q=\nu V$.
In either case,~\eqref{eq:V} is a closed equation for $V$.
For general $g$ and $h$, we have to determine $q$ together with $V$.

\begin{remark}[Dependence on the initial state]\label{sec:scope}
Suppose the initial state $\xi$ enters the cost separately, so that $V(t,x)=\Theta(t,t,x,x)$. In this case,
\[
 DV=\Theta_\xi+\Theta_x,\qquad
 D^2V=\Theta_{\xi\xi}+\Theta_{\xi x}+\Theta_{x\xi}+\Theta_{xx}
\]
on the diagonal.
The minimization in the equilibrium equation involves only $\Theta_x$ and $\Theta_{xx}$.
Thus the above argument no longer leads to~\eqref{eq:V}.
\end{remark}

We shall use the following elementary observation repeatedly.
Although the minimizer may fail to be differentiable, the minimized Hamiltonian is continuously differentiable.

\begin{lemma}\label{lem:envelope}
Under Assumptions~\ref{ass:data} and~\ref{ass:selector}, $\BB$ is continuously differentiable in $z=(t,x,p,P)$, with
\[
 D_z\BB(z)=D_z H_d(z,\chi(z)),\quad
 \BB_p(z)=b(t,x,\chi(z)),\quad \BB_P(z)=a(t,x,\chi(z)).
\]
Here $u$ is held fixed in $D_zH_d$, so that the time derivative of $g(t,t,x,u)$ is $g_\tau+g_t$.
On $|p|+|P|\leq R$, $D_z\BB$ is Lipschitz continuous with a bound depending only on $R,L_R$ and the primitive quantities.
\end{lemma}
\begin{proof}
Fix a direction $e$ and put $u_r=\chi(z+re)$. Using $u_0$ as a competitor at $z+re$ and $u_r$ as a competitor at $z$, we obtain
\[
 H_d(z+re,u_r)-H_d(z,u_r)
 \leq\BB(z+re)-\BB(z)
 \leq H_d(z+re,u_0)-H_d(z,u_0).
\]
Upon dividing by $r>0$ and letting $r\downarrow0$, both bounds converge to $D_zH_d(z,\chi(z))e$, by continuity of $\chi$.
This proves the differentiation formula, including the case $u_0\in\partial U$.

To obtain the Lipschitz estimate, put $z_\theta=z+\theta(z'-z)$, $0\leq\theta\leq1$.
The curve $(z_\theta,\chi(z_\theta))$ has length at most $(1+L_R)|z'-z|$ in the sum norm.
Integrating the derivative of $D_zH_d$ along this curve, we have
\begin{equation}\label{rem:envelope-lipschitz}
 |D_z\BB(z')-D_z\BB(z)|\leq C_R|z'-z|.
\end{equation}
The same proof applies to $a,b,\sigma$ and the derivatives of $g$ evaluated at $\chi$.
For functions involving both time variables, we use the line segment joining the two pairs of times in $\D$.
In particular, this argument works for a nonconvex control set $U$.
\end{proof}

\subsection{Two estimates for parabolic equations}\label{subsec:inputs}

We recall two estimates that will be used for different purposes.
To estimate $q$ we need a H\"older bound which is independent of the modulus of continuity of the feedback.
Once $q$ has been estimated, we shall use the regularity of the scalar Bellman equation to obtain a bound for $\jett V$.

\begin{lemma}[Linear estimates on arbitrary subintervals]\label{lem:linear-estimates}
Let $0\leq s<S\leq T$, and consider
\[
 \begin{cases}
 z_t+\tr(AD^2z)+B\cdot Dz+f=0,&(t,x)\in[s,S)\times\R^n,\\
 z(S,x)=\phi(x),
 \end{cases}
\]
where $A,B$ are bounded measurable coefficients and $\lambda I\leq A\leq\Lambda I$.
\begin{enumerate}[label=(\roman*),leftmargin=2em]
\item There is $\beta_0>0$, depending only on $n$, $\lambda$, $\Lambda$ and $\norm B_\infty$, such that, for every $0<\beta<\min\{1,\beta_0\}$, every bounded classical solution with bounded measurable $f$ and $\phi\in C_b^2$ satisfies
\begin{equation}\label{eq:KS}
 \norm z_{\Y\beta([s,S])}
 \leq C_T\bigl(\norm z_\infty+\norm f_\infty+\norm\phi_{C_b^2}\bigr).
\end{equation}
The constant does not depend on any H\"older seminorm of $A$ or $B$.
\item Let $0<\eta<1$.
If $A,B,f\in\Y\eta([s,S])$ and $\phi\in C_b^{2+\eta}$, then the problem has a unique bounded classical solution, with
\begin{equation}\label{eq:schauder}
 \norm z_{\X\eta([s,S])}
 \leq C_T\bigl(\norm\phi_{C_b^{2+\eta}}
                  +\norm f_{\Y\eta([s,S])}\bigr).
\end{equation}
Here the constant also depends on $\eta$ and the $\Y\eta$ norms of $A,B$.
\end{enumerate}
Both constants are independent of the interval length $S-s$.
\end{lemma}
The proofs of (i) and (ii) are given in Appendices~\ref{subsec:rough} and~\ref{subsec:linear}, respectively.
The uniformity in $S-s$ is needed since the interval $[\tau,T]$ shrinks to a point as $\tau\uparrow T$.

\begin{lemma}[A priori estimate for the Bellman equation]\label{lem:endpoint}
Let Assumption~\ref{ass:data} hold.
Let $0<\beta<1$, $M<\infty$ and $\phi=h(T,\cdot)$.
For any $q\in\Y\beta$ satisfying $q(T,\cdot)=h_\tau(T,\cdot)$ and $\|q\|_{\Y\beta}\leq M$, the equation
\begin{equation}\label{eq:bellman-q}
 \begin{cases}
 v_t+\BB(t,x,Dv,D^2v)=q(t,x), &(t,x)\in[0,T)\times\R^n,\\
 v(T,x)=\phi(x)
 \end{cases}
\end{equation}
has a unique bounded continuous viscosity solution $v$.
For some $\alpha\in(0,\beta)$ and $C<\infty$ depending only on $\beta,M$ and the primitive quantities, $v\in\X\alpha$ and
\begin{equation}\label{eq:bellman-est}
 \norm v_{\X\alpha([0,T])}\leq C.
\end{equation}
\end{lemma}
We refer the reader to Appendix~\ref{subsec:bellman} for the proof.
Note that Assumption~\ref{ass:selector} is not needed for~\eqref{eq:bellman-est}.

\subsection{An a priori estimate for the nonhomogeneous term}\label{sec:apriori}

For $j\geq0$, put
\[
 M_j=\|\partial_\tau^jh\|_\infty+T\|\partial_\tau^jg\|_\infty.
\]
By the maximum principle~\eqref{eq:whole-space-sup}, $\|Z_j^v\|_\infty\leq M_j$ in~\eqref{eq:Z}.
We now show that a H\"older bound for $Z_1^v$ on the diagonal is also available independently of $v$.
The result applies equally to an arbitrary bounded classical solution of~\eqref{eq:ehjb}.

\begin{lemma}\label{lem:trace}
Let $\Theta$ be either the evaluation family of a given H\"older continuous feedback $v$ or a solution of~\eqref{eq:ehjb} in the sense of Definition~\ref{def:solution}.
Then $q(t,x)=\partial_\tau\Theta(t,t,x)$ exists for $t>0$ and extends continuously to $t=0$.
There exist $\beta\in(0,1)$ and $M<\infty$, depending only on the primitive quantities, such that
\begin{equation}\label{eq:trace-bound}
 q\in K_{\beta,M}:=\{f\in\Y\beta:\ f(T,\cdot)=h_\tau(T,\cdot),\quad
                                   \|f\|_{\Y\beta}\leq M\}.
\end{equation}
\end{lemma}
\begin{proof}
\emph{Step 1. Differentiability with respect to $\tau$.}
Fix $(t,x)$ with $t>0$ and write $F(\tau)=\Theta(\tau,t,x)$, $0\leq\tau\leq t$.
The equations corresponding to two different values of $\tau$ have the same differential operator on their common time interval.
Subtracting these equations and applying the maximum principle to the difference, and then to the second difference, we obtain
\[
 \begin{aligned}
 |F(\tau_2)-F(\tau_1)|&\leq M_1|\tau_2-\tau_1|,\\
 |F(\tau+r)+F(\tau-r)-2F(\tau)|&\leq M_2r^2
 \end{aligned}
\]
whenever all the arguments belong to $[0,t]$.
The first inequality and continuity for each fixed $\tau$ imply joint continuity of $\Theta$.
Indeed, near a diagonal point with $\tau=t>0$, we can first replace the parameter by a fixed value slightly less than $t$ and then use continuity on that slice.
At the origin we use the slice with parameter zero.

We point out that the maximum principle used here is a pointwise argument and requires no measurability of the coefficients.
In the case of a solution of~\eqref{eq:ehjb}, we now know that $V$ is continuous.
Its spatial derivatives, being limits of difference quotients, are Borel measurable.
Hence the same is true of $\widehat u$.

The second inequality shows that both $M_2\tau^2/2+F(\tau)$ and $M_2\tau^2/2-F(\tau)$ are midpoint convex.
By continuity they are convex.
The first convexity relation gives $F'_-\leq F'_+$ in the interior, and the second gives the reverse inequality.
Comparing the derivatives at two different points, we obtain
\[
 |Z_1(\tau,t,x)|\leq M_1,\qquad
 |Z_1(\tau,t,x)-Z_1(\tau',t,x)|\leq M_2|\tau-\tau'|,
 \qquad Z_1(\tau,t,x)=F'(\tau),
\]
with one-sided derivatives at the endpoints.

\emph{Step 2. A uniform estimate in $(t,x)$.}
Choose $\beta$ as in Lemma~\ref{lem:linear-estimates}(i), with the drift bounded by $\|b\|_\infty$.
Fix $0<\tau<T$.
For $0<r\leq\tau$, consider the difference quotient
\[
 \frac{\Theta(\tau,t,x)-\Theta(\tau-r,t,x)}{r},\qquad \tau\leq t\leq T.
\]
Its supremum norm is bounded by $M_1$.
The source and the $C_b^2$ norm of the terminal value in its equation are bounded independently of $r$ and $\tau$.
Hence~\eqref{eq:KS} applies.
Passing to the limit in the H\"older inequality for each pair of points yields
\[
 \|Z_1(\tau,\cdot,\cdot)\|_{\Y\beta([\tau,T])}\leq C_T .
\]
For $\tau=0$, we use forward difference quotients on $[r,T]$. The resulting estimate on $(0,T]$ gives a continuous extension to $t=0$.

\emph{Step 3. Restriction to the diagonal.}
For $0\leq s\leq t\leq T$, we insert $Z_1(s,t,x)$ between $Z_1(t,t,x)$ and $Z_1(s,s,y)$. The preceding two steps give
\[
 |Z_1(t,t,x)-Z_1(s,s,y)|
 \leq M_2(t-s)+C_T\bigl(|t-s|^{\beta/2}+|x-y|^\beta\bigr).
\]
Since $Z_1(T,T,\cdot)=h_\tau(T,\cdot)$, this gives~\eqref{eq:trace-bound}.
Increase $M$ if necessary to include the constant extension of $h_\tau(T,\cdot)$ in $K_{\beta,M}$.
\end{proof}

\subsection{The fixed point equation}\label{rem:local-selector}

We are now in a position to define the map $\Gamma$.
For each $q\in K_{\beta,M}$, let $W^q$ be the solution of~\eqref{eq:bellman-q}.
Put
\begin{equation}\label{eq:source-map}
 u^q(t,x)=\chi(t,x,\jett W^q(t,x)),\qquad
 (\Gamma q)(t,x)=Z_1^{u^q}(t,t,x).
\end{equation}
Let us verify that the second expression is well defined.
By Lemmas~\ref{lem:trace} and~\ref{lem:endpoint}, there exist $\alpha\in(0,\beta)$ and $R_*>0$, both independent of $\chi$, such that
\begin{equation}\label{eq:V-apriori}
 \sup_{q\in K_{\beta,M}}\|W^q\|_{\X\alpha}\leq R_*.
\end{equation}
In particular, $|\jett W^q|\leq R_*$ in the sum norm.
By Assumption~\ref{ass:selector} and the argument leading to~\eqref{rem:envelope-lipschitz}, $u^q$ and the coefficients evaluated at $u^q$ have uniformly bounded $\Y\alpha$ norms.
It follows from Lemma~\ref{lem:fixed-feedback} that, for every $j\geq0$,
\begin{equation}\label{eq:family-apriori}
 \sup_{q\in K_{\beta,M}}\|Z_j^{u^q}\|_{\mathfrak X_\alpha}\leq C_{T,j}.
\end{equation}

Applying Lemma~\ref{lem:trace} to $u^q$ gives $\Gamma(K_{\beta,M})\subseteq K_{\beta,M}$.
In particular, although the exponent in~\eqref{eq:V-apriori} is $\alpha<\beta$, we recover the original exponent $\beta$ on taking the diagonal value of $Z_1^{u^q}$.

\begin{proposition}\label{prop:apriori}
Solutions of~\eqref{eq:ehjb} correspond bijectively to fixed points of $\Gamma$ in $K_{\beta,M}$ by
\[
 q(t,x)=\partial_\tau\Theta(t,t,x),\qquad V=W^q,\qquad
 \widehat u=u^q,\qquad \Theta=\Theta^{u^q}.
\]
\end{proposition}
\begin{proof}
\emph{Necessity.}
Let $\Theta$ be a bounded classical solution of~\eqref{eq:ehjb}.
By Lemma~\ref{lem:trace}, $q\in K_{\beta,M}$.
For $0\leq t<t+r\leq T$, we have
\[
 V(t+r,x)-V(t,x)=
 \Theta(t,t+r,x)-\Theta(t,t,x)+\int_t^{t+r} Z_1(a,t+r,x)\,da .
\]
The estimates in the proof of Lemma~\ref{lem:trace} imply that the average of $Z_1$ in the last term tends to $q(t,x)$ as $r\downarrow0$, including at $t=0$.
We conclude that
\[
 V_t^+(t,x)=\Theta_t(t,t,x)+q(t,x).
\]
Thus $V$ satisfies~\eqref{eq:V} with the right time derivative. This is enough to compare $V$ with $W^q$.

Indeed, let $p_\varepsilon(t,x)=\varepsilon e^{c(T-t)}(1+|x|^2)^{1/2}$.
If $V-W^q-p_\varepsilon$ is positive somewhere, it attains a positive maximum at some $(t,x)$ with $t<T$.
At this point the right time derivative is nonpositive, the spatial gradient vanishes and the spatial Hessian is nonpositive.
Using~\eqref{eq:bellman-op} and ellipticity, we obtain
\[
 c p_\varepsilon\leq\BB(t,x,\jett V)-\BB(t,x,\jett W^q)
 \leq\sup_{u\in U}\LL_t^u p_\varepsilon\leq C p_\varepsilon,
\]
which is impossible for $c>C$.
Interchanging $V$ and $W^q$ and letting $\varepsilon\downarrow0$ gives $V=W^q$.
Consequently $\widehat u=u^q$, and uniqueness of the linear equation for each $\tau$ yields $\Theta=\Theta^{u^q}$.
In particular, $q=\Gamma q$.

\emph{Sufficiency.}
Conversely, let $q=\Gamma q$ and $\Theta=\Theta^{u^q}$.
Since $u^q$ is H\"older continuous, we can apply the chain rule on the diagonal.
In view of~\eqref{eq:Z} and the fixed point relation, $V(t,x)=\Theta(t,t,x)$ solves
\[
 \begin{cases}
 V_t+\LL_t^{u^q}V+g(t,t,x,u^q(t,x))=q(t,x),\\
 V(T,x)=h(T,x).
 \end{cases}
\]
By the minimizing property of $u^q$, $W^q$ solves exactly the same linear equation.
Hence $V=W^q$.
It follows that $u^q=\chi(t,x,\jett V)$, which proves~\eqref{eq:ehjb}.
\end{proof}

\section{Proof of the Main Theorem}\label{sec:wellposedness}

In this section, we prove Theorem~\ref{thm:main}.
In view of Proposition~\ref{prop:apriori}, the first task is to show that $\Gamma$ admits a unique fixed point in $K_{\beta,M}$.

\subsection{An integral estimate for the Picard iteration}\label{sec:existence}

To see the difficulty in comparing two successive iterates, consider the simple Lipschitz function $x\mapsto x_+$.
For $0<\epsilon<1$, we have
\[
 \|(x+\epsilon)_+-x_+\|_{\infty}\leq\epsilon,\qquad
 [(x+\epsilon)_+-x_+]_{\eta}\geq\epsilon^{1-\eta}
 \quad\hbox{on }[-1,1].
\]
The second bound follows by taking $x=-\epsilon$ and $x=0$.
Thus Assumption~\ref{ass:selector} allows us to estimate a difference of feedbacks in the supremum norm, whereas the analogous Lipschitz estimate in a H\"older norm may fail.

We shall make use of the fact that one iteration involves two linear equations after taking differences.
The first gives the difference of the evaluation derivatives.
Its diagonal value in turn appears as the nonhomogeneous term in the second equation.
The following lemma gives the estimate for the second equation directly in terms of the data of the first.

\begin{lemma}\label{lem:cascade}
Let $\LL_i=\tr(A_i D^2)+B_i\cdot D$, $i=0,1$, have bounded $\Y\eta$ coefficients for some $\eta\in(0,1)$, with $\lambda I\leq A_i\leq\Lambda I$.
Suppose $F$ and $\partial_\tau F$ are continuous on the closed triangle times $\R^n$, with uniform $\Y\eta$ bounds on the slices.
Let $d$ be a bounded nonnegative nonincreasing function such that
\[
 \sup_{\tau\leq s}\bigl(\|F(\tau,s,\cdot)\|_\infty+
               \|\partial_\tau F(\tau,s,\cdot)\|_\infty\bigr)\leq d(s).
\]
For the bounded classical solutions of
\begin{equation}\label{eq:cascade}
 \begin{cases}
 Y_t(\tau,t)+\LL_1Y(\tau,t)=-F(\tau,t),&Y(\tau,T)=0,\\
 v_t(t)+\LL_0v(t)=Y(t,t),&v(T)=0,
 \end{cases}
\end{equation}
where the spatial argument is suppressed, we have
\begin{equation}\label{eq:cascade-bound}
 \sup_{s\in[t,T]}\bigl(\|v(s)\|_\infty+\|Dv(s)\|_\infty+\|D^2v(s)\|_\infty\bigr)
 \leq C_T\int_t^T d(s)\,ds .
\end{equation}
The constant depends only on the coefficient bounds, $\eta$, ellipticity, $n$ and $T$.
In particular, it is independent of the H\"older seminorms of $F$ and $\partial_\tau F$.
\end{lemma}
\begin{proof}
\emph{Step 1. An estimate on a short interval.}
Fix $t<T$ and $0<h\leq T-t$.
We first multiply $F$ by a smooth cutoff in the running time $s$, taking values in $[0,1]$ and vanishing for $s>t+h$ in $[t,T]$.
Denote the corresponding solutions again by $Y,v$, and let $D_0$ bound $d$ on the support of the cutoff in $[t,T]$.
Both terminal values at $t+h$ are zero.
By the maximum principle, for $t\leq s\leq t+h$ and $\tau,\tau'\leq s$,
\[
 |Y(\tau,s,x)|\leq hD_0,\qquad
 |Y(\tau,s,x)-Y(\tau',s,x)|\leq hD_0|\tau-\tau'|.
\]
For the second estimate, we used the bound on $\partial_\tau F$ and the fact that the same operator $\LL_1$ occurs for all $\tau$.

Make the change of variables $s=t+h\rho$, $x=x_0+\sqrt h\,y$.
In the new variables the drifts are multiplied by $\sqrt h$, and the coefficient norms are bounded uniformly in $h$.
Choose $\nu\in(0,\eta)$ as in Lemma~\ref{lem:linear-estimates}(i) for this drift bound.
Since the rescaled source in the first equation is bounded by $hD_0$,~\eqref{eq:KS} bounds the $\Y\nu$ norm of each rescaled slice by $C_T hD_0$ on its interval.
Passing to the diagonal adds at most $h^2D_0|\rho-\rho'|$ to the time increment, by the preceding estimate.
Hence
\[
 \|Y(t+h\rho,t+h\rho,x_0+\sqrt h\,y)\|_{\Y\nu([0,1])}
 \leq C_T hD_0.
\]
The right-hand side in the rescaled equation for $v$ is $h$ times this diagonal value.
Applying~\eqref{eq:schauder} to that equation, we obtain
\[
 \big\|v(t+h\rho,x_0+\sqrt h\,y)\big\|_{\X\nu([0,1])}\leq C_T h^2D_0 .
\]
Returning to the original variables, we divide by $\sqrt h$ for the gradient and by $h$ for the Hessian. In particular,
\[
 \|v(t)\|_\infty+\|Dv(t)\|_\infty+\|D^2v(t)\|_\infty\leq C_T hD_0 .
\]
The factor $h$ remaining in this estimate is essential for the iteration.

\emph{Step 2. Summation over time intervals.}
We now recover the integral of $d$ in place of the bound $(T-t)d(t)$.
Put $h_j=2^{-j}(T-t)$ and $\zeta_j(s)=\zeta((s-t)/h_j)$, where $\zeta$ is smooth, nonincreasing, equal to one on $[0,1/2]$ and zero on $[1,\infty)$.
Decompose the source by
\[
 1=(1-\zeta_0)+\sum_{j=0}^{N-1}(\zeta_j-\zeta_{j+1})+\zeta_N .
\]
By linearity and Step~1, the first and last terms contribute at most $C_T h_0d(t+h_0/2)$ and $C_T h_Nd(t)$, respectively.
The $j$th difference is supported on $[t+h_j/4,t+h_j]$ and contributes at most $C_T h_jd(t+h_j/4)$.
Since $d$ is nonincreasing,
\[
 h_jd(t+h_j/4)\leq 8\int_{t+h_j/8}^{t+h_j/4}d(s)\,ds.
\]
The intervals on the right have disjoint interiors.
The first term is estimated in the same way using $[t+h_0/4,t+h_0/2]$, and $h_Nd(t)\to0$.
Letting $N\to\infty$ gives the desired estimate at $t$.
Applying it at every $s\in[t,T]$ yields~\eqref{eq:cascade-bound}.
\end{proof}

\subsection{Iteration of the diagonal source}\label{sec:uniqueness}

We compare two inputs through the first and second spatial derivatives of their Bellman solutions.
More precisely, for $q_1,q_2\in K_{\beta,M}$, put
\[
 E_{q_1,q_2}(t)=\sup_{\substack{t\leq s\leq T\\x\in\R^n}}
              |\jett W^{q_1}(s,x)-\jett W^{q_2}(s,x)|.
\]
\begin{proposition}[Convergence and uniqueness]\label{prop:existence}
The map $\Gamma$ has a unique fixed point $q_*$ in $K_{\beta,M}$.
For every $q_0\in K_{\beta,M}$ the sequence $q_{k+1}=\Gamma q_k$ satisfies
\begin{equation}\label{eq:factorial}
 \|q_{k+1}-q_*\|_{\Y\beta}\leq C_T\,\frac{(C_T T)^k}{k!}
                             \|q_0-q_*\|_{\Y\beta},\qquad k\geq0.
\end{equation}
In particular,~\eqref{eq:ehjb} has a unique bounded classical solution.
\end{proposition}
\begin{proof}
\emph{Step 1. Dependence on the source.}
Subtract~\eqref{eq:bellman-q} for $q_1$ and $q_2$.
The difference $W^{q_1}-W^{q_2}$ satisfies a linear equation with right-hand side $q_1-q_2$ and terminal value zero.
Its diffusion and drift coefficients are the averages of $\BB_P$ and $\BB_p$ along the segment joining $\jett W^{q_2}$ and $\jett W^{q_1}$.
By Lemma~\ref{lem:envelope} and~\eqref{eq:V-apriori}, these coefficients satisfy uniform ellipticity and $\Y\alpha$ bounds.
Since $\alpha<\beta$,~\eqref{eq:schauder} yields
\begin{equation}\label{eq:input-jet}
 E_{q_1,q_2}(0)\leq C_T\|q_1-q_2\|_{\Y\beta}.
\end{equation}

\emph{Step 2. One iteration.}
Set
\[
 u_i=u^{q_i},\qquad Y=Z_1^{u_1}-Z_1^{u_2},\qquad
 v=W^{\Gamma q_1}-W^{\Gamma q_2}.
\]
By definition, $Y(t,t,x)=(\Gamma q_1-\Gamma q_2)(t,x)$.
Thus we are precisely in the situation of~\eqref{eq:cascade}, with $\LL_1=\LL^{u_1}$ and $\LL_0$ obtained by the linearization in Step~1 for $\Gamma q_1,\Gamma q_2$.
Subtracting the two equations for $Z_1^{u_i}$ gives
\[
 F=(\LL^{u_1}-\LL^{u_2})Z_1^{u_2}
      +g_\tau(\tau,t,x,u_1)-g_\tau(\tau,t,x,u_2).
\]
To obtain $\partial_\tau F$, it suffices to replace $Z_1^{u_2}$ and $g_\tau$ by $Z_2^{u_2}$ and $g_{\tau\tau}$, respectively.
Both $F$ and $\partial_\tau F$ have uniform $\Y\alpha$ bounds on the slices by~\eqref{eq:family-apriori}.
For their supremum norms, the Lipschitz estimate along the segment of spatial derivatives, as in~\eqref{rem:envelope-lipschitz}, gives
\[
 |F(\tau,s,x)|+|\partial_\tau F(\tau,s,x)|
       \leq C_T E_{q_1,q_2}(s).
\]
The right-hand side is nonincreasing in $s$. Hence Lemma~\ref{lem:cascade} yields
\begin{equation}\label{eq:volterra}
 E_{\Gamma q_1,\Gamma q_2}(t)\leq C_T\int_t^T E_{q_1,q_2}(s)\,ds .
\end{equation}

\emph{Step 3. Return to the original norm.}
The maximum principle applied to the first equation of~\eqref{eq:cascade} and its derivative in $\tau$ bounds $Y$ and $\partial_\tau Y$ by $C_T E_{q_1,q_2}(0)$.
Applying~\eqref{eq:KS} to each slice of $Y$ and then restricting to the diagonal as in Lemma~\ref{lem:trace}, we have
\begin{equation}\label{eq:trace-diff}
 \|\Gamma q_1-\Gamma q_2\|_{\Y\beta}\leq C_T E_{q_1,q_2}(0).
\end{equation}
On the other hand, iterating~\eqref{eq:volterra} $k$ times gives
\[
 E_{\Gamma^k q_1,\Gamma^k q_2}(t)
 \leq \frac{C_T^k(T-t)^k}{k!}\,E_{q_1,q_2}(0).
\]
Using~\eqref{eq:trace-diff} for $\Gamma^k q_1,\Gamma^k q_2$, followed by this inequality at $t=0$ and~\eqref{eq:input-jet}, we obtain
\[
 \|\Gamma^{k+1}q_1-\Gamma^{k+1}q_2\|_{\Y\beta}
 \leq C_T\frac{(C_TT)^k}{k!}\|q_1-q_2\|_{\Y\beta}.
\]
Since $K_{\beta,M}$ is a nonempty closed subset of $\Y\beta$, the contraction mapping theorem applies to $\Gamma^N$ for $N$ sufficiently large.
Let $q_*$ be its unique fixed point.
Then $\Gamma q_*$ is also a fixed point of $\Gamma^N$, so $\Gamma q_*=q_*$.
Conversely, any fixed point of $\Gamma$ is fixed by $\Gamma^N$.
This proves uniqueness.
Taking $q_1=q_0$, $q_2=q_*$ gives~\eqref{eq:factorial}.
The last assertion follows from Proposition~\ref{prop:apriori}.
\end{proof}

\subsection{Regularity of the diagonal value function}\label{sec:bootstrap}

We now write $q=q_*$ and $V=W^q$.
Thus far,~\eqref{eq:V-apriori} and~\eqref{eq:family-apriori} give estimates for one exponent $\alpha\in(0,1)$.
To obtain the assertion of Theorem~\ref{thm:main}(i) for every $\gamma\in(0,1)$, we first gain one spatial derivative for $V$.
This can be done by differentiating the minimized Hamiltonian without differentiating the feedback.

\begin{lemma}\label{lem:bootstrap}
The solution satisfies~\eqref{eq:target-bound} for every $0<\gamma<1$ and $j\geq0$.
\end{lemma}
\begin{proof}
\emph{Step 1. Diagonal traces.}
By Lemma~\ref{lem:fixed-feedback}, the trace $Q_j(t,x)=Z_j(t,t,x)$ satisfies
\begin{equation}\label{eq:trace-derivative}
 \begin{aligned}
 D^k Q_j(t,x)&=D^k Z_j(t,t,x),\qquad k=1,2,\\
 (Q_j)_t(t,x)&=(Z_j)_t(t,t,x)+Z_{j+1}(t,t,x).
 \end{aligned}
\end{equation}
For $0<\eta<1$, the $\X\eta$ norm of $Q_j$ is bounded by a constant times the sum of the $\mathfrak X_\eta$ norms of $Z_j,Z_{j+1},Z_{j+2}$.
To see this, we vary the running time first and the parameter next.
For instance, for $t\leq s$,
\[
 |DQ_j(t,x)-DQ_j(s,x)|
 \leq C_T |s-t|^{(1+\eta)/2}+\int_t^s |DZ_{j+1}(a,s,x)|\,da .
\]
For the time increment of $(Q_j)_t$, the same argument applied to the last line of~\eqref{eq:trace-derivative} involves $(Z_{j+1})_t$ and $Z_{j+2}$.
In particular, taking $j=1$ and using~\eqref{eq:family-apriori} gives $q=Q_1\in\X\alpha$.

\emph{Step 2. Spatial differences of the Bellman equation.}
Fix $i\in\{1,\ldots,n\}$. For $0<|r|\leq1$, let
\[
 \delta_r f(t,x)=\frac{f(t,x+re_i)-f(t,x)}{r},\qquad V^r=\delta_r V.
\]
Denote by $z_\theta$ the point dividing the segment from $(t,x,\jett V(t,x))$ to $(t,x+re_i,\jett V(t,x+re_i))$ in the proportion $\theta$, $0\leq\theta\leq1$.
Applying $\delta_r$ to~\eqref{eq:V} gives
\begin{equation}\label{eq:spatial-quotient}
 \begin{cases}
 (V^r)_t+\tr(A^rD^2V^r)+B^r\cdot DV^r=\delta_r q-c^r,\\
 V^r(T,\cdot)=\delta_r h(T,\cdot),
 \end{cases}
\end{equation}
where
\[
 (A^r,B^r,c^r)=\int_0^1(\BB_P,\BB_p,\BB_{x_i})(z_\theta)\,d\theta.
\]
By Lemma~\ref{lem:envelope}, $A^r$ is uniformly elliptic and the three coefficients have uniformly bounded $\Y\alpha$ norms.
Moreover, $\delta_r q$ and $\delta_r h(T,\cdot)$ are averages of $D_iq$ and $D_ih(T,\cdot)$.
Consequently, Step~1 and~\eqref{eq:schauder} imply
\[
 \sup_{0<|r|\leq1}\|V^r\|_{\X\alpha}\leq C_T.
\]

Since $V^r\to D_iV$ locally uniformly, compactness in any lower H\"older exponent identifies the limits of the derivatives of $V^r$ as the corresponding derivatives of $D_iV$.
Passing to the limit in the H\"older inequalities for each pair of points gives $D_iV\in\X\alpha$ with the same bound.
By~\eqref{eq:spatial-quotient} and Lemma~\ref{lem:envelope},
\[
 \begin{cases}
 (D_iV)_t+\LL_t^{\widehat u}D_iV=D_iq-\BB_{x_i}(t,x,\jett V),\\
 D_iV(T,\cdot)=D_ih(T,\cdot).
 \end{cases}
\]

\emph{Step 3. Improvement of the exponent.}
It follows from $DV\in\X\alpha$ that $D^2V$ is Lipschitz continuous in $x$ and $(1+\alpha)/2$-H\"older continuous in $t$.
In particular, $\jett V\in\Y\gamma$ for every $0<\gamma<1$.
The same is true of $\widehat u$ and the coefficients evaluated at $\widehat u$.
We can now apply Lemma~\ref{lem:fixed-feedback} with exponent $\gamma$ to obtain $Z_j\in\mathfrak X_\gamma$ for every $j\geq0$.
By Step~1, $V=Q_0$ and $q=Q_1$ belong to $\X\gamma$.
Finally, applying~\eqref{eq:schauder} to the equation for $D_iV$ yields~\eqref{eq:target-bound}.
\end{proof}

We have proved the spatial Lipschitz continuity of $D^2V$.
For its Lipschitz continuity in time, we need a uniform bound on $D^2V_t$ as $t\uparrow T$.
The terminal value of $V_t$ may only have a Lipschitz continuous gradient.
We therefore give a separate argument near $T$.

\begin{lemma}\label{lem:timejet}
The derivative $z=V_t$ satisfies
\begin{equation}\label{eq:time-jet}
 \sup_{0\leq t<T}\bigl(\|D^2 z(t)\|_\infty+\|z_t(t)\|_\infty\bigr)
       \leq C_T .
\end{equation}
In particular $D^2V$ and $\widehat u$ are jointly Lipschitz in $(t,x)$.
\end{lemma}
\begin{proof}
\emph{Step 1. The equation for the time derivative.}
Let $(A,B)=(\BB_P,\BB_p)(t,x,\jett V)$ and $\phi=h(T,\cdot)$. We claim that $z$ solves
\begin{equation}\label{eq:Vt-linear}
 \begin{cases}
 z_t+\tr(AD^2z)+B\cdot Dz=f,\qquad f=q_t-\BB_t(t,x,\jett V),&t<T,\\
 z(T,x)=\psi(x):=h_\tau(T,x)-\BB(T,x,\jett\phi(x)).
 \end{cases}
\end{equation}
Here $\BB_t$ denotes the partial derivative with the spatial derivatives of $V$ held fixed.
The terminal identity follows by continuity from~\eqref{eq:V}.
To justify the first equation, consider
\[
 z^r(t,x)=\frac{V(t+r,x)-V(t,x)}{r},\qquad 0\leq t\leq T-r .
\]
As in~\eqref{eq:spatial-quotient}, the equation for $z^r$ involves the averages of $(\BB_P,\BB_p,\BB_t)$ over the segment joining $(t,x,\jett V(t,x))$ and $(t+r,x,\jett V(t+r,x))$.
By Lemma~\ref{lem:bootstrap} and~\eqref{rem:envelope-lipschitz}, these averages and the time difference quotient of $q$ have uniform $\Y\eta$ bounds for any fixed $0<\eta<1$.
Also, $\|z^r\|_\infty\leq\|V_t\|_\infty$.
Hence the interior estimate (E2) in Appendix~\ref{subsec:external} and local compactness allow us to pass to the limit on every compact subset of $[0,T)\times\R^n$.
The estimate includes $t=0$, which is the upper time face of a cylinder after time reversal.

\emph{Step 2. Uniform estimates up to $T$.}
By Lemma~\ref{lem:envelope}, $D\psi$ is bounded and Lipschitz continuous.
In particular, the spatial mollifications $\psi_\epsilon$ have uniformly bounded first and second derivatives.
Since $A,B,f$ are bounded, we can use
\[
 \psi_\epsilon(x)\pm\big(C_T(T-t)+\|\psi_\epsilon-\psi\|_\infty\big)
\]
as upper and lower solutions of~\eqref{eq:Vt-linear}, respectively. Letting $\epsilon\downarrow0$, we obtain
\begin{equation}\label{eq:time-jet-barrier}
 \|z(t)-\psi\|_\infty\leq C_T(T-t).
\end{equation}
Fix $(t_0,x_0)$ with $t_0<T$, and put
\[
 r=\min\{1,\sqrt{(T-t_0)/2}\},\qquad
 \ell(x)=\psi(x_0)+D\psi(x_0)\cdot(x-x_0).
\]
On $[t_0,t_0+r^2]\times B_r(x_0)$,~\eqref{eq:time-jet-barrier} and Taylor's formula give $|z-\ell|\leq C_T r^2$.
Consequently, the function
\[
 w(s,y)=\frac{z(t_0+r^2s,x_0+ry)-\ell(x_0+ry)}{r^2}
\]
is uniformly bounded on the unit cylinder.
Its equation has diffusion matrix $A$, drift $rB$ and right-hand side $f-B\cdot D\psi(x_0)$, all evaluated at $(t_0+r^2s,x_0+ry)$.
Their $\Y\eta$ norms are bounded independently of $(t_0,x_0)$.
Estimate (E2) thus gives
\[
 |D^2z(t_0,x_0)|+|z_t(t_0,x_0)|
 =|D_y^2w(0,0)|+|w_s(0,0)|\leq C_T,
\]
which proves~\eqref{eq:time-jet}.

For $0\leq t<s<T$, differentiating $V(s,x)-V(t,x)=\int_t^s z(a,x)\,da$ twice in $x$ gives
\[
 \|D^2V(s)-D^2V(t)\|_\infty\leq C_T(s-t).
\]
By continuity this inequality also holds for $s=T$.
The asserted joint Lipschitz continuity now follows from Lemma~\ref{lem:bootstrap} and Assumption~\ref{ass:selector}.
\end{proof}

\subsection{Verification of the equilibrium strategy}\label{sec:verification}

Proposition~\ref{prop:existence} and Lemmas~\ref{lem:bootstrap} and~\ref{lem:timejet} establish Theorem~\ref{thm:main}(i) and the Lipschitz estimates in (ii).
We turn to the equilibrium property.

\begin{proof}[Proof of Theorem~\ref{thm:main}(ii)]\label{prop:verification}
\emph{Step 1. The cost difference.}
By Lemmas~\ref{lem:envelope} and~\ref{lem:timejet}, $b$ and $\sigma$ evaluated at $\widehat u$ are bounded and uniformly Lipschitz continuous in $x$.
The same bounds in $x$ hold when the control is a prescribed progressively measurable process $u$.
Hence the closed-loop state equation admits a unique strong solution.
Solving first with $u$ and then with $\widehat u$ from the state attained at $t+\varepsilon$ gives the same conclusion for $u\oplus_{t+\varepsilon}\widehat u$.

Let $v\in\Y\eta$, $0<\eta<1$, be any feedback for which the above equations admit unique strong solutions.
Denote by $X$ the state under $u\oplus_{t+\varepsilon}v$.
We apply It\^o's formula to $\Theta^v(t,s,X(s))$ over $[t,T]$, keeping the evaluation time $t$ fixed.
The stochastic integral has zero expectation since $D\Theta^v$ and $\sigma$ are bounded.
By~\eqref{eq:Z}, the terms on $[t+\varepsilon,T]$ cancel.
Recalling $\Theta^v(t,t,x)=J(t,x;v)$, we have
\begin{align}\label{eq:spike-identity}
 &J(t,x;u\oplus_{t+\varepsilon}v)-J(t,x;v)\notag\\
 &\quad=\mathbb E\int_t^{t+\varepsilon}
 \Big[\HH(t,s,X(s),u(s),\jett\Theta^v(t,s,X(s)))\notag\\
 &\hspace{21mm}-\HH(t,s,X(s),v(s,X(s)),\jett\Theta^v(t,s,X(s)))\Big]\,ds.
\end{align}
Take $v=\widehat u$, so that $\Theta^v=\Theta$.
The minimizing property of $\widehat u(s,\cdot)$ applies at evaluation time $s$, whereas both Hamiltonians in~\eqref{eq:spike-identity} are evaluated at $t$.
To compare them, observe that
\[
 \frac{d}{d\tau}\HH(\tau,s,y,u,\jett\Theta(\tau,s,y))
 =\LL_s^u Z_1(\tau,s,y)+g_\tau(\tau,s,y,u).
\]
By~\eqref{eq:target-bound}, this derivative is bounded by $C_T$, uniformly in $u$.
Thus replacing $t$ by $s$ in each Hamiltonian changes its value by at most $C_T(s-t)$.
After this replacement the integrand is nonnegative by~\eqref{eq:ehjb}.
It follows that
\[
 J(t,x;u\oplus_{t+\varepsilon}\widehat u)-J(t,x;\widehat u)
 \geq -2C_T\int_t^{t+\varepsilon}(s-t)\,ds=-C_T\varepsilon^2 .
\]
Since the bound is uniform over the deviations $u$,~\eqref{eq:spike} implies the equilibrium property of Definition~\ref{def:equilibrium}.

\emph{Step 2. Uniqueness.}\label{cor:feedback}
Let $\bar u\in\Y\eta$ be a local spike equilibrium.
Take $v=\bar u$ and $u(s)\equiv u_0\in U$ in~\eqref{eq:spike-identity}.
Divide by $\varepsilon$ and let $\varepsilon\downarrow0$.
Since $X(t)=x$ and the jets of $\Theta^{\bar u}$ are bounded and continuous by Lemma~\ref{lem:fixed-feedback}, Definition~\ref{def:equilibrium} and bounded convergence give
\[
 \HH(t,t,x,u_0,\jett\Theta^{\bar u}(t,t,x))\geq
 \HH(t,t,x,\bar u(t,x),\jett\Theta^{\bar u}(t,t,x)).
\]
Since $u_0\in U$ is arbitrary, $\bar u(t,x)=\chi(t,x,\jett\Theta^{\bar u}(t,t,x))$ for $t<T$ and, by continuity, also at $T$.
Hence $\Theta^{\bar u}$ is a solution of~\eqref{eq:ehjb}.
Its uniqueness implies $\bar u=\widehat u$.
\end{proof}

\begin{remark}[Quadratic growth]\label{rem:quadratic}
If, at the equilibrium jets, the diagonal Hamiltonian has the uniform growth bound
\[
 H_d(\zeta,u)-H_d(\zeta,\widehat u(s,y))\geq
       \kappa |u-\widehat u(s,y)|^2,\qquad
 \zeta=(s,y,\jett V(s,y)),\quad u\in U,
\]
with $\kappa>0$, then the lower bound in~\eqref{eq:spike} improves to $-C_T\varepsilon^3$.
Indeed, the derivative in Step~1 is uniformly Lipschitz continuous in $u$ by Appendix~\ref{subsec:elementary} and~\eqref{eq:target-bound}.
With $z=|u(s)-\widehat u(s,X(s))|$, the integrand in~\eqref{eq:spike-identity} is bounded below by
\[
 \kappa z^2-C(s-t)z\geq -C^2(s-t)^2/(4\kappa).
\]
Here $C_T$ may also depend on $\kappa$ and the control extensions.
This applies in particular under the strong convexity condition in Remark~\ref{rem:selector-sufficient}.
\end{remark}

\subsection{Continuous dependence on the data}\label{sec:stability}

To prove continuous dependence, we use compactness and uniqueness.
Here it is essential that convergence of the evaluation families be uniform in $\tau$, including on intervals $[\tau,T]$ of arbitrarily small length.
We state the required compactness result below and give its proof in Appendix~\ref{subsec:compactness}.

\begin{lemma}\label{lem:family-compactness}
Let $0<\alpha<1$, and let $F_k,G_k$ be families with continuous parabolic jets on $\D\times\R^n$. Suppose that
\[
 \begin{gathered}
 \sup_k\bigl(\norm{F_k}_{\mathfrak X_\alpha}
             +\norm{G_k}_{\mathfrak X_\alpha}\bigr)\leq M,\\
 \partial_\tau\mathcal JF_k=\mathcal JG_k,\qquad
 \mathcal J\in\{1,D_x,D_x^2,\partial_t\}.
 \end{gathered}
\]
Then a subsequence of $F_k$ converges locally in $\mathfrak X_{\alpha'}$ for every $0<\alpha'<\alpha$, uniformly over the parameter slices.
The limit has continuous parabolic jets on the closed triangle and inherits the global $\mathfrak X_\alpha$ bound.
A bounded sequence in $\X\alpha([0,T])$ has the corresponding local compactness without a parameter variable.
\end{lemma}

\begin{proof}[Proof of Theorem~\ref{thm:main}(iii)]\label{prop:stability}
First, the minimizers converge locally uniformly.
Indeed, let $\zeta_k=(t_k,x_k,p_k,P_k)\to\zeta$.
By compactness of $U$, every subsequence of $\chi_k(\zeta_k)$ has a convergent subsequence.
Passing to the limit in the minimizing inequality, using local uniform convergence of the Hamiltonians, shows that any such limit minimizes $H_d(\zeta,\cdot)$.
By uniqueness it must equal $\chi(\zeta)$.
This proves the assertion.

Fix $0<\gamma<\eta<1$ and $j\geq0$.
The radius in~\eqref{eq:V-apriori} is common to all $k$, so Lemma~\ref{lem:bootstrap} gives uniform estimates at exponent $\eta$.
Apply Lemma~\ref{lem:family-compactness} to $V_k,DV_k,q_k$ and
\[
 (F_k,G_k)=(\partial_\tau^i\Theta_k,\partial_\tau^{i+1}\Theta_k),
 \qquad 0\leq i\leq\max\{j,1\}.
\]
Along a common subsequence, these functions converge locally in the norms with exponent $\gamma$, uniformly over the parameter slices by~\eqref{eq:uniform-slice-interpolation}.
Passing to the limit in the integral identities in $\tau$ for the parabolic derivatives identifies the limits of the successive parameter derivatives.
In particular, if the limit of $\Theta_k$ is denoted by $\widetilde\Theta$, the limits of $V_k,DV_k,q_k$ are the diagonal values of $\widetilde\Theta,D\widetilde\Theta,\partial_\tau\widetilde\Theta$, respectively.

Writing $\widetilde V(t,x)=\widetilde\Theta(t,t,x)$, we see that $\widehat u_k\to\chi(t,x,\jett\widetilde V)$ locally uniformly.
We can therefore pass to the limit in~\eqref{eq:ehjb}.
By uniqueness, $\widetilde\Theta=\Theta$.
Since the same argument applies to every subsequence, the asserted convergence holds for the entire sequence.
\end{proof}

\subsection{A local condition on the minimizing selector}\label{sec:local-selector}

For discounted costs the terminal condition gives $\jett V(T,x)=\jett H(x)$, independently of the discount function.
To construct a solution near $T$, it is natural to require the condition on the minimizer only for $(p,P)$ near $\jett H(x)$.
The point is to show that the solution stays in this neighborhood without assuming any regularity of the feedback outside it.

\begin{corollary}\label{cor:local}
Let Assumption~\ref{ass:data} hold and let the costs be given by~\eqref{eq:discount-cost}.
Suppose that for some $\epsilon>0$ the minimizer of
\[
 u\mapsto \ell(t,x,u)+\tr(a(t,x,u)P)+b(t,x,u)\cdot p
\]
over $U$ is unique and Lipschitz continuous in $(t,x,p,P)$ on the set
\begin{equation}\label{eq:terminal-tube}
 T-\epsilon\leq t\leq T,\qquad x\in\R^n,\qquad |(p,P)-\jett H(x)|\leq\epsilon .
\end{equation}
Then there exists $a_0<T$ such that~\eqref{eq:ehjb} admits a unique bounded classical solution for $a_0\leq t\leq T$ and $0\leq\tau\leq t$.
On this domain the estimates in~\eqref{eq:target-bound} hold, and $D^2V$ and $\widehat u$ are jointly Lipschitz continuous.
\end{corollary}

On a terminal interval $[a_0,T]$, the equation with parameter $\tau$ is posed on $[\max\{a_0,\tau\},T]$.
For definiteness, extend the selector outside~\eqref{eq:terminal-tube} by any Borel minimizing selector.
Such a choice can be made by covering $U$ by finitely many compact subsets, retaining the first on which the minimum is attained, and repeating the construction with diameters tending to zero.
Each choice is Borel since the minimum over a fixed compact subset is continuous.

\begin{proof}
Recall that Lemmas~\ref{lem:endpoint} and~\ref{lem:trace} are independent of the selector.
Given $q$ satisfying~\eqref{eq:trace-bound} on $[a_0,T]$, extend it constantly to the left of $a_0$.
The extension preserves its H\"older bound.
Since $W^q(T,\cdot)=H$,~\eqref{eq:V-apriori} gives, for some $R>0$ and $0<\alpha<1$ independent of $a_0$ and $q$,
\begin{equation}\label{eq:jet-radius}
 \|\jett W^q(t,\cdot)-\jett H\|_\infty\leq R(T-t)^{\alpha/2},\qquad a_0\leq t\leq T .
\end{equation}
Choose $T-a_0<\epsilon$ so small that $R(T-a_0)^{\alpha/2}<\epsilon/2$.
In particular, this choice is uniform for discount functions with a common $C^4$ bound when the other data are fixed.
For fixed $(t,x)$ the entire segment joining two such pairs of spatial derivatives lies in~\eqref{eq:terminal-tube}.
To compare different points in Lemma~\ref{lem:envelope}, write $(p,P)=\jett H(x)+\zeta$ and use line segments in the variables $(t,x,\zeta)$, with $|\zeta|\leq\epsilon$.

Consequently, the estimates~\eqref{eq:volterra} and~\eqref{eq:trace-diff} apply on $[a_0,T]$.
The fixed point and the corresponding feedback are determined by the equations with $\tau\geq a_0$ alone.
With this feedback at hand, we then solve~\eqref{eq:Z} on $[a_0,T]$ for each $\tau<a_0$.

For uniqueness, let $\Theta$ be any bounded classical solution.
Lemma~\ref{lem:trace} and the comparison argument in Proposition~\ref{prop:apriori} give $V=W^q$ without appealing to continuity of the selector.
Thus~\eqref{eq:jet-radius} holds also for this solution.
In particular, the choice of selector outside~\eqref{eq:terminal-tube} is immaterial, and uniqueness follows as before.

Finally, the margin $\epsilon/2$ and boundedness of $D\jett H$ ensure that the segments used in the difference quotients in Lemmas~\ref{lem:bootstrap} and~\ref{lem:timejet} stay in~\eqref{eq:terminal-tube} for small increments.
This gives~\eqref{eq:target-bound} and the joint Lipschitz estimates for $D^2V$ and $\widehat u$, using Lemma~\ref{lem:fixed-feedback} also for $\tau<a_0$.
\end{proof}

The proof also gives a sufficient condition for global well-posedness.
Choose $R,\alpha$ in~\eqref{eq:jet-radius} for common primitive bounds on $[0,T]$.
It suffices that the minimizer be unique and Lipschitz continuous on
\begin{equation}\label{eq:jet-region}
 (t,x)\in\Q,\qquad |(p,P)-\jett H(x)|\leq R(T-t)^{\alpha/2}+\epsilon
\end{equation}
for some $\epsilon>0$.
Indeed, the region in~\eqref{eq:jet-region} is convex in the variables $(t,x,\zeta)$ by concavity of $(T-t)^{\alpha/2}$.
The margin $\epsilon$ again allows us to take the difference quotients used in the proof.

\ifregularity

\section{Regularity on and off the Diagonal}\label{sec:endpoint}

The estimate~\eqref{eq:target-bound} leaves the following question open.
On the diagonal we know that $D^2\Theta(t,t,x)=D^2V(t,x)$ is Lipschitz continuous in $x$.
Does the same conclusion hold if the first time variable is kept fixed at $\tau<t$?

Put $Y(\tau,t,x)=D^2\Theta(\tau,t,x)$ and $m(r)=r\log(e/r)$ for $0<r\leq1$.
We call a function log-Lipschitz continuous if its modulus of continuity is bounded by $Cm(r)$.
We say that $F$ satisfies the spatial Zygmund estimate if
\[
 |F(x+z)+F(x-z)-2F(x)|\leq C|z|,\qquad |z|\leq1 .
\]

\begin{theorem}\label{thm:optimal}
Let Assumptions~\ref{ass:data} and~\ref{ass:selector} hold.
Then $D^3V$ and $D^2\Theta(\tau)$ satisfy the spatial Zygmund estimate uniformly in $\tau,t$.
As functions of $t$, they are log-Lipschitz continuous for $t\leq T-\epsilon$ for each $\epsilon>0$ and $1/2$-H\"older continuous up to $T$, uniformly in $\tau,x$.
For $\tau\leq t\leq T$ and $r=|x-y|\in(0,1]$,
\begin{equation}\label{eq:main-space}
 \begin{aligned}
 |D^3V(t,x)-D^3V(t,y)|&\leq C m(r),\\
 |D^2\Theta(\tau,t,x)-D^2\Theta(\tau,t,y)|&\leq C\bigl[r+(t-\tau)m(r)\bigr].
 \end{aligned}
\end{equation}
These orders are optimal in general, even when $H_d$ is uniformly convex in $u$.
If $n=1$, both $D^3V$ and $D^2\Theta(\tau)$ are Lipschitz continuous in $x$.
\end{theorem}

In the second inequality of~\eqref{eq:main-space}, only the term containing the logarithm is multiplied by $t-\tau$.
The reason is the identity
\[
 D^2\Theta(\tau,t,x)=D^2V(t,x)-\int_\tau^t D^2Z_1(a,t,x)\,da .
\]
The first term is Lipschitz continuous in $x$.
The integrand has the logarithmic modulus which occurs in the limiting Schauder estimate (see, for example,~\cite{XJWang}).
The one-dimensional case is treated in Corollary~\ref{cor:box}, and sharpness is proved in Section~\ref{sec:example}.

Since the constant in~\eqref{eq:target-bound} depends on $\gamma$, we cannot simply let $\gamma$ tend to $1$.
Instead we estimate the spatial and time differences directly, using the fact that $Z_j(\tau)$ and $D_iV$ satisfy linear equations with the same second order part.

For $0<r\leq1$ and $0<\delta\leq\min\{1,T-t\}$, let
\[
 m_t(r)=r\left[1+\log^+\!\left(\frac{\sqrt{T-t}}r\right)\right],\qquad
 N(t,\delta)=m(\delta)+\frac{\delta}{\sqrt{T-t}} .
\]
Here $\log^+a=\max\{0,\log a\}$ for $a>0$ and $\log^+0=0$.
Note that $m_t(r)\leq C_T m(r)$, with $m_T(r)=r$.
Also, $N(t,\delta)\leq C_T\sqrt\delta$ on the whole interval, whereas $N(t,\delta)\leq C_\epsilon m(\delta)$ for $t\leq T-\epsilon$.
For a function $F$ of $(t,x)$, write
\[
 \begin{aligned}
 \Delta_z F(t,x)&=F(t,x+z)-F(t,x),\\
 \Delta_z^2F(t,x)&=F(t,x+z)+F(t,x-z)-2F(t,x),\\
 \delta_t F(t,x)&=F(t+\delta,x)-F(t,x),
 \end{aligned}
\]
where the evaluation time $\tau$ is kept fixed whenever $F$ depends on $\tau$. In what follows, $r=|z|$.

\subsection{A linear equation with Lipschitz coefficients}
\begin{lemma}\label{lem:endpoint-linear}
Let $I=[a_0,T]$, $a_0<T$, and let $w\in\X\eta(I)$ for some $0<\eta<1$ solve
\begin{equation}\label{eq:linear-lip}
 \begin{cases}
 w_t+\tr(AD^2w)+B\cdot Dw=f,&a_0\leq t<T,\\
 w(T,\cdot)=\varphi.
 \end{cases}
\end{equation}
Suppose $\lambda I_n\leq A\leq\Lambda I_n$, $A,B,f$ are bounded and jointly Lipschitz in $(t,x)$, and $\varphi\in C_b^3(\R^n)$. Then
\begin{equation}\label{eq:mixed-lip}
 \|\delta_t Dw(t)\|_\infty\leq C\delta,\qquad
 |w_t(t,x)-w_t(t,y)|\leq C |x-y|,
\end{equation}
and, for $F=D^2w$,
\begin{align}
 |\Delta_z^2 F|&\leq C r,\qquad |\Delta_z F|\leq C m_t(r),\label{eq:end-space}\\
 |\delta_t F|+|\delta_t w_t|&\leq C N(t,\delta).\label{eq:end-time}
\end{align}
The constants depend only on $n,T,\lambda,\Lambda,\eta$, the above bounds and $\|w\|_{\X\eta(I)}$.
\end{lemma}
\begin{proof}
We first estimate the spatial differences of $D^2w$.
The estimate for the second difference will give the time regularity up to $T$.
To improve this estimate away from $T$, we shall apply the same representation formula to the time difference of $w$.

\emph{Step 1. A representation formula.}
Fix $x_0\in\R^n$.
We freeze the diffusion matrix at $x_0$, allowing it to vary with time.
For $s>t$, let $P_{t,s}^0$ denote convolution with the centered Gaussian density $p_{t,s}^0$ of covariance $2\int_t^s A(v,x_0)\,dv$.
By uniform ellipticity and a change of variables, with $\rho=s-t$, we have
\begin{equation}\label{eq:gauss-moment}
 \int_{\R^n}|D^k p_{t,s}^0(y)|\,|y|^\nu\,dy
 \leq C \rho^{(\nu-k)/2},\qquad 0\leq k\leq4,\quad 0\leq\nu\leq4 .
\end{equation}
If $v_t+\tr(AD^2v)=H$ on $[t,S]$, integration of $\partial_s(P_{t,s}^0v(s))$ gives
\begin{align}
 v(t,y)&=P_{t,S}^0 v(S)(y)-\int_t^S P_{t,s}^0 H_0(s)(y)\,ds,
 \label{eq:frozen}\\
 H_0(s,y)&=H(s,y)+\tr\bigl((A(s,x_0)-A(s,y))D^2v(s,y)\bigr).
 \notag
\end{align}
In taking spatial differences in~\eqref{eq:frozen}, we use the same $x_0$ at all the points involved.
If $H_0$ is uniformly $\eta$-H\"older continuous in space, we may differentiate the integral twice in $y$.
Indeed, since $\int_{\R^n}D^2p_{t,s}^0(\xi)\,d\xi=0$, we may subtract $H_0(s,y)$ from the integrand in the convolution.
By~\eqref{eq:gauss-moment}, the resulting bound is $C\rho^{-1+\eta/2}$, which is integrable at $\rho=0$.

\emph{Step 2. Spatial differences.}
Take $v=w$, $S=T$ and $H=f-B\cdot Dw$.
Note that $H$ is Lipschitz continuous in space.
In taking the difference of the last term in $H_0$, the difference of $D^2w$ is multiplied by $A(s,x_0)-A(s,y)$.
Hence,
\begin{equation}\label{eq:frozen-increment}
 |H_0(s,\xi)-H_0(s,y)|
 \leq L|\xi-y|+M|y-x_0|\,|\xi-y|^\eta
\end{equation}
where $L,M\leq C$.
We distinguish these constants since they will play different roles near $T$.
For $|y-x_0|\leq r$ and $k=2,3,4$, subtracting $H_0(s,y)$ as above yields
\[
 |D^kP_{t,s}^0H_0(s)(y)|\leq C\bigl(L\rho^{(1-k)/2}
                                      +Mr\rho^{(\eta-k)/2}\bigr).
\]
For $0<\rho\leq r^2$, we estimate the Hessian at each point separately.
Integration of the preceding bound with $k=2$ gives $C(Lr+Mr^{1+\eta})$.
For $\rho>r^2$, we apply the mean value theorem once or twice, according as we take the first or the second difference.
The corresponding bounds are
\[
 Cr^i\int_{r^2}^{T-t}\bigl(L\rho^{-(1+i)/2}
            +Mr\rho^{(\eta-2-i)/2}\bigr)\,d\rho
 \leq C\begin{cases}
 Lm_t(r)+Mr^{1+\eta},&i=1,\\
 Lr+Mr^{1+\eta},&i=2,
 \end{cases}
\]
where the integral is taken to be zero if $T-t\leq r^2$.
The logarithm occurs only in the first difference, through the integral of $\rho^{-1}$.
Since $D^2\varphi$ is Lipschitz continuous, the terminal term contributes at most $Cr$ in either case.
This proves~\eqref{eq:end-space}.

\emph{Step 3. Time differences up to $T$.}
Let $S=t+\delta$ in~\eqref{eq:frozen}.
By the symmetry of the Gaussian, we can use the estimate for the second spatial difference in~\eqref{eq:end-space} to obtain
\[
 |(P_{t,S}^0-I)D^2w(S)(x_0)|
 \leq \tfrac12\int_{\R^n}p_{t,S}^0(y)|\Delta_y^2D^2w(S,x_0)|\,dy
 \leq C\sqrt{\delta}.
\]
For $|y|>1$ we have used the boundedness of $D^2w$.
On the other hand, taking $y=x_0$ in~\eqref{eq:frozen-increment} eliminates the term containing $M$.
Thus, the contribution of the integral in~\eqref{eq:frozen} is bounded by $C\int_0^\delta\rho^{-1/2}\,d\rho$.
Consequently, $|\delta_t D^2w|\leq C\sqrt{\delta}$.

\emph{Step 4. Time differences of the gradient.}
We first show that
\begin{equation}\label{eq:terminal-grad}
 \|Dw(t)-D\varphi\|_\infty\leq C(T-t).
\end{equation}
In fact, the spatial difference quotients of $w-\varphi$ vanish at $T$.
Their equations have uniformly bounded right-hand sides, by the spatial Lipschitz continuity of $A,B,f$, the boundedness of $Dw,D^2w$ and the fact that $\varphi\in C_b^3(\R^n)$.
Applying the maximum principle and letting the spatial increment tend to zero, we obtain~\eqref{eq:terminal-grad}.

Next, let $S=T-\delta>a_0$ and write $[F]_\delta(s)=F(s+\delta)-F(s)$. For $v=[w]_\delta$ on $[a_0,S]$, we have
\[
 \begin{aligned}
 v_s+\tr(A(s)D^2v)+B(s)\cdot Dv&=G(s),\\
 G(s)&=[f]_\delta(s)-\tr\big([A]_\delta(s)D^2w(s+\delta)\big)\\
 &\quad-[B]_\delta(s)\cdot Dw(s+\delta).
 \end{aligned}
\]
It follows that $\|G\|_\infty\leq C\delta$. Also, $\|Dv(S)\|_\infty\leq C\delta$ by~\eqref{eq:terminal-grad}.

Let $M(s)=\|Dv(s)\|_\infty$ and take $H=G-B\cdot Dv$ in~\eqref{eq:frozen}.
The term arising from freezing $A$ contains $D^2v$, for which Step~3 gives only a bound of order $\sqrt\delta$.
We integrate by parts once to express the bound in terms of $M(s)$.
For $k=1,2$, this gives
\begin{align}
 &\left|D^kP_{t,s}^0
   \big[\tr\big((A(s,x_0)-A(s,\cdot))D^2v(s)\big)\big](x_0)\right|
 \notag\\
 &\quad\leq C M(s)\int_{\R^n}
   \bigl(|D^{k+1}p_{t,s}^0(y)|\,|y|+|D^kp_{t,s}^0(y)|\bigr)\,dy
 \leq C M(s)\rho^{-k/2}.
 \label{eq:commutator}
\end{align}
The integration by parts is justified since the weak spatial derivatives of $A$ are bounded.
Differentiating~\eqref{eq:frozen} once and using~\eqref{eq:commutator} with $k=1$, we obtain
\[
 M(t)\leq C_T\delta+C\int_t^S (s-t)^{-1/2}M(s)\,ds .
\]
Substituting this inequality into itself and noting that
\[
 \int_t^s(l-t)^{-1/2}(s-l)^{-1/2}\,dl=\pi,
\]
we have $M(t)\leq C_T\delta+C\int_t^S M(s)\,ds$.
Gronwall's inequality yields $M(t)\leq C_T\delta$.
For $S=a_0$ this follows directly from~\eqref{eq:terminal-grad}.
Hence $v/\delta$ is Lipschitz continuous in space with a constant independent of $\delta$.
Letting $\delta\downarrow0$, we obtain the second estimate in~\eqref{eq:mixed-lip}, which extends to $T$ by continuity.

\emph{Step 5. The interior time modulus.}
If $T-t\leq2\delta$, Step~3 suffices since $\sqrt{\delta}\leq\sqrt{2}\delta/\sqrt{T-t}$.
Let $T-t>2\delta$.
Taking two spatial derivatives in~\eqref{eq:frozen} for the function $v$ in Step~4, we estimate the terminal term by
\[
 C(S-t)^{-1/2}\|Dv(S)\|_\infty\leq C\delta/\sqrt{T-t}.
\]
For the integral term,~\eqref{eq:commutator} with $k=2$ and the bounds on $G,Dv$ give $C\delta/\rho$ for the integrand.
We use this estimate only for $\rho\geq\delta^2$.
For smaller values of $\rho$ we use the cancellation of $D^2p_{t,s}^0$ together with
\[
 |H_0(s,y)-H_0(s,x_0)|
 \leq C\bigl(|y-x_0|+\delta|y-x_0|^\eta\bigr).
\]
Indeed, $[A]_\delta$ has a uniform spatial Lipschitz bound and is of order $\delta$ in the supremum norm.
The two terms on the right thus account for the spatial difference of $[A]_\delta(s)D^2w(s+\delta)$.
All other differences are bounded by $C|y-x_0|$.
By~\eqref{eq:gauss-moment}, the integral term is bounded by
\[
 C\int_0^{\delta^2}(\rho^{-1/2}+\delta\rho^{-1+\eta/2})\,d\rho
       +C\delta\int_{\delta^2}^{S-t}\frac{d\rho}{\rho}
 \leq C_T m(\delta).
\]
This proves~\eqref{eq:end-time} for $D^2w$. The estimate for $w_t$ now follows from~\eqref{eq:linear-lip} and~\eqref{eq:mixed-lip}.
\end{proof}

\subsection{The estimates for the equilibrium HJB equation}\label{sec:gap}
\begin{proof}[Proof of the estimates in Theorem~\ref{thm:optimal}]
We shall apply Lemma~\ref{lem:endpoint-linear} with $\eta=1/2$ successively to the following functions
\begin{equation}\label{eq:endpoint-fields}
 w=Z_j(\tau),\quad 0\leq\tau<T,\quad j\geq0,\qquad
 \hbox{or}\quad w=D_iV,\quad 1\leq i\leq n ,
\end{equation}
on $[\tau,T]$ and $[0,T]$, respectively.
We begin with $Z_j(\tau)$.
By Lemmas~\ref{lem:envelope} and~\ref{lem:timejet}, the functions $a,b,\partial_\tau^jg$ evaluated at $\widehat u$ in~\eqref{eq:Z} are jointly Lipschitz continuous in $(t,x)$.
The remaining bounds follow from~\eqref{eq:target-bound}, uniformly in $\tau$.

To apply the lemma to $D_iV$, we need the Lipschitz continuity of $D_iq$.
Recall that $Dq(t,x)=DZ_1(t,t,x)$.
For $t<s$, with the spatial argument suppressed, we have
\[
 Dq(s)-Dq(t)
 =\int_t^s DZ_2(a,s)\,da+DZ_1(t,s)-DZ_1(t,t).
\]
The first term is bounded by $C(s-t)$ by~\eqref{eq:target-bound}, and the remaining difference has the same bound by~\eqref{eq:mixed-lip} applied to $Z_1(t)$.
Since $D^2q$ is bounded, $Dq$ is jointly Lipschitz continuous.
Thus the right-hand side $D_iq-\BB_{x_i}(t,x,\jett V)$ in the equation for $D_iV$ is jointly Lipschitz continuous as well.
This proves~\eqref{eq:mixed-lip}--\eqref{eq:end-time} for both choices in~\eqref{eq:endpoint-fields}.

Taking $j=0$ gives the asserted regularity of $D^2\Theta(\tau)$, but does not show how the estimate improves as $\tau$ approaches $t$.
For this, we use the identity
\begin{equation}\label{eq:gap-id}
 D^2\Theta(\tau,t,x)=D^2V(t,x)-\int_\tau^t D^2 Z_1(a,t,x)\,da .
\end{equation}
Since $D^2V$ is jointly Lipschitz continuous and
\[
 |\Delta_z^2D^2V(t,x)|=\left|\int_0^1\Delta_z D^3V(t,x-\theta z)[z]\,d\theta\right|
 \leq C r\,m_t(r),
\]
we obtain from~\eqref{eq:end-space} and~\eqref{eq:end-time} for $Z_1$
\begin{align}
 |\Delta_z D^2\Theta(\tau,t,x)|
 &\leq C\bigl[r+(t-\tau)m_t(r)\bigr], \label{eq:gap-space}\\
 |\Delta_z^2 D^2\Theta(\tau,t,x)|
 &\leq C\bigl[r\,m_t(r)+(t-\tau)r\bigr], \label{eq:gap-zyg}\\
 |\delta_t D^2\Theta(\tau,t,x)|
 &\leq C\bigl[\delta+(t-\tau)N(t,\delta)\bigr]. \label{eq:gap-time}
\end{align}
In deriving~\eqref{eq:gap-time}, the change in the upper limit in~\eqref{eq:gap-id} contributes at most $C\delta$.
We have thus proved~\eqref{eq:main-space} and the corresponding time estimates.
The improvement for $n=1$ will follow from Corollary~\ref{cor:box}.
\end{proof}

\subsection{An estimate near the terminal time}\label{sec:compat}
For the cost functional~\eqref{eq:discount-cost}, the estimate improves further as $t$ approaches $T$.

\begin{theorem}\label{thm:discount-upper}
Let Assumptions~\ref{ass:data} and~\ref{ass:selector} hold and suppose that the costs are given by~\eqref{eq:discount-cost}.
Take $j=1$ in general and $j=2$ if $H=0$.
Then, for $\tau\leq t\leq s\leq T$ and $0<r=s-t+|x-y|\leq1$,
\begin{equation}\label{eq:discount-joint}
 |Y(\tau,s,y)-Y(\tau,t,x)|\leq C\bigl[r+(t-\tau)(T-t)^j m(r)\bigr].
\end{equation}
The powers $j=1,2$ are both optimal, even for $d(s)=(1+\kappa s)^{-1}$, $\kappa>0$. Moreover,
\[
 \sup_{0\leq\tau\leq t}\|D^2\Theta(\tau,t,\cdot)-D^2h(\tau,\cdot)\|_\infty\leq C(T-t),\qquad 0\leq t\leq T.
\]
\end{theorem}

We first prove the estimate with $j=1$ under a more general compatibility condition.
The improvement for $H=0$ will follow by estimating the contribution of the running cost separately in Sections~\ref{sec:running} and~\ref{sec:moving}.
The examples in Section~\ref{sec:sharp-discount} show why the powers of $T-t$ cannot be increased.

The factor $t-\tau$ in~\eqref{eq:gap-space} comes from the fact that $\Theta(t,t,\cdot)=V(t,\cdot)$.
For discounted costs there is another relation, this time at $T$.
Indeed, the running cost at $T$ and the terminal cost are multiplied by the same factor $\mathcal D(\tau,T)$.
As we shall see, this gives an additional factor $T-t$ in the estimate.

To formulate the compatibility condition, let $\phi=h(T,\cdot)$ and let $\omega$ be a smooth function with $\omega(T)=1$. Define
\[
 \mathcal K(\tau,t,x,u)
 =\HH(\tau,t,x,u,\jett h(\tau,x))-
        \omega(\tau)\HH(t,t,x,u,\jett\phi(x)).
\]
We assume that
\begin{equation}\label{eq:terminal-compat}
 \mathcal K(\tau,T,x,u)\ \text{is independent of }u\in U
 \quad\text{for all }(\tau,x)\in\Q .
\end{equation}

\begin{proposition}\label{thm:compatible}
Let Assumptions~\ref{ass:data} and~\ref{ass:selector} hold.
Suppose that~\eqref{eq:terminal-compat} holds for some $\omega$ as above.
Then, with $\mu(\tau,t)=(t-\tau)(T-t)$,
\begin{align}
 |\Delta_z D^2\Theta(\tau,t,x)|&\leq C\bigl[r+\mu(\tau,t)m_t(r)\bigr],\label{eq:compat-space}\\
 |\Delta_z^2D^2\Theta(\tau,t,x)|&\leq C\bigl[r\,m_t(r)+\mu(\tau,t)r\bigr],\label{eq:compat-zyg}\\
 |\delta_t D^2\Theta(\tau,t,x)|&\leq C\bigl[\delta+\mu(\tau,t)m(\delta)\bigr].\label{eq:compat-time}
\end{align}
The same estimates hold for $D^2Z_j$, $j\geq1$, with $\mu(\tau,t)$ replaced by $T-t$.
The constants may additionally depend on finitely many bounds for $\omega$ and on $j$.
\end{proposition}
\begin{proof}
It suffices to establish the estimates for $Z_j$ with $j\geq1$.
The desired estimates for $\Theta$ will then follow from~\eqref{eq:gap-id}.

\emph{Step 1. Use of the compatibility condition.}
Fix $j\geq1$ and $\tau<T$.
Subtracting the terminal value of $Z_j(\tau)$ gives a function vanishing at $T$.
To take advantage of~\eqref{eq:terminal-compat}, we also subtract a multiple of $V-\phi$.
More precisely, let
\begin{equation}\label{eq:remainder}
 R(\tau,t,x)=Z_j(\tau,t,x)-\partial_\tau^j h(\tau,x)
                   -\omega^{(j)}(\tau)(V(t,x)-\phi(x)).
\end{equation}
By~\eqref{eq:Z} and~\eqref{eq:V},
\[
 \begin{cases}
 R_t+\LL_t^{\widehat u}R
   =-\omega^{(j)}(\tau)q-\partial_\tau^j\mathcal K(\tau,t,x,\widehat u),\\
 R(\tau,T,x)=0 .
 \end{cases}
\]
By~\eqref{eq:terminal-compat}, the value of $\partial_\tau^j\mathcal K(\tau,T,x,u)$ is independent of $u$.
Fix any $u_0\in U$.
The right-hand side of the above equation can be written as $f_0(\tau,t,x)+(T-t)f_1(\tau,t,x)$, where
\begin{equation}\label{eq:compatible-source}
 \begin{aligned}
 f_0(\tau,t,x)&=-\omega^{(j)}(\tau)q(t,x)-\partial_\tau^j\mathcal K(\tau,T,x,u_0),\\
 f_1(\tau,t,x)&=\int_0^1\partial_t\partial_\tau^j\mathcal K
    \big(\tau,t+\theta(T-t),x,\widehat u(t,x)\big)\,d\theta.
 \end{aligned}
\end{equation}
Note that the control in the integral is kept fixed at $\widehat u(t,x)$.
Hence $f_1$ is bounded and jointly Lipschitz continuous.
The term $f_0$ has more spatial regularity.
In fact, by Section~\ref{sec:gap} and $q(t,x)=Z_1(t,t,x)$, $Df_0$ is Lipschitz continuous in time, $D^2f_0$ is bounded and
\[
 |\Delta_zD^2f_0|\leq Cm_t(r),\qquad |\Delta_z^2D^2f_0|\leq Cr .
\]

\emph{Step 2. Size of the Hessian.}
In the remainder of the proof we suppress the parameter $\tau$.
Let $A=a(t,x,\widehat u)$, $B=b(t,x,\widehat u)$ and $L(s)=\|D^2R(s)\|_\infty$.
Since $R(T)=0$, by~\eqref{eq:terminal-grad}, $\|DR(s)\|_\infty\leq C(T-s)$.
We apply~\eqref{eq:frozen} to $R$ with $S=T$.
For the term involving $f_0$, we can pass both spatial derivatives under the convolution to $f_0$, giving a bound of $C(T-t)$.
For the remaining terms, note that
\[
 [(T-s)f_1(s)-B(s)\cdot DR(s)]_{x;1}
       \leq C\bigl(T-s+\|D^2R(s)\|_\infty\bigr),
\]
where $[\,\cdot\,]_{x;1}$ denotes the spatial Lipschitz seminorm.
Also, the term arising from freezing $A$ is bounded by $C|y-x_0|L(s)$.
It follows from~\eqref{eq:gauss-moment} that
\[
 L(t)\leq C_T(T-t)+C\int_t^T (s-t)^{-1/2}L(s)\,ds .
\]
Iterating once as in Step~4 of the proof of Lemma~\ref{lem:endpoint-linear} and applying Gronwall's inequality, we obtain $L(t)\leq C_T(T-t)$.

\emph{Step 3. Weighted spatial differences.}
Fix $\tau\leq t<T$, and let
\[
 d_0=T-t,\qquad M=\sup_{t\leq s\leq T}[D^2R(s)]_{x;\eta},\qquad \eta=1/2.
\]
We already know from~\eqref{eq:target-bound} that $M$ is finite.
We shall show that $M\leq Cd_0$.
For any $l\in[t,T)$, apply~\eqref{eq:frozen} on $[l,T]$.
Since $m_s(r)\leq m_t(r)$ for $s\geq t$, Step~1 gives the bounds $Cd_0m_t(r)$ and $Cd_0r$ for the contributions of $f_0$ to the first and second differences of $D^2R(l)$, respectively.
By Step~2, the remaining terms satisfy~\eqref{eq:frozen-increment} with the two constants there replaced by $Cd_0$ and $CM$, respectively.
As in Step~2 of the proof of Lemma~\ref{lem:endpoint-linear}, we obtain
\begin{align*}
 |\Delta_z D^2R(l,x_0)|&\leq C d_0 m_t(r)+C M r^{1+\eta},\\
 |\Delta_z^2D^2R(l,x_0)|&\leq C d_0 r+C M r^{1+\eta}.
\end{align*}
Choose $0<r_0\leq1$ so that $Cr_0\leq1/2$.
For $r\leq r_0$, divide the first inequality by $r^\eta$ and use the boundedness of $m_t(r)/r^\eta$.
For $r>r_0$, use the estimate for $L$ in Step~2.
Taking the supremum gives $M\leq Cd_0+M/2$, as desired.
Substituting this bound into the above two inequalities with $l=t$ gives
\begin{equation}\label{eq:weighted-space}
 |\Delta_z D^2R(t,x)|\leq C(T-t)m_t(r),\qquad
 |\Delta_z^2D^2R(t,x)|\leq C(T-t)r .
\end{equation}

\emph{Step 4. Weighted time differences.}
Let $S=T-\delta$, $[F]_\delta(s)=F(s+\delta)-F(s)$ and $v=[R]_\delta$ on $[t,S]$. By Step~2 and~\eqref{eq:mixed-lip},
\[
 \|D^2v(S)\|_\infty+\sup_{t\leq s\leq S}\|Dv(s)\|_\infty\leq C\delta .
\]
Taking the time difference in the equation for $R$, we have
\[
 \begin{aligned}
 v_s+\LL_s^{\widehat u}v&=P+Q,\\
 P&=[f_0]_\delta-\delta f_1(s),\\
 Q&=(S-s)[f_1]_\delta-\tr\big([A]_\delta D^2R(s+\delta)\big)
                      -[B]_\delta\cdot DR(s+\delta).
 \end{aligned}
\]
We distinguish $P$ and $Q$ since the spatial Lipschitz seminorm of $P$ is of order $\delta$, while each term of $Q$ contains a factor of order $d_0$.
Indeed, the Lipschitz continuity of $Df_0$ in time gives $[P(s)]_{x;1}\leq C\delta$.
By Steps~2 and~3, for $t\leq s\leq S$,
\begin{align*}
 \|Q(s)\|_\infty&\leq C d_0\delta,\\
 |Q(s,y)-Q(s,x_0)|&\leq C d_0\bigl(|y-x_0|+\delta|y-x_0|^\eta\bigr).
\end{align*}
Apply~\eqref{eq:frozen} on $[l,S]$ for $l\in[t,S)$.
For $Q$ we use the second bound if $s-l<\delta^2$ and the first otherwise.
As in Step~5 of the proof of Lemma~\ref{lem:endpoint-linear}, this gives a bound of $C_Td_0m(\delta)$.
The terminal term and $P$ each contribute at most $C_T\delta$.
Estimating the drift and the error from freezing $A$ as in Step~2, we obtain
\[
 \|D^2v(l)\|_\infty\leq C_T(\delta+d_0m(\delta))
       + C\int_l^S(s-l)^{-1/2}\|D^2v(s)\|_\infty\,ds .
\]
Consequently, by the same iteration as in Step~2,
\begin{equation}\label{eq:weighted-time}
 \|\delta_t D^2R(t)\|_\infty\leq C_T[\delta+(T-t)m(\delta)].
\end{equation}

Returning to~\eqref{eq:remainder}, we recall that $D^2V$ is jointly Lipschitz continuous and $|\Delta_z^2D^2V|\leq Crm_t(r)$.
Thus,~\eqref{eq:weighted-space} and~\eqref{eq:weighted-time} give the desired estimates for $D^2Z_j$.
Finally, integrating the estimates for $D^2Z_1$ over $[\tau,t]$ in~\eqref{eq:gap-id} gives the factor $(t-\tau)(T-t)$.
For the time difference, the integral over $[t,t+\delta]$ is bounded by $C\delta$.
This completes the proof.
\end{proof}

\begin{proof}[Proof of Theorem~\ref{thm:discount-upper} for $j=1$]\label{cor:discount}
In the case of~\eqref{eq:discount-cost}, we take $\omega(\tau)=\mathcal D(\tau,T)$.
Then $\mathcal K(\tau,T,x,u)=0$ for every $u\in U$.
By Proposition~\ref{thm:compatible}, we may apply~\eqref{eq:compat-space} at time $t$ and then~\eqref{eq:compat-time} at the point $y$ to obtain~\eqref{eq:discount-joint}.
In particular, for $\delta=T-t\leq1$, the right-hand side of~\eqref{eq:compat-time} is bounded by $C_T(T-t)$, which gives the estimate at $T$.
For $T-t>1$, this follows from~\eqref{eq:target-bound}.
The improvement when $H=0$ will be proved in Sections~\ref{sec:running} and~\ref{sec:moving}.
\end{proof}

For a stationary weight with $d(0)\ne0$, the normalization $d(0)=1$ is obtained by replacing $(d,\ell,H)$ with $(d/d(0),d(0)\ell,d(0)H)$ in~\eqref{eq:discount-cost}.
If $d(0)=0$, the estimates for general costs still apply under Assumptions~\ref{ass:data} and~\ref{ass:selector}.

\section{Spatial Lipschitz Continuity}\label{sec:criterion}

There are two reasons why the logarithmic term in~\eqref{eq:main-space} may disappear.
The local behavior of the strategy may force cancellation in the heat kernel representation.
Alternatively, the two evaluations of the same strategy may be proportional.
We examine these possibilities in turn.

\subsection{A necessary and sufficient condition}
In the proof of Lemma~\ref{lem:endpoint-linear}, the logarithm came from integrating a bound of order $1/s$ over $[r^2,T-t]$.
To determine when cancellation occurs, we examine the integrand before taking its absolute value.

Let $w$ be one of the functions in~\eqref{eq:endpoint-fields}. Fix $(t,x)$ and let
\[
 u_0=\widehat u(t,x),\qquad A_0=a(t,x,u_0).
\]
In the equation for $w$, the terms depending explicitly on the control are $\LL_t^u w+C_w$.
Denote the negative of their derivative with respect to $u$ at $u_0$ by $\ell_w$.
More precisely, let
\begin{equation}\label{eq:ell-w}
 \begin{aligned}
 \ell_w(t,x)&=-D_u\bigl\{\LL^u_t w(t,x)+C_w(t,x,u)\bigr\}\big|_{u=u_0},\\
 C_w(t,x,u)&=
 \begin{cases}
  \partial_\tau^j g(\tau,t,x,u),&w=Z_j(\tau),\\
  \partial_{x_i}H_d((t,x,\jett V),u),&w=D_iV .
 \end{cases}
 \end{aligned}
\end{equation}
Both partial derivatives are taken with the spatial jets held fixed.
Let $P_s^A$ denote convolution with the centered Gaussian density of covariance $2sA$ for a positive definite matrix $A$.
For $0<r\leq1$, define
\begin{equation}\label{eq:criterion-tensor}
 \mathcal T_w(t,x,r)=
  \int_{r^2}^{T-t}D^3P_s^{A_0}
           [\ell_w(t,x)\cdot\widehat u(t,\cdot)](x)\,ds,
\end{equation}
where $A_0$ and $\ell_w(t,x)$ are held fixed in the convolution.
We set $\mathcal T_w(t,x,r)=0$ if $r^2\geq T-t$.
The following result shows that the possible logarithmic term is entirely determined by~\eqref{eq:criterion-tensor}.

\begin{proposition}\label{thm:criterion}
Let Assumptions~\ref{ass:data} and~\ref{ass:selector} hold.
For each $w$ in~\eqref{eq:endpoint-fields}, we have, uniformly in $(t,x)$ and the evaluation time $\tau$,
\begin{equation}\label{eq:criterion-estimate}
 \bigl|\Delta_z D^2w(t,x)+\mathcal T_w(t,x,|z|)[z]\bigr|
 \leq C |z|,\qquad 0<|z|\leq1 ,
\end{equation}
where $[z]$ denotes contraction of one tensor index with $z$. Consequently
\[
 \sup_{0<|z|\leq1}\frac{|\Delta_z D^2w(t,x)|}{|z|}<\infty
 \quad\Longleftrightarrow\quad
 \sup_{0<r\leq1}|\mathcal T_w(t,x,r)|<\infty .
\]
The equivalence also holds uniformly over any collection of points and slices for a fixed derivative order.
\end{proposition}
\begin{proof}
Write the equation for $w$ in the form~\eqref{eq:linear-lip}, as in Section~\ref{sec:gap}.
We use~\eqref{eq:frozen} with $x_0=x$, $H=f-B\cdot Dw$, and denote the time elapsed from $t$ by $s$.
Let $r=|z|$.
By Step~2 of the proof of Lemma~\ref{lem:endpoint-linear}, the terminal term and the integral over $0<s\leq r^2$ contribute at most $Cr$ to $\Delta_zD^2w(t,x)$.
For $s>r^2$, applying Taylor's formula gives
\begin{equation}\label{eq:criterion-taylor}
 \Delta_z D^2w(t,x)=
 -\int_{r^2}^{T-t}D^3P^0_{t,t+s}H_0(t+s)(x)[z]\,ds+O(r).
\end{equation}
Indeed, for $|y|\leq r\leq\sqrt{s}$, the bound in that step gives $|D^4P^0_{t,t+s}H_0(t+s)(x+y)|\leq C_Ts^{-3/2}$.
Thus, the remainder is bounded by $C_T r^2\int_{r^2}^\infty s^{-3/2}\,ds=2C_T r$.

We claim that there exist an affine function $p$ and an exponent $0<\eta<1$ such that, for $0<s\leq\min\{1,T-t\}$,
\begin{equation}\label{eq:criterion-remainder}
 \begin{aligned}
 H_0(t+s,x+y)&=p(y)+\ell_w(t,x)\cdot\widehat u(t,x+y)+R(s,y),\\
 |R(s,y)|&\leq C\bigl(s+|y|^{1+\eta}+s^{\eta/2}|y|\bigr).
 \end{aligned}
\end{equation}
To see this, we first replace $t+s$ by $t$ in $f-B\cdot Dw$.
By~\eqref{eq:mixed-lip} this introduces an error of order $s$.
In the term
\[
 \tr\big((A(t+s,x)-A(t+s,x+y))D^2w(t+s,x+y)\big)
\]
we replace $D^2w(t+s,x+y)$ by $D^2w(t,x)$.
Since the matrix difference is bounded by $C|y|$, the error is bounded by $C(|y|^{1+\eta}+s^{\eta/2}|y|)$.
Replacing $t+s$ by $t$ in the two matrices gives a further error of order $s$.

It remains to expand the resulting expression in space.
By~\eqref{eq:target-bound}, $Dw,\jett V,Dq$ are of class $C^{1+\eta}$ in $x$.
We retain the increment $\widehat u(t,x+y)-u_0$ in the first order expansion of the coefficients.
Its coefficient is precisely $\ell_w(t,x)$ in~\eqref{eq:ell-w}, while the other first order terms are linear in $y$.
In the control variable, the remainder is $O(|y|^2)$ for $|y|\leq1$, as follows by integrating along the Lipschitz curve $\theta\mapsto\widehat u(t,x+\theta y)$ as in Lemma~\ref{lem:envelope}.
For $|y|>1$, boundedness of the data and the linear growth of $p$ suffice.
This proves~\eqref{eq:criterion-remainder}.

The convolution of $D^3p^0_{t,t+s}$ with the affine function $p$ vanishes.
By~\eqref{eq:gauss-moment}, the contribution of $R$ before contraction with $z$ is bounded by $C(s^{-1/2}+s^{-1+\eta/2})$, which is integrable at zero.
Hence only the term containing $\widehat u$ remains to be considered.

Finally, write $P^0_{t,t+s}=P_s^{A_s}$, where $A_s=s^{-1}\int_0^s A(t+l,x)\,dl$.
Then $|A_s-A_0|\leq Cs$.
For a Lipschitz continuous function $b_0$, we have
\[
 |D^3(P_s^{A_s}-P_s^{A_0})b_0(x)|
 \leq C |A_s-A_0|s^{-1}[b_0]_{x;1}.
\]
This follows by subtracting $b_0(x)$ in the convolution and differentiating the rescaled Gaussian density with respect to the matrix argument.
Taking $b_0=\ell_w(t,x)\cdot\widehat u(t,\cdot)$, we see that the error in replacing $A_s$ by $A_0$ is bounded after integration in $s$.
The part of the integral with $s\geq1$ is also bounded.
Substitution into~\eqref{eq:criterion-taylor} gives~\eqref{eq:criterion-estimate}.

If $\mathcal T_w$ is bounded, the desired Lipschitz estimate follows immediately.
Conversely, taking $z=re_i$ for each coordinate vector $e_i$ yields a bound for every component of $\mathcal T_w$.
\end{proof}

In applications the first order term of the feedback at a given point is often positively homogeneous, although it need not be linear.
In this case one can compute the coefficient of the logarithmic term explicitly.

\begin{corollary}\label{cor:tangent}
Suppose, at a fixed $(t,x)$ with $t<T$, there is a Lipschitz map $U_0:\R^n\to\R^m$ positively homogeneous of degree one such that
\[
 \widehat u(t,x+y)=u_0+U_0(y)+O(|y|^{1+\eta})
 \quad\text{as }y\to0
\]
for some $\eta>0$. Then, with the frozen quantities of~\eqref{eq:ell-w},
\[
 \Delta_z D^2 w(t,x)
 =-2\log(1/|z|)\,
   D^3P_1^{A_0}[\ell_w\cdot U_0](0)[z]+O_{t,x}(|z|).
\]
In particular the pointwise spatial Lipschitz bound holds exactly when this third derivative tensor vanishes.
\end{corollary}
\begin{proof}
The constant $u_0$ makes no contribution to~\eqref{eq:criterion-tensor}.
By~\eqref{eq:gauss-moment} and Gaussian decay, the remainder contributes $O(s^{-1+\eta/2})$ to the integrand near zero.
On the other hand, by homogeneity,
\[
 D^3P_s^{A_0}[\ell_w\cdot U_0](0)
 =s^{-1}D^3P_1^{A_0}[\ell_w\cdot U_0](0).
\]
For $r^2<T-t$, integration of $s^{-1}$ gives $2\log(1/r)+\log(T-t)$. The conclusion follows from~\eqref{eq:criterion-estimate}.
\end{proof}

\subsection{One-dimensional states and box constraints}
In one space dimension, the equation itself determines the second spatial derivative.
In higher dimensions a related argument applies when the nonsmooth part of the feedback depends on a single scalar variable in each summand.

\begin{corollary}\label{cor:box}
For every $w$ in~\eqref{eq:endpoint-fields} there is a uniform bound
\begin{equation}\label{eq:box-Lip}
 |\Delta_z D^2w(t,x)|\leq C |z|
\end{equation}
in each of the following cases.
\begin{enumerate}[label=(\roman*),leftmargin=2em]
\item The state dimension is one.
\item In arbitrary state dimension, each component of the feedback is a finite sum of functions of the form $\Psi(t,v(t,x))$, where $\Psi$ is uniformly Lipschitz in its scalar second variable and $v(t,\cdot)$ has a uniform $C_b^{1+\eta}$ bound for some $0<\eta<1$.
The constant in~\eqref{eq:box-Lip} may depend on these additional bounds and the number of terms.
\end{enumerate}
In particular (ii) holds for a box $U=\prod_{\nu=1}^m[a_\nu,b_\nu]$ when $a,b$ are affine in $u$ and $g(t,t,x,u)=|u|^2/2+\ell(t,x)\cdot u+c(t,x)$ with smooth bounded coefficients and bounded derivatives.
\end{corollary}
\begin{proof}
If $n=1$, we have $w_{xx}=A^{-1}(f-w_t-Bw_x)$ by~\eqref{eq:linear-lip}.
All the terms on the right are Lipschitz continuous in space by~\eqref{eq:mixed-lip} and the boundedness of $w_{xx}$.
This proves (i).

For (ii), by linearity in~\eqref{eq:criterion-tensor}, it suffices to consider one summand.
Let $p=Dv(t,x)$.
Replacing $v(t,x+y)$ by $v(t,x)+p\cdot y$ introduces an error of order $|y|^{1+\eta}$ after applying $\Psi$.
As in the preceding proof, the resulting contribution to~\eqref{eq:criterion-tensor} is uniformly bounded.
If $p=0$ the remaining term is constant.
Otherwise, let
\[
 n_0=p/|p|,\qquad a_0=n_0^\top A_0n_0,\qquad b_0(s)=\Psi(t,v(t,x)+|p|s).
\]
The function $b_0(n_0\cdot y)$ depends only on the projection of $y$ onto $n_0$.
Thus its contribution to the integral reduces to $n_0^{\otimes3}$ times a one-dimensional integral.
For $r^2<T-t$, by the heat equation,
\[
 \int_{r^2}^{T-t}\partial_{sss}P_l^{a_0}b_0(0)\,dl
   =a_0^{-1}\bigl(\partial_sP_{T-t}^{a_0}b_0(0)
                  -\partial_sP_{r^2}^{a_0}b_0(0)\bigr).
\]
The right-hand side is bounded by $2\lambda^{-1}[b_0]_{s;1}$, independently of $r$.
Proposition~\ref{thm:criterion} now gives~\eqref{eq:box-Lip}.

Finally, when $U$ is a box and the coefficients have the stated form, completing the square gives the feedback componentwise by projection onto $[a_\nu,b_\nu]$.
The argument of each projection is a smooth function of $(t,x,\jett V)$.
Lemma~\ref{lem:bootstrap} yields the required spatial $C_b^{1+\eta}$ bound.
\end{proof}

\begin{remark}[A nonconvex Hamiltonian]
Let $n=1$, $U=[-1,1]$ and
\[
 \begin{gathered}
 b=0,\qquad a(u)=2+u-u^3/3,\qquad \sigma(u)=\sqrt{2a(u)},\\
 g=\tfrac12u^2+(2+\cos\tau)\sin x,\qquad h=(2+\sin\tau)\cos x .
 \end{gathered}
\]
Then $4/3\leq a\leq8/3$.
For $F_P(u)=a(u)P+u^2/2$, $F'_P(u)=P(1-u^2)+u$ has opposite signs at the endpoints and exactly one zero in $(-1,1)$.
Thus
\begin{equation}\label{eq:example-selector}
 \chi(P)=-\frac{2P}{1+\sqrt{1+4P^2}},\qquad
 F_P''(\chi(P))=\sqrt{1+4P^2}.
\end{equation}
Hence Assumption~\ref{ass:selector} and Corollary~\ref{cor:box}(i) apply although $F_1''(1)=-1$.
\end{remark}

\subsection{Relative discount weights and the spatial Hessian}\label{sec:discount}
We return to the two relative weights in the introduction.
If the two decision makers agree on the relative weights of all future payments, the two evaluations of any given strategy are proportional.
The following result shows to what extent this observation admits a converse.
Write
$\mathcal E=\{s\mapsto e^{-\nu s}\mid \nu\in\R\}$ on $[0,T]$.

\begin{theorem}\label{thm:discount-iff}
Let Assumptions~\ref{ass:data} and~\ref{ass:selector} hold, and let $\mathcal D$ in~\eqref{eq:discount-cost} be positive.
\begin{enumerate}[label=(\roman*),leftmargin=2em]
\item For any given $0\leq\tau<t<T$, if
\begin{equation}\label{eq:discount-mult}
 \frac{\mathcal D(\tau,s)}{\mathcal D(\tau,t)}=\mathcal D(t,s),\qquad t\leq s\leq T,
\end{equation}
then $Y(\tau,t,\cdot)$ is Lipschitz continuous.
\item For each $n\geq2$, there exist time-independent data with $U=[0,1]^2$ and $H=0$, fixed independently of $\mathcal D,\tau,t$, for which failure of~\eqref{eq:discount-mult} gives increments of order $r\log(1/r)$ at some point.
For $n=2$ the data can be analytic.
For $n\geq3$ the loss can occur in every neighborhood of the origin.
For these data and stationary discounts,
\begin{equation}\label{eq:one-slice}
 \begin{aligned}
 d\in\mathcal E
 &\ \Longleftrightarrow\ D^2\Theta(\tau,t,\cdot)\text{ is Lipschitz continuous for all }\tau<t<T\\
 &\ \Longleftrightarrow\ D^2q(0,\cdot)\text{ is Lipschitz continuous}.
 \end{aligned}
\end{equation}
\end{enumerate}
\end{theorem}

\begin{remark}[Time-consistent discounting]\label{rem:exponential}
If~\eqref{eq:discount-mult} holds for all pairs, put $\nu(t)=\partial_1\mathcal D(t,t)$.
Then $\mathcal D(t,s)=\exp(-\int_t^s\nu(l)\,dl)$, $\Theta(\tau,t,x)=\mathcal D(\tau,t)V(t,x)$ and $q=\nu V$.
Thus~\eqref{eq:ehjb} reduces to the classical HJB equation
\begin{equation}\label{eq:classical-hjb}
 \begin{cases}
 V_t(t,x)+\displaystyle\min_{u\in U}\{\LL_t^u V(t,x)+\ell(t,x,u)\}-\nu(t)V(t,x)=0,&t<T,\\
 V(T,x)=H(x).
 \end{cases}
\end{equation}
It\^o's formula for $\mathcal D(t,s)V(s,X(s))$ gives $V(t,x)\leq J(t,x;u)$, with equality for $\widehat u$.
Exponential discounting corresponds to a constant $\nu$.
Even then $D^3V$ may have increments of order $r\log(1/r)$ by~\eqref{eq:diagonal-rays}.
\end{remark}

We first prove Theorem~\ref{thm:discount-iff}(i) and estimate the difference of the two evaluations.
The construction for (ii) is given in Section~\ref{sec:two-dim}.

Fix $0\leq\tau<t<T$ and write $\rho=t-\tau$, $h=T-t$. Here and in Section~\ref{sec:fixed-analysis}, we use the notation
\begin{equation}\label{eq:weight-defect}
 D_{\tau,t}(l)=\mathcal D(\tau,t+l)-\mathcal D(\tau,t)\mathcal D(t,t+l),
 \qquad 0\leq l\leq h .
\end{equation}
For stationary discounts, this becomes $D_\rho(l)=d(\rho+l)-d(\rho)d(l)$.
Thus,~\eqref{eq:discount-mult} holds if and only if $D_{\tau,t}$ vanishes identically on $[0,h]$.

For any smooth function $k$ on $[0,h]$, denote by $W_k$ the bounded classical solution of
\begin{equation}\label{eq:k-equation}
 \begin{cases}
 (W_k)_s+\LL_s^{\widehat u}W_k=-k(s-t)\ell(s,x,\widehat u(s,x)),&t\leq s<T,\\
 W_k(T,x)=k(h)H(x).
 \end{cases}
\end{equation}
By linearity and the fact that the same feedback enters both equations,
\begin{equation}\label{eq:discount-W}
 W(s,x):=\Theta(\tau,s,x)-\mathcal D(\tau,t)\Theta(t,s,x)
        =W_{D_{\tau,t}}(s,x),\qquad t\leq s\leq T .
\end{equation}

\begin{proof}[Proof of Theorem~\ref{thm:discount-iff}(i)]
If~\eqref{eq:discount-mult} holds, both the right-hand side and the terminal value in~\eqref{eq:k-equation} vanish for $k=D_{\tau,t}$.
Hence $W=0$ by uniqueness.
Taking $s=t$ in~\eqref{eq:discount-W}, we obtain $\Theta(\tau,t,x)=\mathcal D(\tau,t)V(t,x)$.
The assertion now follows from Theorem~\ref{thm:main}(ii).
\end{proof}

We next estimate the effect of a discrepancy between the two weights. For $t\leq l\leq T$, let
\[
 J_k(l)=|k(h)|+\int_l^T(s-l)^{-1/2}|k(s-t)|\,ds,\qquad
 E(\tau,t)=J_{D_{\tau,t}}(t).
\]
We claim that
\begin{align}
 \|\jett W_k(t,\cdot)\|_\infty&\leq C_T J_k(t),\label{eq:terminal-w-jet}\\
 \sup_{t\leq s\leq T}\|\jett W_k(s,\cdot)-k(h)\jett H\|_\infty
 &\leq C_T\sqrt h\,\|k\|_\infty .\label{eq:k-terminal}
\end{align}
In fact, set $L(s)=\|DW_k(s)\|_\infty+\|D^2W_k(s)\|_\infty$.
The spatial Lipschitz seminorms of the running cost and the drift term are bounded by $C|k(s-t)|$ and $CL(s)$, respectively.
The error from freezing the diffusion matrix at $x_0$ is bounded by $C|y-x_0|L(s)$.
Hence, by~\eqref{eq:frozen} and~\eqref{eq:gauss-moment},
\[
 L(l)\leq C_T J_k(l)+C_T\int_l^T (s-l)^{-1/2}L(s)\,ds .
\]
By Fubini's theorem,
\[
 \int_l^T (s-l)^{-1/2}J_k(s)\,ds
 =2\sqrt{T-l}\,|k(h)|+\pi\int_l^T |k(s-t)|\,ds
 \leq C_TJ_k(l).
\]
In particular, $\int_t^T J_k(l)\,dl\leq C_TJ_k(t)$.
Substituting the inequality for $L$ into itself and applying Gronwall's inequality gives~\eqref{eq:terminal-w-jet}.
To obtain~\eqref{eq:k-terminal}, apply the same argument to $W_k-k(h)H$.
Its terminal value is zero and the spatial Lipschitz norm of its source is bounded by $C\|k\|_\infty$.

It follows that
\begin{equation}\label{eq:discount-error}
 |\Delta_z D^2\Theta(\tau,t,x)|
 \leq C\bigl[r+ E(\tau,t)m_t(r)\bigr],\qquad 0<|z|=r\leq1 ,
\end{equation}
where $C$ may also depend on bounds for $\mathcal D,\ell,H$.
To see this, apply~\eqref{eq:criterion-estimate} to $\Theta(\tau)$ and $\Theta(t)$ at $(t,x)$.
They have the same matrix $A_0$.
Moreover, since $D_{\tau,t}(0)=0$, the terms involving the running cost cancel in the following difference
\[
 \ell_{\Theta(\tau)}(t,x)-\mathcal D(\tau,t)\ell_{\Theta(t)}(t,x)
     =-D_u(\LL_t^u W(t,x))\big|_{u=\widehat u(t,x)} ,
\]
whose norm is bounded by $C\|\jett W(t,\cdot)\|_\infty\leq CE(\tau,t)$ by~\eqref{eq:terminal-w-jet}.
The Lipschitz continuity of $\widehat u$ and~\eqref{eq:gauss-moment} therefore bound the corresponding difference of the integrands in~\eqref{eq:criterion-tensor} by $CE(\tau,t)/s$.
Integrating over $[r^2,T-t]$ when $r^2<T-t$ and using the spatial Lipschitz continuity of $D^2V$, we obtain~\eqref{eq:discount-error}.

Since $D_{\tau,t}(0)=D_{t,t}(l)=0$, smoothness and the mean value theorem give
\begin{equation}\label{eq:weight-bound}
 |D_{\tau,t}(l)|\leq C\rho l,\qquad
 |D_{\tau,t}'(l)|+|D_{\tau,t}''(l)|\leq C\rho .
\end{equation}
Consequently, $E(\tau,t)\leq C_T\rho h$, and~\eqref{eq:discount-error} recovers~\eqref{eq:compat-space} for discounted costs.

It is worth noting that agreement of the relative weights at one pair $(\tau,t)$ does not imply exponential discounting.
For instance, let $d(s)=e^{-\nu s}p(s)$, where $p$ is positive, smooth and nonconstant, with period $t-\tau$ and $p(0)=1$.
Then $p(t-\tau+l)=p(l)$ and $p(t-\tau)=1$, so that $D_{t-\tau}(l)=0$ for every $l\in[0,T-t]$.
In Section~\ref{sec:two-dim} we give fixed data for which the Lipschitz continuity of $D^2\Theta(\tau,t,\cdot)$ implies~\eqref{eq:discount-mult} at every pair of times.

\section{Discounting and Regularity Near the Terminal Time}\label{sec:fixed-analysis}

In Theorem~\ref{thm:discount-iff}(ii) the coefficients are chosen so that the regularity of a solution determines whether~\eqref{eq:discount-mult} holds.
We now ask a different question.
Given the coefficients, can one decide from the minimization problem at $T$ whether such a converse holds near $T$?

\subsection{The terminal minimization and the main assertion}\label{sec:terminal-result}

For~\eqref{eq:discount-cost} the terminal minimization is independent of $\mathcal D$, since $\mathcal D(T,T)=1$. It reads
\begin{equation}\label{eq:terminal-min}
 \min_{u\in U} F(x,u),\qquad F(x,u)=\ell(T,x,u)+\LL_T^u H(x).
\end{equation}
Fix a closed ball $K\subset\R^n$ of positive radius.

\begin{taggedassumption}{(H3)}\label{ass:terminal}
Let $\sigma,b,\ell,H$ satisfy the smoothness and ellipticity conditions of Assumption~\ref{ass:data}.
\begin{enumerate}[label=(\roman*),leftmargin=2em]
\item The condition on the minimizer in Corollary~\ref{cor:local} holds for some $\epsilon>0$.

\item At the minimizer in~\eqref{eq:terminal-min} for each $x\in K$, $U$ is locally given by finitely many smooth inequalities with linearly independent active gradients.
Keep the constraints with positive multipliers active.
In local coordinates on the resulting surface, the Hessian of $F(x,\cdot)$ at the minimizer is positive definite.
\end{enumerate}
\end{taggedassumption}

An active constraint with zero multiplier is said to be \emph{weakly active}.
Its slack is among the coordinates in (ii).
If the resulting surface is zero-dimensional, the Hessian condition is void.
Assumption~\ref{ass:selector} implies (i).

For this $K$, we measure the size of the logarithmic term in the space and time increments by
\begin{equation}\label{eq:loss}
 \begin{aligned}
 \mathfrak L_K(\tau,t)&=\limsup_{r\downarrow0}\sup_{\substack{x\in K\\ |z|=r}}
 \frac{|Y(\tau,t,x+z)-Y(\tau,t,x)|}{r\log(1/r)},\\
 \mathfrak M_K(\tau,t)&=\limsup_{r\downarrow0}\sup_{x\in K}
 \frac{|Y(\tau,t+r,x)-Y(\tau,t,x)|}{r\log(1/r)},\qquad \tau\leq t<T .
 \end{aligned}
\end{equation}
The supremum in the first line is over base points $x\in K$ and all directions of the increment. Let
\[
 \Gamma_\delta=\{(\tau,t)\mid T-\delta\leq t<T,\ 0\leq\tau<t\},\qquad 0<\delta<T .
\]
We write $A\asymp B$ if $cB\leq A\leq CB$ for some $c,C>0$. For a stationary discount, let
\[
 \operatorname{dist}_k(d,\mathcal E)=\inf_{f\in\mathcal E}\|d-f\|_{C^k[0,T]},\qquad k=0,1 .
\]

\begin{theorem}\label{thm:terminal}
Let $n,m\geq2$ and let Assumption~\ref{ass:terminal} hold.
For any positive discount function $\mathcal D$, equation~\eqref{eq:ehjb} with costs~\eqref{eq:discount-cost} admits a unique bounded classical solution for $t$ near $T$ and $0\leq\tau\leq t$.

Fix $U$ and $K$.
Consider the full class of data $(\sigma,b,\ell,H)$ in Assumption~\ref{ass:terminal} for $j=1$ and the subclass $H=0$ for $j=2$.
In each class there exists a relatively open dense set in the uniform $C^4$ topology on which the following assertions hold for every discount function.
\begin{enumerate}[label=(\roman*),leftmargin=2em]
\item If at most one constraint in~\eqref{eq:terminal-min} is weakly active at each $x\in K$, then $Y(\tau,\cdot,\cdot)$ is jointly Lipschitz continuous on $K$ near $T$, uniformly in $\tau$.
\item If at least two constraints are weakly active at some $x\in K$, then for every sufficiently small $\delta>0$,
\begin{equation}\label{eq:terminal-converse}
 \begin{aligned}
 &Y(\tau,t,\cdot)\text{ is Lipschitz continuous on }K
       \text{ for every }(\tau,t)\in\Gamma_\delta\\
 &\quad\Longleftrightarrow\quad
 \frac{\mathcal D(\tau,s)}{\mathcal D(\tau,t)}=\mathcal D(t,s)
       \quad\text{for all }(\tau,t)\in\Gamma_\delta,\quad t\leq s\leq T .
 \end{aligned}
\end{equation}
Moreover, for $\mathfrak N_K=\mathfrak L_K$ or $\mathfrak M_K$,
\begin{align}
 \sup_{\Gamma_\delta}\frac{\mathfrak N_K(\tau,t)}{(T-t)^j}
 &\asymp \sup_{\Gamma_\delta}
 \frac{|\mathcal D(\tau,T)-\mathcal D(\tau,t)\mathcal D(t,T)|}{T-t}\label{eq:kernel-distance}\\
 &\asymp \operatorname{dist}_1(d,\mathcal E)\qquad\text{if }\mathcal D(\tau,s)=d(s-\tau).\label{eq:loss-distance}
\end{align}
Thus in the stationary case the Lipschitz condition in~\eqref{eq:terminal-converse} is equivalent to $d\in\mathcal E$.
If $d\notin\mathcal E$, both space and time increments attain order $r\log(1/r)$ for $t$ near $T$ and $t-\tau$ in some nonempty open interval.
\end{enumerate}
\end{theorem}

The constants in~\eqref{eq:kernel-distance}--\eqref{eq:loss-distance} and the upper bound on $\delta$ are uniform for discounts with a common positive lower bound and a common $C^4$ bound.
For stationary discounts, $j=1$ and fixed small $\delta$, $\sup_{\Gamma_\delta}\mathfrak N_K\asymp\operatorname{dist}_0(d,\mathcal E)$, with constants depending on $\delta$.

\begin{remark}[Agreement of relative weights]\label{rem:weights}
In Theorem~\ref{thm:terminal}(ii) the regularity of the cost under one equilibrium strategy forces agreement of the relative weights of all future payments.
It suffices to check the identity in~\eqref{eq:terminal-converse} at $s=T$ for every pair in $\Gamma_\delta$.
Indeed, for $t<s<T$ we may apply that identity to $(\tau,t)$, $(\tau,s)$ and $(t,s)$ to obtain
\[
 \frac{\mathcal D(\tau,s)}{\mathcal D(\tau,t)}
 =\frac{\mathcal D(t,T)}{\mathcal D(s,T)}=\mathcal D(t,s),
 \qquad (\tau,t)\in\Gamma_\delta,\quad t\leq s\leq T .
\]
Hence $Y$ is jointly Lipschitz continuous.
For general $\mathcal D$ the weights at payment dates before $T-\delta$ remain undetermined.

For stationary discounts, $d(\rho+h)=d(\rho)d(h)$ for $0\leq h\leq\delta$, $\rho+h\leq T$, $\rho\geq0$.
Differentiation at $h=0$ gives $d'=d'(0)d$ on $[0,T)$, hence $d(\rho)=e^{d'(0)\rho}$ on the entire interval.
By~\eqref{eq:terminal-rate}, it even suffices to take $\tau$ in a dense subset of $[0,T)$ and, for each such $\tau$, a sequence $\tau<t_k(\tau)\uparrow T$, without a common Lipschitz bound.
\end{remark}

\begin{remark}[The terminal minimization]\label{rem:constraint-loss}
Fix the constraints with positive multipliers and minimize over the free variables.
Let $\beta$ be the gradient of the reduced function in the weak slacks at zero.
In the first case of Theorem~\ref{thm:terminal} we require $D_x\beta\ne0$ wherever there is one weak slack.
In the second we require an interior point of $K$ with exactly two weak slacks.
At this point~\eqref{eq:weak-test} requires $D_x\beta$ to have rank two, a nonzero mixed derivative in the slacks and a nonzero contribution of the costs to the two first order conditions.
Condition~\eqref{eq:velocity-test} ensures nonzero normal velocity of the intersection.
Both tests use only terminal data.
For spatial estimates alone the first case needs no further condition and in the second~\eqref{eq:weak-test} suffices.

In Remark~\ref{rem:coupled-box}, the term $\theta u_1u_2$ gives~\eqref{eq:terminal-converse} for $\theta\ne0$.
For $\theta=0$ the projections separate and the spatial Lipschitz bound holds for every discount.
Remark~\ref{rem:curved} treats nonlinear $a,b$ on a quarter disk.
Proposition~\ref{prop:fixed-dynamics} gives density for fixed dynamics under~\eqref{eq:fixed-dynamics-rank}.
\end{remark}

\medskip
\noindent\textit{Main ideas of the proof of Theorem~\ref{thm:terminal}.}
The local well-posedness assertion follows from Corollary~\ref{cor:local}.
The estimates of Sections~\ref{sec:endpoint} and~\ref{sec:criterion} apply on the resulting terminal interval.
Let us first explain why the number of weakly active constraints enters the regularity of the solution.
By~\eqref{eq:discount-W}, for $0\leq\tau<t<T$,
\[
 D^2\Theta(\tau,t,x)=\mathcal D(\tau,t)D^2V(t,x)+D^2W(t,x).
\]
The first term is Lipschitz continuous in $x$.
The second one is obtained by evaluating the same strategy with the weight $D_{\tau,t}$ of~\eqref{eq:weight-defect}.
Thus we have to determine when the lack of differentiability of the strategy affects $D^2W$.

If only one constraint is weakly active, the nonsmooth part of the strategy is locally described, to first order, by the positive part of a scalar function.
The argument of Corollary~\ref{cor:box} then gives the spatial Lipschitz estimate.
With two weakly active constraints, the corresponding minimization is over a quadrant.
We shall see that the mixed second derivative of the reduced objective determines whether the two constraints can be treated separately.
When they cannot, we compute the coefficient of the logarithmic term, first in space and then in time.
For the latter, we follow the points at which both constraints are weakly active.

The dependence of this coefficient on the discount function is particularly simple near $T$.
To leading order it involves $D_{\tau,t}(T-t)$ in the first class of data and $\int_0^{T-t}D_{\tau,t}(l)\,dl$ in the second.
In the latter case there may be cancellation in the integral.
In Section~\ref{sec:fixed-data} we overcome this difficulty by varying the starting time $t$.
Finally, in Section~\ref{sec:perturbations} we verify that the required conditions on the terminal minimization hold on a relatively open dense set.
The remaining subsections concern stationary discounts.

Throughout the proof, we fix $(\sigma,b,\ell,H)$ in~\eqref{eq:discount-cost} and write $\rho=t-\tau$ and $h=T-t$.
We work under Assumptions~\ref{ass:data} and~\ref{ass:selector}, or on the terminal interval of Section~\ref{sec:local-selector} under Assumption~\ref{ass:terminal}.

\subsection{Two weakly active constraints}\label{sec:two-weak}
We begin with a local description of the minimizer.
Let $x_*\in\operatorname{int}K$, and let $u_*$ be the minimizer in~\eqref{eq:terminal-min} at $x_*$.
Suppose that exactly two constraints are weakly active there.
By independence of the active gradients, we can use the slacks of the active constraints as part of a local coordinate system.
More precisely, near $u_*$ the control set $U$ is given by
\[
 u=\Psi(\tilde z,z,w),\qquad \tilde z\in\R_+^k,\quad z\in\R_+^2,\quad w\in\R^{m-k-2},
 \qquad \Psi(0,0,0)=u_* .
\]
Here $\R_+=[0,\infty)$ and $\Psi$ is a local diffeomorphism.
The components of $\tilde z$ correspond to positive multipliers, those of $z$ to zero multipliers, and $w$ consists of the free variables.
Either $\tilde z$ or $w$ may be absent.
Put
\[
 G(t,x,\tilde z,z,w)=\ell(t,x,\Psi(\tilde z,z,w))+\LL_t^{\Psi(\tilde z,z,w)}V(t,x).
\]
In this expression the generator acts on $V$ with the control fixed. We assume that at $(T,x_*,0,0,0)$,
\begin{equation}\label{eq:weak-min}
 G_{\tilde z}>0,\qquad G_z=0,\qquad G_w=0,\qquad D^2_{(z,w)}G>0 ,
\end{equation}
with the first inequality componentwise. Since $V(T,\cdot)=H$, these conditions involve only $F$.

Since the minimizing selector is continuous, the strict inequalities for $G_{\tilde z}$ persist at nearby minimizers.
Consequently, $\tilde z=0$ at the minimum.
By the implicit function theorem, we can solve $G_w(t,x,0,z,w)=0$ for $w=\phi(t,x,z)$.
Let
\[
 \mathcal U(t,x,z)=\Psi(0,z,\phi(t,x,z)),\qquad
 f(t,x,z)=G(t,x,0,z,\phi(t,x,z)).
\]
The problem is now reduced to minimizing $f(t,x,\cdot)$ over $z\in\R_+^2$ near zero.
By~\eqref{eq:weak-min}, $f$ is locally uniformly convex in $z$.
In particular, both constraints are weakly active precisely when $D_zf(t,x,0)=0$.
Set
\begin{equation}\label{eq:weak-fields}
 \begin{aligned}
 \beta(t,x)&=D_z f(t,x,0),\qquad S(t,x)=D^2_{zz}f(t,x,0),\qquad B(t,x)=D_x\beta(t,x),\\
 J(t,x)&=D_z\mathcal U(t,x,0),\qquad A(t,x)=a(t,x,\mathcal U(t,x,0)),\\
 v_\varphi(t,x)&=D_z\bigl(\LL_t^{\mathcal U(t,x,z)}\varphi(x)\bigr)\big|_{z=0}.
 \end{aligned}
\end{equation}
In particular, $S$ is the Schur complement of $G_{ww}$ in $D^2_{(z,w)}G$.
The vector $v_\varphi$ describes the change in the two first order conditions when $V$ is varied in the direction $\varphi$.
In fact, the terms coming from variation of the minimizing $w$ drop out since $G_w=0$.
We write $v_\varphi(t,x)=\mathcal J(t,x)\jett\varphi(x)$, where
\[
 \mathcal J(t,x)(p,P)
 =J(t,x)^\top D_u\bigl(\tr(a(t,x,u)P)+b(t,x,u)\cdot p\bigr)\big|_{u=\mathcal U(t,x,0)} .
\]
A subscript $*$ on these fields denotes evaluation at $(T,x_*)$.

\medskip
\noindent\textit{Conditions at the terminal time.}
For $H=0$, the role of the terminal cost will be played by the minimized running cost.
Its second derivative may fail to exist at the point under consideration.
We therefore specify the quantity that occurs after applying the heat semigroup.

Let $\bar F(x)=\min_{u\in U}F(x,u)$. At a point $p$ near $x_*$ with $\beta(T,p)=0$, put
\begin{equation}\label{eq:terminal-second}
 \begin{aligned}
 \Phi_p(Y)&=\tfrac12 D_{xx}^2 f(T,p,0)[Y,Y]
    +\min_{z\in\R_+^2}\bigl\{\tfrac12 z^\top S(T,p)z+(B(T,p)Y)\cdot z\bigr\},\\
 \jett_F(p)&=\bigl(D\bar F(p),D^2P_1^{A(T,p)}\Phi_p(0)\bigr).
 \end{aligned}
\end{equation}
Then
\[
 \bar F(p+Y)=\bar F(p)+D\bar F(p)\cdot Y+\Phi_p(Y)+O(|Y|^3).
\]
To see this, observe that the minimizers of $f(T,p+Y,\cdot)$ and of its quadratic approximation in $(Y,z)$ are both $O(|Y|)$ by uniform convexity.
Substitution of the first minimizer in the quadratic approximation gives one inequality and substitution of the second in $f$ gives the other.
The function $\Phi_p$ is homogeneous of degree two and has a Lipschitz continuous gradient.
In particular,
\[
 D^2 P_l^{A(T,p)}\Phi_p(0)=D^2 P_1^{A(T,p)}\Phi_p(0),\qquad l>0.
\]
This explains the second component of $\jett_F(p)$ in~\eqref{eq:terminal-second}.

For the two classes of Theorem~\ref{thm:terminal} define, respectively,
\[
 v^{[1]}(p)=v_H(T,p),\qquad v^{[2]}(p)=\mathcal J(T,p)\jett_F(p)\quad(H=0).
\]
In class $j$ we further assume that
\begin{equation}\label{eq:weak-test}
 \operatorname{rank} B_*=2,\qquad (S_*)_{12}\ne0,\qquad v^{[j]}(x_*)\ne0 .
\end{equation}
The rank condition allows us to follow the common zeros of the two components of $\beta$.
The mixed derivative $(S_*)_{12}$ measures the interaction of the two slacks after minimization over the free variables.
The last condition ensures that the terminal or running cost contributes to at least one of the two first order conditions.

These conditions are independent of the coordinates.
Indeed, on $\tilde z=0$ each weak slack vanishes on its corresponding face.
Thus a change of coordinates permutes the two slacks and rescales them by positive factors to first order.
Any term linear in $z$ in the change of free variables disappears upon minimizing the quadratic polynomial in $w$.
Since $G_z=G_w=0$, the reduced quadratic form transforms by the corresponding congruence, and the rows of $B$ and the components of $v^{[j]}$ undergo the same permutation and rescaling.

For the time estimate we shall also need the velocity of the common zero set of $\beta$.
To express it in terms of the data, replace $V$ by $H$ before eliminating $w$, and denote the resulting reduced gradient by $\beta^0$.
At $\beta(T,p)=0$, let
\[
 b_*(p)=\partial_t\beta^0(T,p)-\mathcal J(T,p)\jett_F(p),\qquad
 b_{\mathcal D}(p)=b_*(p)-\partial_2\mathcal D(T,T)v_H(T,p).
\]
We shall require
\begin{equation}\label{eq:velocity-test}
 b_*(x_*)\notin\operatorname{span}\{v_H(T,x_*)\}.
\end{equation}
As we shall prove in~\eqref{eq:motion-terminal}, $b_{\mathcal D}$ is the limiting time derivative of $\beta$ along its zero set.
Condition~\eqref{eq:velocity-test} is invariant under the same change of coordinates and ensures $b_{\mathcal D}(x_*)\ne0$ for every discount $\mathcal D$.
When $H=0$, it simply reads $b_*(x_*)\ne0$.

\begin{remark}[A curved control constraint]\label{rem:curved}
The following example illustrates the two conditions and also explains the usefulness of the local assumption on the selector.
Take $n=m=2$, $U=\{u\in\R_+^2:|u|\leq1\}$, $0<\theta<1$ and $0<2\alpha<1-\theta$.
Set
\[
 \begin{aligned}
 a(u)&=(1+\alpha|u|^2)I_2,\qquad \sigma(u)=(2a(u))^{1/2},\qquad
 b(u)=\alpha u_2(1+u_2)e_2,\\
 F(x,u)&=\tfrac12|u-e_1|^2+\theta(u_1-1)u_2
                +(\sin x_1,\sin x_2)\cdot(u-e_1),\\
 H(x)&=(2-j)(1-\cos x_1),\qquad
 \ell(t,x,u)=F(x,u)-\LL^u H(x)+(t-T)u_2 .
 \end{aligned}
\]
These analytic data satisfy $D^2_{uu}\ell\geq(1-\theta-2\alpha)I_2$.
On~\eqref{eq:terminal-tube} the objective has Hessian $F_{uu}+O(\epsilon)$, hence is uniformly convex for small $\epsilon$.
The active gradients are independent and the disk constraint contributes a nonnegative form to the reduced Hessian.
Thus Assumption~\ref{ass:terminal} holds.
At $t=T$, $x=(\pi/2,\arcsin\theta)$, $p=0$, $P=-I_2/(4\alpha)$, the objective reduces to $\theta u_1u_2$ up to a constant.
Both axes in $U$ minimize it, so Assumption~\ref{ass:selector} fails.

Take $K$ with $0\in\operatorname{int}K$.
At $x_*=0$ the minimizer is $u_*=e_1$ and both active multipliers are zero.
With $z_1=(1-|u|^2)/2$, $z_2=u_2$, we have
\[
 B_*=J_*=\diag(-1,1),\qquad (S_*)_{12}=-\theta,\qquad
 \mathcal J_*(p,P)=-2\alpha\tr(P)e_1+\alpha p_2e_2 .
\]
For $j=1$ we get $v^{[1]}(0)=-2\alpha e_1$.
For $j=2$, $D\bar F(0)=0$ and $\Phi_0$ in~\eqref{eq:terminal-second} is nonpositive and not identically zero.
By homogeneity and the heat equation,
\[
 (1+\alpha)\Delta P_1^{A_*}\Phi_0(0)
    =\left.\partial_s P_s^{A_*}\Phi_0(0)\right|_{s=1}=P_1^{A_*}\Phi_0(0)<0 .
\]
Hence $v^{[2]}(0)$ is a nonzero multiple of $e_1$.
Since $\partial_t\beta^0(T,0)=e_2$ and $\mathcal J_*\jett_F(0)$ is parallel to $e_1$, both~\eqref{eq:weak-test} and~\eqref{eq:velocity-test} hold in either class.
\end{remark}

\medskip
\noindent\textit{The set of points with two weakly active constraints.}
For the moment we need only~\eqref{eq:weak-min} and $\operatorname{rank}B_*=2$.
Decompose $x-x_*=\xi+y$, where $\xi\in(\ker B_*)^\perp$ and $y\in\ker B_*$.
We claim that, for some $r_0>0$ and all $t$ sufficiently close to $T$,
\begin{equation}\label{eq:weak-graph}
 \begin{aligned}
 K_0&=\{x_*+\xi+y:|\xi|,|y|\leq r_0\}\subset\operatorname{int}K,\\
 \Sigma(t)&=\{x\in K_0:\beta(t,x)=0\}
           =\{p(t,y)=x_*+\xi(t,y)+y:|y|\leq r_0\}.
 \end{aligned}
\end{equation}
Indeed, $\mathcal U,f$ and their $z$ derivatives are smooth functions of $(t,x,\jett V,z)$, hence $C^{1+\eta}$ in $x$ for every $0<\eta<1$ and Lipschitz continuous in $t$ by~\eqref{eq:target-bound} and~\eqref{eq:time-jet}.
By Section~\ref{sec:endpoint}, $B$ is $1/2$-H\"older continuous in $t$.
On a slightly larger cylinder $D_\xi\beta$ is uniformly close to the invertible restriction of $B_*$.
The implicit function theorem and $D_y\xi(T,0)=0$ give~\eqref{eq:weak-graph} with $|\xi(t,y)|<r_0/2$ and
\begin{equation}\label{eq:weak-distance}
 |p(t,y)-p(T,y)|\leq C(T-t),\qquad c|x-p(t,y)|\leq|\beta(t,x)|\leq C|x-p(t,y)|.
\end{equation}
On $\Sigma(t)$ the slacks $z$ and their multipliers all vanish. For $n=2$ this set is a singleton.

The bounds and neighborhoods are uniform for the discounts in Theorem~\ref{thm:terminal}.
Indeed, $\chi$ is independent of $\mathcal D$, and the estimates for $V,DV,q$ in Sections~\ref{sec:reduction}--\ref{sec:wellposedness} use only $Z_j$ through $j=3$ by~\eqref{eq:trace-derivative}.
The common $C^4$ bound controls the corresponding sources and their first derivatives.

\medskip
\noindent\textit{The quadratic minimization over a quadrant.}
At a point $p\in\Sigma(t)$, an increment $Y$ in the state changes $D_zf(t,p,0)$ to $B(t,p)Y$ to first order.
Thus, as we shall verify in~\eqref{eq:weak-tangent}, the first order change in the minimizing slacks is obtained by solving a two-dimensional quadratic minimization problem.
For a positive definite $S\in\Ssym^2$, set
\[
 \mathcal P_S(b)=\arg\min_{z\in\R_+^2}\left\{\tfrac12 z^\top S z+b\cdot z\right\}.
\]
By Corollary~\ref{cor:tangent}, the tensor of interest is
\[
 \mathcal T(A,S,B;v)=D^3P_1^A\bigl[v\cdot\mathcal P_S(B\,\cdot)\bigr](0).
\]
For a third order tensor $L$, let $\|L\|_*=\max_{|e|=1}|L[e]|$.
If $S$ is diagonal, the components of $\mathcal P_S$ are scalar positive parts up to constant factors.
The following lemma shows precisely what happens when $S_{12}\ne0$.

\begin{lemma}\label{lem:two-rays}
Let $A\in\Ssym^n$ and $S\in\Ssym^2$ be positive definite and let $B\in\R^{2\times n}$ have rank two. Then
\begin{equation}\label{eq:two-rays}
 c|S_{12}|\,|v|\leq\|\mathcal T(A,S,B;v)\|_*\leq C|S_{12}|\,|v|,\qquad v\in\R^2.
\end{equation}
More precisely, for any $\xi\in\R^n$,
\begin{equation}\label{eq:two-rays-direction}
 c|S_{12}|\,|v|\,|B\xi|\leq|\mathcal T(A,S,B;v)[\xi]|
 \leq C|S_{12}|\,|v|\,|B\xi|.
\end{equation}
The constants are uniform on compact sets of such triples. The tensor is locally Lipschitz continuous in its arguments.
\end{lemma}
\begin{proof}
The variational inequalities for the two minimizers give, on compact sets of positive definite matrices,
\[
 |\mathcal P_S(b)-\mathcal P_{S'}(b')|
 \leq C\bigl(|b-b'|+|S-S'|\,|b'|\bigr).
\]
This and the Gaussian estimate in Proposition~\ref{thm:criterion} give local Lipschitz continuity.
For diagonal $S$ the odd part of $\mathcal P_S(B\,\cdot)$ is linear, so $\mathcal T=0$.
Comparison with $\diag(S_{11},S_{22})$ and linearity in $v$ give the upper bound in~\eqref{eq:two-rays}.

For the lower bound, we first reduce the problem to a Euclidean projection in the plane. Let
\[
 M=-S^{-1/2}B,\qquad Q=MAM^\top,\qquad
 \mathcal C=S^{1/2}\R_+^2,\qquad w=S^{-1/2}v .
\]
Completing squares gives $v\cdot\mathcal P_S(By)=w\cdot\Pi_{\mathcal C}(My)$, with $\Pi_{\mathcal C}$ the Euclidean projection.
Thus $\mathcal T$ is $D^3P_1^Q[w\cdot\Pi_{\mathcal C}](0)$ applied to $M$ in each argument.
The norms are comparable since $M$ has a uniformly bounded right inverse.

Choose orthonormal coordinates along which the unit generators of $\mathcal C$ are
\[
 e=(1,0),\qquad f=(a,b),\qquad a=\frac{S_{12}}{\sqrt{S_{11}S_{22}}},\qquad b=\sqrt{1-a^2}.
\]
The projection is linear on each of four sectors.
Its derivative changes across the two boundary rays of $\mathcal C$ and across their outward normals.
Write $\mu_j$ for length measure on the ray generated by $j$.
For $(j,n_j)=(e,-e_2),(f,l)$, where $l=(-b,a)$, the contribution to the distributional Hessian of $w\cdot\Pi_{\mathcal C}$ is
\[
 -(w\cdot n_j)n_j^{\otimes2}\,\mu_j+(w\cdot j)j^{\otimes2}\,\mu_{n_j}.
\]
This follows by taking the jumps of the gradient, equal to $w$ in $\mathcal C$, $(w\cdot j)j$ between $j$ and its outward normal $n_j$, and zero in the polar cone.

Let $R=Q^{-1}$, $R_j=j^\top Rj$ and denote by $p_1^Q$ the kernel of $P_1^Q$. Integration along a ray gives
\[
 \frac{Q DP_1^Q\mu_j(0)}{p_1^Q(0)}
 =\frac{j}{2}\int_0^\infty r e^{-R_jr^2/4}\,dr=\frac{j}{R_j}.
\]
Contract the third derivative twice with $e$ and multiply the resulting vector by $Q/p_1^Q(0)$. We obtain
\[
 -\frac{(w\cdot e)e_2}{R_{e_2}}
 -\frac{b^2(w\cdot l)f}{R_f}
 +\frac{a^2(w\cdot f)l}{R_l}.
\]
In the basis $(f,l)$ this linear map of $w$ has matrix
\[
 \begin{pmatrix}
 -ab/R_{e_2}& b^2(1/R_{e_2}-1/R_f)\\
 a^2(1/R_l-1/R_{e_2})&ab/R_{e_2}
 \end{pmatrix},
 \qquad
 \det=-\frac{a^2b^2R_e}{R_{e_2}R_fR_l},
\]
since $R_f+R_l=R_e+R_{e_2}$.
The entries are $O(|a|)$ as $|R_f-R_{e_2}|\leq C|a|$, and $b$ is bounded away from zero on compact sets.
Thus the smaller singular value is at least $c|a|$ for $a\ne0$, proving~\eqref{eq:two-rays}.

It remains to see why the same lower bound holds in every direction for which $B\xi\ne0$.
For $G=w\cdot\Pi_{\mathcal C}$, $DP_s^QG(0)$ is independent of $s$ by homogeneity.
The heat equation gives zero contraction of $D^3P_1^QG(0)$ with $Q$.
Applying $Q^{1/2}$ in all arguments yields a symmetric trace-free tensor in the plane with entries $a_1,a_2,-a_1,-a_2$ at $111,112,122,222$.
Its contraction with $y$ has squared Frobenius norm $2(a_1^2+a_2^2)|y|^2$.
Taking $y=Q^{-1/2}M\xi$ proves~\eqref{eq:two-rays-direction}.
\end{proof}

\subsection{The coefficient of the logarithmic term}\label{sec:coefficient}
We now apply Lemma~\ref{lem:two-rays} to the difference $W$ in~\eqref{eq:discount-W}.
At a point $p\in\Sigma(t)$ the change in the two first order conditions due to $W$ is $v_{W(t,\cdot)}(t,p)$.
Accordingly, set
\[
 \mathcal A(\tau,t,p)=\mathcal T\bigl(A(t,p),S(t,p),B(t,p);v_{W(t,\cdot)}(t,p)\bigr).
\]
To isolate the coefficient of $r\log(1/r)$, we shall compare the difference quotients at distances $r$ and $2r$.
Their difference eliminates any term linear in the increment.
For a matrix-valued function $Y$ we write
\[
 Q_{r,e}Y(x)=\frac{Y(x+re)-Y(x)}r-\frac{Y(x+2re)-Y(x)}{2r},\qquad |e|=1.
\]

The following proposition gives an expansion uniform up to $T$.
The distance from $x$ to $\Sigma(t)$ enters the logarithm because at smaller spatial scales at most one of the two constraints can change its status near $x$.

\begin{proposition}\label{prop:local-loss}
Suppose~\eqref{eq:weak-min} holds and $\operatorname{rank}B_*=2$.
For $x=x_*+\xi+y\in K_0$ let $p=p(t,y)$ be as in~\eqref{eq:weak-graph}.
Uniformly for $t$ near $T$, $0\leq\tau<t$, $x\in K_0$ and $0<r=|z|\leq1$,
\begin{equation}\label{eq:local-loss}
 \Delta_zD^2W(t,x)
 =2\mathcal A(\tau,t,p)[z]\log^+\!\left(\frac{\sqrt{h}}{\max\{r,|x-p|\}}\right)
   +O(\rho h r).
\end{equation}
Here $\log^+ a=\max\{0,\log a\}$. In particular, the spatial upper limit in~\eqref{eq:loss} on $K_0$ is a limit and
\begin{equation}\label{eq:loss-max}
 \mathfrak L_{K_0}(\tau,t)=2\max_{p\in\Sigma(t)}\|\mathcal A(\tau,t,p)\|_* .
\end{equation}
The Hessian $D^2\Theta(\tau,t,\cdot)$ is Lipschitz continuous on $K_0$ if and only if $S_{12}(t,p)v_{W(t,\cdot)}(t,p)=0$ for every $p\in\Sigma(t)$.
Moreover, for $0<\gamma<1$ and $0<2r\leq\sqrt{h}$,
\begin{equation}\label{eq:two-scales}
 \left|Q_{r,e}D^2W(t,p)-2(\log 2)\mathcal A(\tau,t,p)[e]\right|
 \leq C_\gamma\rho h\left(\frac r{\sqrt{h}}\right)^\gamma .
\end{equation}
\end{proposition}
\begin{proof}
We first derive a representation which isolates the contribution of the strategy.
At a point of $\Sigma(t)$, this contribution is determined by the quadratic minimization of Lemma~\ref{lem:two-rays}.
Away from $\Sigma(t)$, we split the time integral according to the distance to this set.

\emph{Step 1. Rescaling the frozen representation.}
Put $R=\sqrt h\leq1$, $\mu=\rho h$, $w=W/\mu$ and fix $0<\gamma<\eta<1$.
By~\eqref{eq:weight-bound}, $D_{\tau,t}/\mu$ is bounded with $\eta/2$-H\"older seminorm at most $CR^{-\eta}$.
Hence~\eqref{eq:k-terminal} and~\eqref{eq:schauder} give
\begin{equation}\label{eq:scaled-w}
 \|\jett w\|_\infty\leq C,\qquad
 \|w\|_{\X\eta([t,T])}\leq C R^{-\eta}.
\end{equation}
Write $\bar A=a(\cdot,\cdot,\widehat u)$, $\bar b=b(\cdot,\cdot,\widehat u)$. At a fixed $x$, let
\[
 A_s^x=\frac1{R^2s}\int_0^{R^2s}\bar A(t+l,x)\,dl,\qquad
 A_0^x=\bar A(t,x),\qquad
 c_x=D_u(\LL_t^u w(t,x))\big|_{u=\widehat u(t,x)} .
\]
In~\eqref{eq:frozen} use the source
\[
 \begin{aligned}
 H_0(l,X)={}&-\frac{D_{\tau,t}(l-t)}{\mu}\ell(l,X,\widehat u(l,X))-\bar b(l,X)\cdot Dw(l,X)\\
 &+\tr\bigl((\bar A(l,x)-\bar A(l,X))D^2w(l,X)\bigr).
 \end{aligned}
\]
For $0<s\leq1$ define the scaled increments
\[
 F_s(Y)=\frac{\Delta_{RY}H_0(t+R^2s,x)}R,\qquad
 U_x(Y)=\frac{\widehat u(t,x+RY)-\widehat u(t,x)}R .
\]
Keep the freezing point $x$ fixed. By~\eqref{eq:scaled-w} and the Lipschitz bounds,
\begin{align}
 |F_s(Y)-F_s(Y')|&\leq C\bigl(|Y-Y'|+|Y'|\,|Y-Y'|^\eta\bigr),\label{eq:scaled-increments}\\
 F_s(Y)&=l_s\cdot Y-c_x\cdot U_x(Y)+E_s(Y),\notag\\
 |l_s|&\leq C,\qquad |E_s(Y)|\leq C\bigl(s^{(1+\eta)/2}+|Y|^{1+\eta}\bigr).
 \label{eq:scaled-error}
\end{align}
To verify these estimates, first note that $D_{\tau,t}(0)=0$.
Thus the scaled increment of the running cost is $O(s|Y|)$.
In the increments of $\bar A,\bar b$, replacing $t+R^2s$ by $t$ costs $O(Rs)$ after scaling.
By~\eqref{eq:scaled-w}, replacing the derivatives of $w$ multiplying these increments by their values at $(t,x)$ gives an error of order $|Y|(s^{\eta/2}+|Y|^\eta)$.

The remaining increment of $Dw$ is linear in $Y$ up to $O(|Y|^{1+\eta})$.
Expanding $a,b$ at $(t,x,\widehat u(t,x))$ gives $-c_x$ as the coefficient of $U_x$, with error $O(R|Y|^2)$ for $|Y|\leq1$.
For $|Y|>1$ it suffices to use~\eqref{eq:scaled-increments} with $Y'=0$.

\emph{Step 2. A first order expansion.}
The linear function $l_s\cdot Y$ in~\eqref{eq:scaled-error} contributes nothing to the Hessian.
We show that the error $E_s$ contributes a differentiable term, with a uniform estimate on its remainder.
More precisely, for some uniformly bounded linear map $L_x$ and $0<|Z|\leq1$,
\begin{equation}\label{eq:scaled-potential}
 \frac{\Delta_{RZ}D^2w(t,x)}R
 =\int_0^1\Delta_Z D^2P_s^{A_0^x}[c_x\cdot U_x](0)\,ds
      +L_x[Z]+O_\gamma(|Z|^{1+\gamma}).
\end{equation}
Indeed, setting $l=t+R^2s$ in~\eqref{eq:frozen} gives the source contribution
\[
 -\int_0^1\Delta_Z D^2P_s^{A_s^x}F_s(0)\,ds .
\]
The smooth terminal term has a first order expansion with a uniform quadratic remainder.
The same is true of the error made in replacing $A_s^x$ by $A_0^x$ in the term involving $c_x\cdot U_x$.
In fact, $|A_s^x-A_0^x|\leq Cs$, and the kernel estimate in Proposition~\ref{thm:criterion} bounds derivatives of orders $k=3,4$ of this difference by $Cs^{(3-k)/2}$.
Both bounds are integrable in $s$.

For the remainder put $a_0=|Z|$. For $k=3,4$,~\eqref{eq:scaled-error} gives
\[
 |D^kP_s^{A_s^x}E_s(Y)|\leq Cs^{(1+\eta-k)/2},\qquad |Y|\leq\sqrt{s}.
\]
The third derivative at zero is integrable.
For $s\geq a_0^2$ the integrated Taylor remainder is bounded by $Ca_0^2\int_{a_0^2}^1s^{(\eta-3)/2}\,ds\leq Ca_0^{1+\eta}$.
For $s\leq a_0^2$ the linear term integrates to $O(a_0^{1+\eta})$ and, by~\eqref{eq:scaled-increments} and~\eqref{eq:scaled-error}, for $|Y|\leq a_0$,
\[
 |D^2P_s^{A_s^x}E_s(Y)|\leq
 C\min\bigl\{s^{-1/2}+a_0s^{-1+\eta/2},\,a_0^{1+\eta}s^{-1}\bigr\}.
\]
Integrating the first bound up to $a_0^{2+2\eta}$ and the second from there to $a_0^2$ gives $Ca_0^{1+\eta}\log(e/a_0)$.
Since $\gamma<\eta$, this is $O_\gamma(a_0^{1+\gamma})$, proving~\eqref{eq:scaled-potential}.

In particular, Taylor expansion on $s\geq |Z|^2$ and the Lipschitz bound on $U_x$ give, in the original coordinates,
\begin{equation}\label{eq:scaled-criterion}
 \Delta_zD^2w(t,x)
 =\int_{r^2}^{R^2}D^3P_s^{A_0^x}[c_x\cdot\widehat u(t,\cdot)](x)[z]\,ds+O(r).
\end{equation}
For $r\geq R$ the integral is zero by convention.
Indeed, $D^2w(t,\cdot)$ differs from $D_{\tau,t}(h)D^2H/\mu$ by $O(R)$ by~\eqref{eq:k-terminal}.

\emph{Step 3. Points of $\Sigma(t)$.}
Let $\widehat z$ denote the minimizing slacks and let $\lambda=D_zf(t,x,\widehat z)$ be the corresponding multipliers.
Both are Lipschitz continuous near the graph, are nonnegative and satisfy $\widehat z_i\lambda_i=0$.
At $p\in\Sigma(t)$ both vanish.
We claim that, with the coefficients evaluated at $(t,p)$,
\begin{equation}\label{eq:weak-tangent}
 \widehat u(t,p+Y)=\widehat u(t,p)+D_x\mathcal U(t,p,0)Y+
                J\mathcal P_S(BY)+O(|Y|^{1+\eta}).
\end{equation}
In fact, $\widehat z(t,p+Y)=O(|Y|)$, and Taylor's formula gives
\[
 \lambda(t,p+Y)=BY+S\widehat z(t,p+Y)+R(Y),\qquad |R(Y)|\leq C|Y|^{1+\eta}.
\]
The complementarity conditions are exactly the optimality conditions for $\mathcal P_S(BY+R(Y))$.
By the Lipschitz estimate in the proof of Lemma~\ref{lem:two-rays},
\[
 \widehat z(t,p+Y)=\mathcal P_S(BY+R(Y))=\mathcal P_S(BY)+O(|Y|^{1+\eta}).
\]
Expanding $\mathcal U$ gives~\eqref{eq:weak-tangent}.

At $x=p$ we can therefore replace $c_p\cdot U_p(Y)$ in~\eqref{eq:scaled-potential} by $G_1(Y)=(J^\top c_p)\cdot\mathcal P_S(BY)$ after changing $L_p$.
The linear part drops out, and Step~2 applies to the remaining Lipschitz error bounded by $C|Y|^{1+\eta}$ on $\R^n$.
Since $A_0^p=A(t,p)$ and $\mu J^\top c_p=v_{W(t,\cdot)}(t,p)$, homogeneity gives
\[
 \mu D^3P_s^{A_0^p}G_1(0)=s^{-1}\mathcal A(\tau,t,p).
\]
Thus integration from $r^2$ to $R^2$ in~\eqref{eq:scaled-criterion} gives the factor $2\log(R/r)$ when $r<R$.
This proves~\eqref{eq:local-loss} at $p$.

For the more precise estimate~\eqref{eq:two-scales}, put $a_0=r/R\leq1/2$. By the same homogeneity,
\[
 \frac1{a_0}\int_0^1\Delta_{a_0e}D^2P_s^{A_0^p}G_1(0)\,ds
 =\int_0^{1/a_0^2}\Delta_e D^2P_s^{A_0^p}G_1(0)\,ds.
\]
Subtract the formula for $2a_0$.
On $[1/(4a_0^2),1/a_0^2]$ the integrand is $D^3P_s^{A_0^p}G_1(0)[e]+O(s^{-3/2})$.
The integral is $(2\log 2)\mathcal A(\tau,t,p)[e]/\mu+O(a_0)$.
Since $L_p$ cancels in $Q_{r,e}$, this proves~\eqref{eq:two-scales}.

\emph{Step 4. Points off $\Sigma(t)$.}
Let $l=|x-p|>0$.
At the scales $\sqrt{s}\geq l$, the expansion about $p$ still applies with an integrable error.
Indeed, if $\max\{r,l\}<R$, replace $x$ by $p$ on $\max\{r^2,l^2\}\leq s\leq R^2$ in~\eqref{eq:scaled-criterion}.
We have $|A_0^x-A_0^p|\leq Cl$ and $|c_x-c_p|\leq C(l/R)^\eta$ by~\eqref{eq:scaled-w}.
The fourth derivative and covariance estimates in Proposition~\ref{thm:criterion} bound the error before contraction by
\[
 C\int_{l^2}^{R^2}\bigl(ls^{-3/2}+(l/R)^\eta s^{-1}\bigr)\,ds\leq C.
\]
Thus~\eqref{eq:weak-tangent} gives the leading term in~\eqref{eq:local-loss} after multiplication by $\mu$, up to $O(\mu r)$.

For the smaller scales $r^2\leq s\leq\min\{l^2,R^2\}$ we use a different observation. By~\eqref{eq:weak-distance},
\[
 cl\leq|\beta(t,x)|\leq C\bigl(|\widehat z(t,x)|+|\lambda(t,x)|\bigr).
\]
Hence at least one component of $\widehat z$ or $\lambda$ is bounded below at $x$ by a positive multiple of $l$.
By Lipschitz continuity, this component stays positive on $B_{\epsilon l}(x)$ for a fixed $\epsilon>0$.
If $\lambda_i>0$, set $z_i=0$.
If $\widehat z_i>0$, eliminate $z_i$ by solving $f_{z_i}=0$.
In either case the remaining scalar minimizer is the positive part of the unconstrained critical point, by uniform convexity.

By~\eqref{eq:weak-min} the implicit functions just obtained have uniform spatial $C^{1+\eta}$ bounds on a common neighborhood.
Expanding the control at the scalar minimizer and using the Lipschitz property of the positive part, we obtain, for $|Y|\leq\epsilon l$,
\[
 \widehat u(t,x+Y)=b_1+L_1Y+b_2(\alpha_1+\alpha_2\cdot Y)_+
                         +O(|Y|^{1+\eta})
\]
with uniformly bounded coefficients.
Since this approximation is exact at $Y=0$, the error outside the ball is bounded by $C|Y|$.
Its total contribution before contraction is bounded by
\[
 C\int_0^{l^2}\bigl(s^{-1+\eta/2}+s^{-1}e^{-c l^2/s}\bigr)\,ds\leq C .
\]
The affine part contributes zero, and the one-dimensional identity in Corollary~\ref{cor:box} bounds the integral for the positive part uniformly.
This proves~\eqref{eq:local-loss}.

By~\eqref{eq:discount-W}, $D^2\Theta(\tau,t,\cdot)-D^2W(t,\cdot)$ is Lipschitz continuous.
Thus~\eqref{eq:local-loss} gives~\eqref{eq:loss-max}, with the lower bound obtained at a maximizing $p$ and direction.
Boundary points of the graph are limits of interior points.
Lemma~\ref{lem:two-rays} now gives the Lipschitz criterion on $K_0$.
\end{proof}

The same calculation also explains why $D^3V$ can have a logarithmic loss even under exponential discounting.
Let $\partial_\xi V=DV\cdot\xi$, $\xi\in\R^n$.
We have
\[
 J^\top\ell_{\partial_\xi V}=-B\xi,\qquad p\in\Sigma(t),
\]
where both sides are evaluated at $(t,p)$.
Indeed, when we differentiate $f$ in $x$, the terms with $G_w$ vanish.
Differentiating next in $z$ gives $J^\top$ times the control derivative of the sum of the explicit spatial derivative of $H_d$ in direction $\xi$ and $\LL_t^u\partial_\xi V$.
The identity now follows from~\eqref{eq:ell-w}.
Thus Corollary~\ref{cor:tangent} and~\eqref{eq:weak-tangent} yield
\begin{equation}\label{eq:diagonal-rays}
 \lim_{r\downarrow0}\frac{\Delta_{re} D^2\partial_\xi V(t,p)}{r\log(1/r)}
 =2\mathcal T(A,S,B;B\xi)[e],\qquad |e|=1 .
\end{equation}
The maximum norm over $e$ is comparable to $|S_{12}|\,|B\xi|$ by Lemma~\ref{lem:two-rays}.
If $S_{12}\ne0$ the logarithmic loss for $D^3V$ occurs in all directions transverse to $\Sigma(t)$.
For the evaluation Hessian the corresponding vector $v_{W(t,\cdot)}$ vanishes under exponential discounting.

\subsection{The contribution of the running cost}\label{sec:running}
Suppose that $H=0$.
Estimate~\eqref{eq:terminal-w-jet} alone gives an integral with kernel $l^{-1/2}$.
To obtain the additional factor $T-t$ in~\eqref{eq:discount-joint}, we use the fact that at $T$ the running cost along the strategy is itself the minimum of a smooth function.
Its gradient is Lipschitz continuous even when the strategy is only Lipschitz continuous.
\begin{proof}[Proof of~\eqref{eq:discount-joint} in space for $H=0$]
Let $L_s(x)=\ell(s,x,\widehat u(s,x))$. By Lemma~\ref{lem:envelope}, $L_T=\bar F$ has a bounded Lipschitz gradient. We have
\begin{equation}\label{eq:running-regular}
 \|L_s-\bar F\|_\infty+[L_s-\bar F]_{x;1}\leq C(T-s).
\end{equation}
Indeed, joint Lipschitz continuity gives the supremum bound.
Differentiating $L_s=\BB(s,x,\jett V)-\LL_s^{\widehat u}V$ almost everywhere gives
\[
 D_iL_s=\ell_{x_i}(s,x,\widehat u)
       -D_u(\LL_s^uV)\big|_{u=\widehat u}\cdot D_i\widehat u .
\]
The first term differs from $D_i\bar F$ by $O(T-s)$ and the second is $O(T-s)$ since $\jett V(T,\cdot)=0$ and $\jett V$ is Lipschitz continuous in $s$.

We record the estimate for a general weight $k$ in~\eqref{eq:k-equation}, since we shall later need to allow changes of sign. Put
\[
 N_h(k)=\int_0^h|k(l)|\,dl+
      \sup_{0\leq v<h}\sqrt{h-v}\int_v^h\frac{|k(l)|}{\sqrt{l-v}}\,dl .
\]
In particular $N_h(k)\leq3h\|k\|_\infty$. We have
\begin{equation}\label{eq:running-jets}
 \sup_{t\leq s\leq T}\|\jett W_k(s)\|_\infty\leq C N_h(k),\qquad h\ \text{small}.
\end{equation}
To prove this estimate, freeze the matrix at the point where derivatives are taken, starting at $s=t+v$.
In the convolution with $\bar F$, both spatial derivatives can be taken on $\bar F$ in the weak sense.
This gives a bound $C\int_v^h|k(l)|\,dl$.
For $L_{t+l}-\bar F$, take one derivative on the kernel and use~\eqref{eq:running-regular} to obtain the bound
\[
 C\int_v^h\frac{(h-l)|k(l)|}{\sqrt{l-v}}\,dl\leq C\sqrt h\,N_h(k).
\]
The drift and the error from freezing the matrix contribute at most $C\sqrt h$ times the left-hand side of~\eqref{eq:running-jets} and can be absorbed.

For $k=D_{\tau,t}$,~\eqref{eq:running-jets} bounds $\|\jett W(t,\cdot)\|_\infty$ by $C\rho h^2$.
The proof of~\eqref{eq:discount-error} now gives
\begin{equation}\label{eq:running-upper}
 |\Delta_z D^2\Theta(\tau,t,x)|\leq C\bigl[r+(t-\tau)(T-t)^2m_t(r)\bigr].
\end{equation}
For $h$ bounded away from zero use~\eqref{eq:main-space}. This argument does not require positivity of $\mathcal D$.
\end{proof}

For the converse we need the leading term of the same estimate, with its sign.
For $H=0$, $p=p(t,y)$ and $p_0=p(T,y)$ as in~\eqref{eq:weak-graph}, we claim that
\begin{equation}\label{eq:k-running}
 \left|\jett W_k(t,p)-\jett_F(p_0)\int_0^h k(l)\,dl\right|
 \leq C\sqrt h\, N_h(k).
\end{equation}
In view of the proof of~\eqref{eq:running-jets}, it remains to estimate the convolution of $\bar F$.
Let $\widetilde A_l$ be the average of $\bar A(\cdot,p)$ on $[t,t+l]$.
Since $|\widetilde A_l-A(T,p_0)|+|p-p_0|\leq Ch$, we have, for $0<l\leq h$,
\[
 \bigl|\jett P_l^{\widetilde A_l}\bar F(p)-\jett_F(p_0)\bigr|
 \leq C\bigl(\sqrt l+h+h/\sqrt l\bigr).
\]
Indeed,~\eqref{eq:terminal-second} and homogeneity give $O(\sqrt l)$ at $p_0$ with matrix $A(T,p_0)$.
Since $\bar F$ has bounded first and weak second derivatives, changing the matrix costs $O(h)$ and translating the center costs $O(h/\sqrt l)$ by Gaussian scaling.
Integration against $|k(l)|$ gives~\eqref{eq:k-running}.

\subsection{The motion of the weakly active constraints}\label{sec:moving}
Suppose that $p\in\Sigma(t)$ and that $p+rc$ follows $\Sigma(t+r)$ to first order.
Along this displacement we expect the variation of the Hessian to be $O(r)$.
If this is the case, the logarithmic term in a time increment at a fixed point must come from the spatial increment in the opposite direction $-rc$.
The following proposition makes this observation precise.
Its first estimate is valid without any assumption on the number of weakly active constraints.

\begin{proposition}\label{prop:motion}
For~\eqref{eq:discount-cost} let $h=T-t$ be sufficiently small, $0\leq\tau<t$, $0<r\leq h$. Then
\begin{equation}\label{eq:motion-upper}
 |\delta_t D^2\Theta(\tau,t,x)|\leq C\bigl[r+\|\jett W(t,\cdot)\|_\infty m(r)\bigr],
 \qquad \delta=r .
\end{equation}
In the setting of Proposition~\ref{prop:local-loss}, for $x=x_*+\xi+y\in K_0$ and $p=p(t,y)$,
\begin{equation}\label{eq:motion-local}
 \delta_t D^2\Theta(\tau,t,x)
 =-2r\mathcal A(\tau,t,p)[c(t,p)]\log^+\!\left(\frac{\sqrt h}{\max\{r,|x-p|\}}\right)+O(r),
\end{equation}
where $c(t,p)$ is any bounded solution of $B(t,p)c(t,p)=-\partial_t\beta(t,p)$. Consequently
\begin{equation}\label{eq:motion-max}
 \mathfrak M_{K_0}(\tau,t)=2\max_{p\in\Sigma(t)}|\mathcal A(\tau,t,p)[c(t,p)]|.
\end{equation}
At $p\in\Sigma(t)$ the pointwise Lipschitz bound in time holds exactly when
\[
 S_{12}(t,p)\,|v_{W(t,\cdot)}(t,p)|\,|\partial_t\beta(t,p)|=0 .
\]
\end{proposition}
\begin{proof}
\emph{Step 1. An estimate for translated increments.}
If $r\geq h/4$,~\eqref{eq:compat-time} gives $O(r)$, as does the leading term in~\eqref{eq:motion-local} since $\|\mathcal A\|_*\leq Ch$ by~\eqref{eq:terminal-w-jet}.

For $0<r<h/4$ and a fixed bounded vector $c$, set $\Delta^c_r F(s,y)=F(s+r,y+rc)-F(s,y)$, $v=\Delta^c_r W$ and $W^+=W(s+r,y+rc)$.
With $\bar A=a(\cdot,\cdot,\widehat u)$, $\bar b=b(\cdot,\cdot,\widehat u)$, we have on $[t,t+h/2]$
\begin{equation}\label{eq:shifted}
 \begin{aligned}
 v_s+\LL_s^{\widehat u}v&=G_r,\\
 G_r&=-\Delta^c_r\bigl(D_{\tau,t}(s-t)\ell(s,y,\widehat u)\bigr)
   -\tr\bigl((\Delta^c_r\bar A) D^2W^+\bigr)-(\Delta^c_r\bar b)\cdot DW^+ .
 \end{aligned}
\end{equation}
By~\eqref{eq:k-equation} and~\eqref{eq:scaled-w}, $\|W_s\|_\infty+\|\jett W\|_\infty\leq Ch$, so $\|v\|_\infty\leq Crh$.
Also $[G_r]_{x;\eta}\leq C$ for fixed $0<\eta<1$ by~\eqref{eq:target-bound}.
At a base point $x$, suppose for some $a_r$ and $M\geq0$ that
\begin{equation}\label{eq:shifted-source}
 |G_r(t+l,y)-a_r|\leq Cr\bigl(M+l^{\eta/2}+r^{\eta/2}+|y-x|^\eta\bigr),
 \qquad 0\leq l\leq h/2 .
\end{equation}
We claim that
\begin{equation}\label{eq:shifted-bound}
 |D^2v(t,x-rc)|\leq C\bigl[r+M m(r)\bigr].
\end{equation}

Let $P_{t,t+l}$ be the transition operator of the equilibrium state.
For bounded H\"older continuous $g$, $0<l\leq1$ and a constant $a_0$,
\begin{equation}\label{eq:local-kernel}
 |D^2P_{t,t+l}g(X)|\leq\frac C l
       \sup_y\frac{|g(y)-a_0|}{1+|y-X|^2/l}.
\end{equation}
Indeed, the second moment bound for state increments bounds $|P_{s,t+l}(g-a_0)|$ on $[t,t+l/2]\times B_{\sqrt l}(X)$ by a constant times the supremum in~\eqref{eq:local-kernel}.
Rescale and apply (E2), first for smooth approximations and then by uniform convergence and interior compactness.

Represent $v(t)$ with terminal time $t+h/2$.
By~\eqref{eq:local-kernel} the terminal contribution to $D^2v$ is $O(r)$.
For the source take $X=x-rc$ and $a_0=G_r(t+l,X)$ or $a_r$ in~\eqref{eq:local-kernel}.
By~\eqref{eq:shifted-source} we obtain the bound
\[
 C\int_0^{h/2}\frac1l
      \min\bigl\{l^{\eta/2},\,r(M+l^{\eta/2}+r^{\eta/2})\bigr\}\,dl
 \leq C\bigl[r+M m(r)\bigr].
\]
Splitting at $r^{2/\eta}$ also justifies differentiation and proves~\eqref{eq:shifted-bound}.

For any bounded $c$, the running term in $G_r$ satisfies~\eqref{eq:shifted-source} with $M=0$ and $a_r=-rD_{\tau,t}'(0)\ell(t,x,\widehat u(t,x))$.
Indeed, $D_{\tau,t}(0)=0$ and~\eqref{eq:weight-bound} give a local error $Cr(l+r+|y-x|)$.
For the other terms use $|\Delta^c_r\bar A|+|\Delta^c_r\bar b|\leq Cr$ and the uniform $\Y\eta$ bound on $\jett W$ to take $M=\|\jett W(t,\cdot)\|_\infty$.
Since $D^2\Theta(t,t+r,\cdot)-D^2V(t,\cdot)=O(r)$ by~\eqref{eq:gap-id}, taking $c=0$ gives~\eqref{eq:motion-upper}.

\emph{Step 2. Choice of the translation.}
We next choose $c$ to make $M=0$ in~\eqref{eq:shifted-source}.
The only difficulty arises from the dependence of the coefficients on the minimizing slacks.
We choose the direction $(1,c)$ so that the first variation of their optimality conditions, with the slacks fixed, vanishes at the base point.

Allow one or two weak slacks in Section~\ref{sec:two-weak}, with $D_x\beta$ of full row rank.
Put $P=D_zf$ and take $c=c(t,x)$ of least norm satisfying
\begin{equation}\label{eq:translate}
 (\partial_t+c\cdot D_x)P(t,x,\widehat z(t,x))=0,
\end{equation}
with the last argument fixed. This is possible in a slightly larger neighborhood by the rank condition. On $t\leq s\leq t+3h/4$,
\begin{equation}\label{eq:velocity-strip}
 \|\partial_t\jett V\|_\infty\leq C,\qquad
 [\partial_t\jett V]_{x;\eta}+[\partial_t\jett V]_{t;\eta/2}\leq C h^{-\eta/2}.
\end{equation}
Indeed, apply (E2) on the rescaled cylinders of radius comparable to $\sqrt h$ in Step~2 of Lemma~\ref{lem:timejet}, and use the supremum bound at larger parabolic distances.
By~\eqref{eq:target-bound} the same estimates hold for the partial derivatives in $(s,y)$ of $P$ and of $a,b$ composed with $\mathcal U(s,y,z)$, uniformly for small $z$.
Hence
\[
 |c(t,x)|\leq C,\qquad |c(t,x)-c(t,p)|\leq Ch^{-\eta/2}|x-p|^\eta
\]
by the formula for a right inverse and the Lipschitz bound on $\widehat z$.

For $s=t+l$ the two variational inequalities and uniform convexity give
\begin{align*}
 |\Delta^c_r\widehat z(s,y)|
 &\leq C|P(s+r,y+rc,\widehat z(s,y))-P(s,y,\widehat z(s,y))|\\
 &\leq Crh^{-\eta/2}\bigl(l^{\eta/2}+r^{\eta/2}+|y-x|^\eta\bigr)
\end{align*}
locally.
The last inequality follows by integration in direction $(1,c)$ using~\eqref{eq:translate} and the Lipschitz bound on $\widehat z$.
Thus
\[
 \Delta^c_r\bar A(s,y)=rA'+O\bigl(rh^{-\eta/2}(l^{\eta/2}+r^{\eta/2}+|y-x|^\eta)\bigr),
\]
where $A'$ is the derivative of $a(t,x,\mathcal U(t,x,z))$ in direction $(1,c)$ at fixed $z=\widehat z(t,x)$.
The same holds for $\bar b$ with derivative $b'$.
Outside the neighborhood use the joint Lipschitz bounds, taking base points in a smaller cylinder.

The factor $h^{-\eta/2}$ in the remainder is harmless in~\eqref{eq:shifted}, since $\|\jett W\|_\infty\leq Ch$.
In the terms with $rA',rb'$ replace $\jett W^+$ by $\jett W(t,x)$ using its $\Y\eta$ bound.
Thus~\eqref{eq:shifted-source} holds with $M=0$ after subtracting $r\tr(A'D^2W(t,x))+rb'\cdot DW(t,x)$ from $a_r$.
In particular,~\eqref{eq:shifted-bound} gives
\[
 D^2W(t+r,x)-D^2W(t,x-rc)=O(r).
\]
Subtracting $D^2W(t,x)$ and using~\eqref{eq:discount-W} and~\eqref{eq:gap-id}, we obtain
\begin{equation}\label{eq:motion-transfer}
 D^2\Theta(\tau,t+r,x)-D^2\Theta(\tau,t,x)
       =\Delta_{-rc(t,x)}D^2 W(t,x)+O(r).
\end{equation}
The same identity with $c=0$ holds in a neighborhood with no weak slacks, by the coefficient calculation with no $z$ variable.

\emph{Step 3. Evaluation of the coefficient.}
Insert~\eqref{eq:local-loss} in~\eqref{eq:motion-transfer}.
Replacing $r|c(t,x)|$ by $r$ in the logarithm costs $O(r)$ since $b|\log b|$ is bounded for bounded $b>0$.
Replacing $c(t,x)$ outside it by $c(t,p)$ costs $O(r)$ by the bound on $b^\eta\log^+(1/b)$ for $b=|x-p|/\sqrt h$.

At $p$,~\eqref{eq:translate} gives $Bc=-\partial_t\beta$, and~\eqref{eq:two-rays-direction} makes the contraction independent of the solution.
This proves~\eqref{eq:motion-local}, also at $c=0$ by continuity.
Maximizing on $\Sigma(t)$ gives~\eqref{eq:motion-max}.

The forward criterion follows from~\eqref{eq:two-rays-direction}.
For backward increments at fixed $\tau<t<T$ apply~\eqref{eq:motion-local} at $t-r$.
Its coefficient on the graph is locally H\"older continuous in time by~\eqref{eq:target-bound},~\eqref{eq:velocity-strip}, the implicit equation for $p$ and Lemma~\ref{lem:two-rays}.
If zero at $t$, its product at $t-r$ with $\log(1/r)$ remains bounded.
\end{proof}

We can now complete the proof of the bounds in Theorem~\ref{thm:discount-upper}.
For $H=0$,~\eqref{eq:running-jets} and~\eqref{eq:motion-upper} give the time estimate in~\eqref{eq:discount-joint} with $j=2$.
For $\tau=t$ use~\eqref{eq:gap-id}.
To estimate a joint increment from $(t,x)$ to $(s,y)$ near $T$, first use~\eqref{eq:running-upper} at time $t$ and then the time estimate at $y$.
Away from $T$ use~\eqref{eq:gap-id} and Lemma~\ref{lem:endpoint-linear}.

\subsection{Identification of the relative weights}\label{sec:fixed-data}
We are now ready to prove~\eqref{eq:terminal-converse}--\eqref{eq:loss-distance} under~\eqref{eq:weak-min} and~\eqref{eq:weak-test}, with~\eqref{eq:velocity-test} added for the time estimates.
We first separate the quantities determined by the terminal minimization from those determined by $\mathcal D$.
We then show how the latter can be estimated from the logarithmic coefficients on the whole time triangle $\Gamma_\delta$.

\begin{proof}[Proof of the converse under the conditions at $x_*$]
\emph{Step 1. The spatial coefficient.}
For $p=p(t,y)$ and $p_0=p(T,y)$, let
\[
 \begin{aligned}
 \mathcal A_j(p_0)&=\mathcal T\bigl(A(T,p_0),S(T,p_0),B(T,p_0);v^{[j]}(p_0)\bigr),\\
 C_j&=2\max_{p_0\in\Sigma(T)}\|\mathcal A_j(p_0)\|_* .
 \end{aligned}
\]
By Lemma~\ref{lem:two-rays}, $C_j>0$. For a weight $k$ on $[0,h]$, we use the notation
\[
 \begin{aligned}
 I_1(k,h)&=k(h),& I_2(k,h)&=\int_0^h k(l)\,dl,\\
 N_1(k,h)&=\|k\|_\infty,& N_2(k,h)&=N_h(k).
 \end{aligned}
\]
Here $I_j$ gives the leading term, whereas $N_j$ controls the error even if $k$ changes sign. With $k=D_{\tau,t}$, we have
\begin{equation}\label{eq:tensor-terminal}
 \bigl\|\mathcal A(\tau,t,p)-I_j(k,h)\mathcal A_j(p_0)\bigr\|_*
 \leq C\sqrt h\,N_j(k,h).
\end{equation}
Indeed,~\eqref{eq:k-terminal} and~\eqref{eq:k-running} give this error for the jets in the two cases.
From $(t,p)$ to $(T,p_0)$ the changes in $A,S,\mathcal J$ are $O(h)$ by~\eqref{eq:weak-distance}.
The change in $B$ is $O(\sqrt h)$ by its time regularity and smoothness at $T$.
The local Lipschitz continuity in Lemma~\ref{lem:two-rays} gives~\eqref{eq:tensor-terminal}.
Taking maxima in~\eqref{eq:loss-max}, we obtain
\begin{equation}\label{eq:loss-defect}
 \bigl|\mathfrak L_{K_0}(\tau,t)-C_j|I_j(k,h)|\bigr|\leq C\sqrt h\,N_j(k,h).
\end{equation}
\emph{Step 2. The temporal coefficient.}
In view of~\eqref{eq:motion-max}, we also need an expansion for the velocity of $\Sigma(t)$. We claim that
\begin{equation}\label{eq:motion-terminal}
 \partial_t\beta(t,p(t,y))=b_{\mathcal D}(p(T,y))+O(\sqrt h).
\end{equation}

Since $\partial_1\mathcal D(T,T)=-\partial_2\mathcal D(T,T)$, $z=V_t$ in~\eqref{eq:Vt-linear} has terminal value $\psi=-\partial_2\mathcal D(T,T)H-\bar F$.
Freezing the diffusion matrix at $p$ gives
\[
 \jett z(t,p)=\jett P_h^{A(T,p_0)}\psi(p_0)+O(\sqrt h)
             =-\partial_2\mathcal D(T,T)\jett H(p_0)-\jett_F(p_0)+O(\sqrt h).
\]
Indeed, $q_t=(Z_1)_t(t,t)+Z_2(t,t)$ is uniformly Lipschitz continuous in space by~\eqref{eq:trace-derivative} and~\eqref{eq:mixed-lip}, as are $\BB_t$ and the drift term in~\eqref{eq:Vt-linear}.
The error from freezing the matrix is bounded by $C|x-p|$ by~\eqref{eq:time-jet}.
Thus the integral in~\eqref{eq:frozen} contributes $O(\sqrt h)$ by~\eqref{eq:gauss-moment}, taking terminal time $T-\epsilon$ first and using~\eqref{eq:time-jet-barrier}.
For the terminal convolution we use the estimate in the proof of~\eqref{eq:k-running} at $l=h$.
By~\eqref{eq:terminal-second} the same estimate for $\bar F$ holds when $H\ne0$.

It remains to pass from the expansion for $\jett z$ to that for $\partial_t\beta$.
Recall that $G_w=0$ in the reduced minimization.
Differentiating $f$ in the jet and then in the slacks gives $\mathcal J$ as the derivative of $\beta$ in the jet.
The chain rule and~\eqref{eq:weak-distance} give~\eqref{eq:motion-terminal}.

Let $c_{\mathcal D}(p_0)$ be the solution of least norm of $B(T,p_0)c_{\mathcal D}(p_0)=-b_{\mathcal D}(p_0)$ and set
\[
 C_{j,\mathrm{time}}(\mathcal D)=2\max_{p_0\in\Sigma(T)}|\mathcal A_j(p_0)[c_{\mathcal D}(p_0)]|.
\]
By~\eqref{eq:two-rays-direction} this constant is bounded above and away from zero uniformly in the stated class, since $|b_{\mathcal D}(x_*)|$ is bounded below by the distance in~\eqref{eq:velocity-test}.
For the least norm solutions,~\eqref{eq:motion-terminal} gives $c(t,p)=c_{\mathcal D}(p_0)+O(\sqrt h)$.
Thus~\eqref{eq:motion-max} and~\eqref{eq:tensor-terminal} yield
\begin{equation}\label{eq:motion-defect}
 \bigl|\mathfrak M_{K_0}(\tau,t)-C_{j,\mathrm{time}}(\mathcal D)|I_j(k,h)|\bigr|
 \leq C\sqrt h\,N_j(k,h).
\end{equation}

\emph{Step 3. Comparison of the terminal and running weights.}
For small $\delta>0$ put
\[
 E_j(\tau,t)=I_j(D_{\tau,t},h),\qquad
 M_j=\sup_{(\tau,t)\in\Gamma_\delta}\frac{|E_j(\tau,t)|}{(T-t)^j},\qquad j=1,2.
\]
Both suprema are finite by~\eqref{eq:weight-bound}.
In particular, $M_1$ is the right hand side of~\eqref{eq:kernel-distance}.
For $H=0$, however, the leading term involves
\[
 E_2(\tau,t)=\int_t^T\bigl[\mathcal D(\tau,s)-\mathcal D(\tau,t)\mathcal D(t,s)\bigr]\,ds .
\]
At a fixed pair $(\tau,t)$ this integral may vanish by cancellation.
The point is that we have information on $E_2$ for \emph{all} pairs in $\Gamma_\delta$.
We shall use it to prove that
\begin{equation}\label{eq:weight-comparison}
 M_1\asymp M_2,\qquad
 \max_{0\leq l\leq h}|D_{\tau,t}(l)|\leq C h M_j,\qquad j=1,2.
\end{equation}

Fix $(\tau,t)\in\Gamma_\delta$ and let $k_0(s)=D_{\tau,t}(s-t)$, $t\leq s\leq T$. The identity
\[
 \mathcal D(s,T)k_0(s)=E_1(\tau,t)-E_1(\tau,s)+\mathcal D(\tau,t)E_1(t,s)
\]
gives $\|k_0\|_\infty\leq ChM_1$, and hence $M_2\leq CM_1$.

For the converse, we keep $\tau,t$ fixed and compare the two integrals $E_2(\tau,s)$ and $E_2(t,s)$ with the same lower limit $s$.
For $t\leq s<T$, let
\[
 R(s)=\int_s^T\mathcal D(s,v)\,dv,\qquad
 w(s)=\frac{1}{R(s)}\int_s^T k_0(v)\,dv .
\]
The function $w$ is a normalized integral of $k_0$ over $[s,T]$. A direct computation gives
\[
 R(s)(w(s)-k_0(s))=E_2(\tau,s)-\mathcal D(\tau,t)E_2(t,s).
\]
Since $R(s)\asymp T-s$ and $R'(s)=-1+O(T-s)$,
\[
 |w(s)-k_0(s)|\leq C(T-s)M_2,\qquad
 |w'(s)|=\frac{|k_0(s)+R'(s)w(s)|}{R(s)}\leq C(M_2+|w(s)|).
\]
Since $|w(t)|=|E_2(\tau,t)|/R(t)\leq ChM_2$, Gronwall's inequality yields $|w(s)|\leq ChM_2$ throughout $[t,T)$.
The first inequality then gives $\|k_0\|_\infty\leq ChM_2$, including $s=T$ by continuity.
In particular $M_1\leq CM_2$, completing the proof of~\eqref{eq:weight-comparison}.

\emph{Step 4. The converse.}
Write $\mathfrak N=\mathfrak L$ or $\mathfrak M$.
By the proof of~\eqref{eq:discount-error},~\eqref{eq:motion-upper},~\eqref{eq:k-terminal} and~\eqref{eq:running-jets},
\[
 \mathfrak N_K(\tau,t)\leq Ch^{j-1}\|D_{\tau,t}\|_\infty\leq Ch^jM_j .
\]
Since $N_j(k,h)\leq3h^{j-1}\|k\|_\infty$,~\eqref{eq:loss-defect} and~\eqref{eq:motion-defect} give
\[
 \mathfrak N_{K_0}(\tau,t)\geq c|E_j(\tau,t)|-C\sqrt h\,h^j M_j .
\]
The upper bound holds on the prescribed ball $K$, whereas the lower bound uses only the smaller neighborhood $K_0$.
Divide by $h^j$ and take the supremum over $\Gamma_\delta$.
Since $K_0\subset K$, it follows that
\[
 (c-C\sqrt\delta)M_j\leq \sup_{\Gamma_\delta}\frac{\mathfrak N_{K_0}(\tau,t)}{h^j}
 \leq\sup_{\Gamma_\delta}\frac{\mathfrak N_K(\tau,t)}{h^j}\leq CM_j .
\]
Choosing $C\sqrt\delta<c/2$ and using~\eqref{eq:weight-comparison} proves~\eqref{eq:kernel-distance}.

If $Y(\tau,t,\cdot)$ is Lipschitz continuous on $K$ for each $(\tau,t)\in\Gamma_\delta$, then $\mathfrak L_{K_0}=0$ since $K_0\subset\operatorname{int}K$.
No uniform bound on the Lipschitz constants is needed for this conclusion.
Thus $M_1=0$ and~\eqref{eq:weight-comparison} gives $D_{\tau,t}=0$ on $[0,h]$ for each such pair.
Conversely, in this case $\Theta(\tau,t,x)=\mathcal D(\tau,t)V(t,x)$, so $Y$ is jointly Lipschitz continuous.
This proves~\eqref{eq:terminal-converse}.

\emph{Step 5. Stationary discounts.}
For a stationary discount the coefficient can be expressed in terms of the departure of $d$ from the differential equation for an exponential.
Set
\[
 F_d(\rho)=d'(\rho)-d'(0)d(\rho).
\]
Since $D_\rho(l)=lF_d(\rho)+O(\rho l^2)$, we have
\[
 I_j(D_\rho,h)=\frac{h^j}{j!}F_d(\rho)+O(\rho h^{j+1}),\qquad
 N_j(D_\rho,h)\leq C\rho h^j.
\]
Substituting into~\eqref{eq:loss-defect} gives
\begin{equation}\label{eq:terminal-rate}
 \frac{j!\,\mathfrak L_{K_0}(t-\rho,t)}{(T-t)^j}
 =C_j|F_d(\rho)|+O\bigl(\rho\sqrt{T-t}\bigr),\qquad 0\leq\rho\leq t .
\end{equation}
By~\eqref{eq:motion-defect} the same formula holds for $\mathfrak M_{K_0}$ with $C_{j,\mathrm{time}}(d)$ in place of $C_j$.

If $d\notin\mathcal E$, then $|F_d|$ is bounded away from zero on some interval with closure in $(0,T)$.
By~\eqref{eq:tensor-terminal},~\eqref{eq:motion-terminal} and~\eqref{eq:two-rays-direction}, shrinking $K_0$ if necessary, both logarithmic orders occur at every $p\in\Sigma(t)$ for such $\rho$ and $t$ near $T$.

Conversely, spatial Lipschitz continuity on $K$ for fixed $\tau$ along $t_k\uparrow T$ gives $F_d(T-\tau)=0$ by~\eqref{eq:terminal-rate}.
This proves the assertion for a dense set in Remark~\ref{rem:weights}.

Furthermore,
\[
 \|F_d\|_\infty\leq M_1\leq C\|F_d\|_\infty,\qquad
 \|F_d\|_\infty\asymp\operatorname{dist}_1(d,\mathcal E).
\]
Indeed, letting $h\downarrow0$ with $\rho<T$ fixed gives the lower bound on $M_1$. For the upper bound integrate
\[
 D_\rho'(l)-d'(0)D_\rho(l)=F_d(\rho+l)-d(\rho)F_d(l),\qquad D_\rho(0)=0.
\]
The same variation of constants formula applied to $d'-d'(0)d=F_d$ gives
$\|d-e^{d'(0)\cdot}\|_{C^1[0,T]}\leq C\|F_d\|_\infty$.
For the reverse estimate, take exponentials $f$ approaching the infimum in $C^1$.
Since $F_f=0$ and these exponentials have a common $C^1$ bound, subtraction gives $\|F_d\|_\infty\leq C\|d-f\|_{C^1[0,T]}$.
This proves~\eqref{eq:loss-distance}.

For $j=1$ the same argument as in Step~4, without division by $h$, gives
\[
 \sup_{\Gamma_\delta}\mathfrak N_K(\tau,t)\asymp
 M(\delta):=\sup_{\substack{\rho\geq0,\ 0<s\leq\delta\\ \rho+s\leq T}}|D_\rho(s)|.
\]
Indeed $\sup_{\Gamma_\delta}|E_1|=M(\delta)$ and $\|D_{\tau,t}\|_\infty\leq M(\delta)$, so the error is bounded by $C\sqrt\delta M(\delta)$.

To compare $M(\delta)$ with $\operatorname{dist}_0(d,\mathcal E)$, put $f_0=\log d$. By the common lower bound on $d$,
\[
 |f_0(\rho+s)-f_0(\rho)-f_0(s)|\leq C M(\delta)
 \quad\text{for }s\leq\delta,\quad \rho+s\leq T.
\]
Subdivide $s\leq T-\rho$ into $N=\lceil T/\delta\rceil$ equal parts and sum the inequalities, first starting at $\rho$ and then at zero.
It follows that the supremum $E$ of the left hand side over the whole triangle is at most $2CNM(\delta)$.

To compare $f_0$ with a linear function, let $g_0(s)=f_0(s)-s f_0(T)/T$.
Subtracting this linear term leaves the preceding inequality unchanged.
For $s\leq T/2$, comparison with $g_0(2s)$ gives $2|g_0(s)|\leq\|g_0\|_\infty+E$.
For $s>T/2$, use $g_0(T)=0$ to get $|g_0(s)|\leq |g_0(T-s)|+E$ and apply the first estimate to $T-s$.
Thus $2|g_0(s)|\leq\|g_0\|_\infty+3E$ throughout $[0,T]$, so $\|g_0\|_\infty\leq3E$.
Exponentiation gives $\operatorname{dist}_0(d,\mathcal E)\leq C_\delta M(\delta)$.
The reverse bound follows by comparison with a uniformly bounded minimizing sequence of exponentials.
\end{proof}

\subsection{Perturbations of the terminal minimization}\label{sec:perturbations}
We have so far imposed conditions at a particular point $x_*$.
It remains to show that an arbitrarily small perturbation of the data leads either to a problem with at most one weakly active constraint everywhere on $K$, or to one with a point $x_*$ at which the preceding argument applies.
These perturbations will be made independently of the discount function.

For fixed $U,K$, write
\[
 \begin{aligned}
 \mathcal G&=(b,a),\qquad \zeta=(p,P),\qquad \langle\mathcal G,\zeta\rangle=b\cdot p+\tr(aP),\\
 L(t,x,u;\zeta)&=\ell(t,x,u)+\langle\mathcal G(t,x,u),\zeta\rangle .
 \end{aligned}
\]
Use the coordinates of Section~\ref{sec:two-weak} with one component of $z$ per weakly active constraint.
Denote by $f(t,x,z;\zeta)$ the reduced objective with $\jett V$ replaced by $\zeta$.
Then
\begin{equation}\label{eq:reduced-jet}
 D_\zeta D_z f(T,x,0;\jett H(x))=\mathcal J(T,x).
\end{equation}

\begin{proof}[Completion of the proof of Theorem~\ref{thm:terminal}]
\emph{Step 1. Stability of the minimization.}
Fix $x_*\in K$ and its terminal minimizer $u_*$.
Compactness and uniqueness give a strict gap outside any neighborhood of $u_*$.
Hence for $(t,x,\zeta)$ near $(T,x_*,\jett H(x_*))$ and small perturbations of the data, every minimizer lies in the coordinate neighborhood.
There $\partial_{\tilde z}L>0$, so $\tilde z=0$.
By Assumption~\ref{ass:terminal}(ii) the remaining objective is uniformly convex on a small convex box in $(z,w)$.
The variational inequalities in Remark~\ref{rem:selector-sufficient} give uniqueness and a Lipschitz bound in $(t,x,\zeta)$.
The slacks and multipliers are continuous by independence of the active gradients, with zero multipliers on inactive constraints.

A finite cover gives uniform bounds near $\{(T,x,\jett H(x)):x\in K\}$.
Thus small smooth perturbations of $\ell,b,\sigma$ supported near $\{T\}\times K$ and of $H$ near $K$ are allowed.
Shrink the supports and $\epsilon$ in~\eqref{eq:terminal-tube}.
Near the supports use the preceding bounds and elsewhere the original selector.
This covers all sufficiently close pairs.
For the other pairs use boundedness of $U$.
Additional positive multipliers only fix some of the old weak slacks, preserving positive definiteness on the remaining variables.

\emph{Step 2. Two open sets.}
Let $\mathcal O_1$ consist of data with at most one weakly active constraint at each $x\in K$ and $D_x\beta(T,x)\ne0$ whenever there is one.
A positive slack or multiplier remains positive locally, so Step~1 and compactness give openness.

Near $\{T\}\times K$ the feedback is locally $C^{1+\eta}$ in space or involves one positive part after eliminating the free variables.
As in Step~4 of Proposition~\ref{prop:local-loss}, Corollary~\ref{cor:box} and Proposition~\ref{thm:criterion} give the spatial Lipschitz bound.
For the time estimate, apply~\eqref{eq:motion-transfer} with $c=0$ or with one weak slack, respectively, and use~\eqref{eq:compat-time} for increments at least $(T-t)/4$.
For $\tau=t$ use~\eqref{eq:gap-id}.
A finite cover gives the joint bound on $K$.

Let $\mathcal O_2$ consist of data with exactly two weakly active constraints at some $x_*\in\operatorname{int}K$ satisfying~\eqref{eq:weak-test} and~\eqref{eq:velocity-test}.
Fixing $y$ in~\eqref{eq:weak-graph}, the rank condition preserves a zero of $\beta(T,\cdot)$ under small $C^4$ perturbations.
Step~1 gives the minimizer and dominated convergence gives continuity of the Gaussian average in~\eqref{eq:terminal-second}.
Hence $\mathcal O_2$ is open.
Section~\ref{sec:fixed-data} applies on $\mathcal O_2$.

\emph{Step 3. Density.}
We consider the two possibilities separately.
First suppose that at most one constraint is weakly active at each point of $K$.
By compactness this property persists under small perturbations.
Add $\lambda\cdot u$ to $\ell$ with a smooth cutoff equal to one near $\{T\}\times K$, as in Step~1.
In a chart with one weak slack, set
\[
 \widetilde F(x,z,w,\lambda)=F(x,\Psi(0,z,w))+\lambda\cdot\Psi(0,z,w).
\]
The derivative with respect to $\lambda$ of $D_{(z,w)}\widetilde F(x,0,w,\lambda)$ is onto since the columns of $D_{(z,w)}\Psi$ are linearly independent.
Consequently, the zero set of $D_{(z,w)}\widetilde F$ at $z=0$ is a smooth manifold in $(x,w,\lambda)$.
Applying Sard's theorem to its projection onto the $\lambda$-space, we see that for almost every $\lambda$ the derivative in $(x,w)$ is onto at every zero.
Eliminating the invertible $ww$ block gives $D_x\beta\ne0$.
Finitely many charts suffice.
We have thus obtained data in $\mathcal O_1$.

Next suppose that at least two constraints are weakly active at some point of $K$.
By a small translation in $x$, if necessary, we may take this point $x_*$ in $\operatorname{int}K$.
The translation is small in the uniform $C^4$ norm by boundedness of the fifth derivatives.
Retain two weak slacks $z_1,z_2$ and add small positive multiples of the others to $\ell$.
This makes their multipliers positive without changing $u_*$.
We localize the perturbations by cutoffs equal to one near the point, also in the control chart when needed.

We now arrange the three conditions in~\eqref{eq:weak-test} successively. Adding
\[
 z^\top N(x-x_*)+\varepsilon z_1z_2
\]
to $\ell$ adds $N$ to $B_*$ and $\varepsilon$ to $(S_*)_{12}$. Small choices give the first two conditions in~\eqref{eq:weak-test}.

It remains to make $v^{[j]}(x_*)$ nonzero.
For $j=1$ add a cutoff quadratic to $H$ to have $\Delta H_{\rm new}(x_*)\ne0$.
For $j=2$ keep $H=0$ and add a small multiple of $\chi_0(t,x)|x-x_*|^2$ to $\ell$, where $\chi_0$ is a cutoff as above.
This adds a scalar matrix to the second component $P_*$ of $\jett_F(x_*)$, so we may take $\tr P_*\ne0$.
In both cases set
\[
 a_{\rm new}=a+\chi_0(t,x)\bigl[\lambda_0\cdot(u-u_*)\bigr]I_n,\qquad
 \sigma_{\rm new}=a_{\rm new}^{1/2}a^{-1/2}\sigma .
\]
Small choices of $\lambda_0\in\R^m$ preserve smoothness and ellipticity.
For $j=1$ add $\LL_T^u H-(\LL_T^u)_{\rm new}H_{\rm new}$ to $\ell$ with a time cutoff equal to one near $T$.
Then $F$ and $J_*$ are independent of $\lambda_0$.
For $j=2$ so is $\jett_F(x_*)$ since $a_{\rm new}(T,x_*,u_*)=a(T,x_*,u_*)$.

Varying $\lambda_0$ from zero changes $v^{[j]}(x_*)$ by $J_*^\top\lambda_0$ times $\Delta H_{\rm new}(x_*)$ or $\tr P_*$, respectively.
Since $J_*$ has rank two, this gives~\eqref{eq:weak-test}.

Finally, adding $(t-T)\lambda_2\cdot z$ to $\ell$ changes $b_*(x_*)$ by $\lambda_2\in\R^2$ without affecting the terminal minimization.
This gives~\eqref{eq:velocity-test} and proves density of $\mathcal O_1\cup\mathcal O_2$ independently of $\mathcal D$.
\end{proof}

If $U$ is a full-dimensional simple polytope, $a,b$ are affine in $u$ and $D^2_{uu}\ell\geq\kappa I$ for some $\kappa>0$, the same result holds in this class.
Use affine facet slacks without cutoffs in $u$.
These perturbations preserve the structure for some $\kappa>0$ and Remark~\ref{rem:selector-sufficient} gives Assumption~\ref{ass:selector}.

With strict margins in the data bounds of Section~\ref{sec:local-selector}, replace~\eqref{eq:terminal-tube} by~\eqref{eq:jet-region}.
The solution then exists on $[0,T]$ and the same open denseness holds relative to this class.
Indeed, decrease $\epsilon$ and restrict the time supports so that~\eqref{eq:jet-region} over the supports lies in the neighborhoods of Step~1.
Elsewhere take the change in $\jett H$ smaller than the margin in $\epsilon$.
Translations in $x$ preserve~\eqref{eq:jet-region}.

The preceding proof used a perturbation of the diffusion coefficient to make $v^{[j]}(x_*)$ nonzero.
If the dynamics are prescribed, we can achieve the same effect by varying the costs alone, provided the derivative in~\eqref{eq:reduced-jet} is onto.
\begin{proposition}[Fixed drift and diffusion]\label{prop:fixed-dynamics}
Fix $b,\sigma$.
In the two classes of Theorem~\ref{thm:terminal}, impose Assumption~\ref{ass:selector} and suppose that at each $x\in K$ with $k\geq1$ weakly active constraints,
\begin{equation}\label{eq:fixed-dynamics-rank}
 \operatorname{rank}\mathcal J(T,x)=k .
\end{equation}
Then $\mathcal O_1\cup\mathcal O_2$ is relatively open and dense in each of these classes with respect to $(\ell,H)$, and with respect to $\ell$ alone when $H=0$.
\end{proposition}

\begin{proof}
First,~\eqref{eq:fixed-dynamics-rank} is stable.
Along a sequence of terminal minimizers converging to one with $k$ weak slacks, pass to a subsequence on which each old weak slack remains weak, becomes strictly active or becomes free.
Eliminate the old free variables, then the new ones.
In the old slack coordinates the limiting derivative $E$ in the remaining weak directions has identity rows on those slacks, zero rows on strictly active ones, and the other rows determined by the positive definite block of $S$ on the new free variables.
By~\eqref{eq:reduced-jet} the limiting matrix is $E^\top\mathcal J(T,x)$, of full row rank.
Use compactness of $K$.

We next describe two perturbations of the running cost which preserve Assumption~\ref{ass:selector} for all jets.
First, adding $\langle\mathcal G,c(t,x)\rangle$ to $\ell$, with $c$ smooth and bounded with bounded derivatives, simply translates the jet by $c$.
Second, for constant $v,\mathcal G_*\in\R^n\times\Ssym^n$, let
\[
 \ell_\varepsilon=\ell+\tfrac{\varepsilon}{2}\langle\mathcal G-\mathcal G_*,v\rangle^2,\qquad \varepsilon>0.
\]
At fixed $(t,x,\zeta)$ put $u_r=\chi(t,x,\zeta+rv)$ and $s(r)=\langle\mathcal G(t,x,u_r)-\mathcal G_*,v\rangle$.
Comparing the two minima at different $r$ shows that $s$ is nonincreasing.

Thus $r-\varepsilon s(r)$ has difference quotients at least one and a unique zero, bounded by $\varepsilon\|s\|_\infty$ and Lipschitz continuous in $(t,x,\zeta)$ on bounded jets.
At this zero the difference of the perturbed objectives at $u$ and $u_r$ is
\[
 L(t,x,u;\zeta+rv)-L(t,x,u_r;\zeta+rv)
 +\tfrac{\varepsilon}{2}\langle\mathcal G(t,x,u)-\mathcal G(t,x,u_r),v\rangle^2.
\]
This is positive for $u\ne u_r$, as required.

We now use these perturbations to repeat the density argument.
For constant translations the derivative of $\beta$ in $c$ at zero is $\mathcal J$.
With at most one weak slack, apply the projection argument in Step~3 above to $\beta=0$.
Otherwise~\eqref{eq:fixed-dynamics-rank} and the implicit function theorem allow a small constant translation giving two zero components and small positive values for the others at a nearby $x_*\in\operatorname{int}K$.
Step~1 gives the minimizer with all these slacks zero.

With two weak slacks left, a translation vanishing at $x_*$ adds $\mathcal J_*D_xc(x_*)$ to $B_*$, giving rank two.
In the second perturbation take $\mathcal G_*=\mathcal G(T,x_*,u_*)$.
The minimizer and its first order conditions at $x_*$ are unchanged, and
\[
 \left.\frac{d S_\varepsilon}{d\varepsilon}\right|_{\varepsilon=0}
       =(\mathcal J_*v)(\mathcal J_*v)^\top .
\]
Indeed, the derivative of the reduced function at $\varepsilon=0$ is half the added square along the original minimizing surface by the first order conditions in $w$.
Differentiate twice in $z$ and use~\eqref{eq:reduced-jet}.
Taking $\mathcal J_*v=(1,1)^\top$ gives $(S_*)_{12}\ne0$.

For $j=1$ replace $H$ by $H+\psi$ and $\ell$ by $\ell-\langle\mathcal G,\jett\psi\rangle$, keeping $F$ fixed.
For $j=2$ add $\psi(x)$ to $\ell$ alone.
Either change adds $\mathcal J_*\jett\psi(x_*)$ to $v^{[j]}(x_*)$.
An arbitrary small jet can be prescribed by a cutoff polynomial.
Finally adding $(t-T)\langle\mathcal G,c\rangle$ to $\ell$ adds $\mathcal J_*c$ to $b_*(x_*)$.
This gives the remaining conditions in~\eqref{eq:weak-test} and~\eqref{eq:velocity-test}.
All perturbations can be made arbitrarily small, with~\eqref{eq:fixed-dynamics-rank} preserved.
\end{proof}

\subsection{Stationary discounts}\label{sec:stationary}
For the rest of this section, let $\mathcal D(\tau,s)=d(s-\tau)>0$ and write $b_d=b_{\mathcal D}$.
We first ask what can be learned from the diagonal term $q$ in the Bellman equation.
With $F_d=d'-d'(0)d$, it follows from~\eqref{eq:Z} and~\eqref{eq:k-equation} that
\[
 q(t,\cdot)+d'(0)V(t,\cdot)=-W_{F_d}(t,\cdot).
\]
Assume~\eqref{eq:weak-min} and~\eqref{eq:weak-test}.
Since $F_d(0)=0$, the proof of Proposition~\ref{prop:local-loss} applies to $W_{F_d}$ with $\mu=h$ in Step~1.
The Hessian of $d'(0)V$ is Lipschitz continuous in space.
Thus we may replace $D_\rho$ by $F_d$ in~\eqref{eq:tensor-terminal} to compute the logarithmic coefficient for $D^2q$.
Since $F_d'(0)=(\log d)''(0)$, we obtain
\begin{equation}\label{eq:source-rate}
 \limsup_{r\downarrow0}\sup_{\substack{x\in K_0\\|z|=r}}
 \frac{|\Delta_z D^2q(t,x)|}{r\log(1/r)}
 =\frac{C_j}{j!}|(\log d)''(0)|\,h^j+O(h^{j+1/2}).
\end{equation}
Thus the leading coefficient for $D^2q$ near $T$ depends only on $(\log d)''(0)$.
The test at time zero in~\eqref{eq:one-slice} involves the whole discount function.

\begin{remark}[Dependence on the two times]\label{rem:convex-discount}
Under the same assumptions, if $\log d$ is convex or concave, $d(\rho+s)/(d(\rho)d(s))$ is monotone in $s$ and equals one at zero.
Thus $D_\rho$ has one sign and $|D_\rho|$ is comparable to a nondecreasing function.
Hence $N_j(D_\rho,h)\leq C|I_j(D_\rho,h)|$.
For $j=2$ use
\[
 \sqrt{h-v}\int_v^h \frac{b(l)}{\sqrt{l-v}}\,dl\leq 2\int_v^h b(l)\,dl
\]
for nonnegative nondecreasing $b$, by the integral inequality for oppositely ordered functions.
Thus~\eqref{eq:loss-defect} gives $\mathfrak L_{K_0}(\tau,t)\asymp|I_j(D_\rho,h)|$ for $t$ near $T$.
Strict convexity or concavity gives positivity for every $\tau<t$ in this range.
If $|(\log d)''|\geq\kappa>0$, integration over $[0,\rho]\times[0,s]$ yields $|D_\rho(s)|\asymp\rho s$, hence
\[
 c(t-\tau)(T-t)^j\leq\mathfrak L_{K_0}(\tau,t)\leq C(t-\tau)(T-t)^j.
\]
Under~\eqref{eq:velocity-test} the same holds for $\mathfrak M_{K_0}$ by~\eqref{eq:motion-defect}.
\end{remark}

\begin{remark}[A box with two controls]\label{rem:coupled-box}
We illustrate the role of the mixed derivative in a problem for which the constants can be computed explicitly.
Let $n=m=2$, $U=[0,1]^2$ and let $\chi_0$ be a smooth cutoff equal to one near zero.
For $\alpha>0$ and $|\theta|<1$, take
\[
 \begin{aligned}
 a&=(1+\alpha u_1)I_2,\qquad \sigma=(2a)^{1/2},\qquad b=0,\qquad H(x)=\chi_0(x)|x|^2/4,\\
 \ell(s,x,u)&=\tfrac12|u|^2+\theta u_1u_2-(\alpha e_1+\chi_0(x)x)\cdot u+(s-T)u_2 .
 \end{aligned}
\]
Near zero $F(x,u)=1+|u|^2/2+\theta u_1u_2-x\cdot u$.
At $x_*=u_*=0$ we have $B_*=-I_2$, $(S_*)_{12}=\theta$ and $v_H(T,0)=\alpha e_1$.
For a second problem take $H=0$ and delete $\alpha e_1$ from $\ell$ as well.
Then $B_*,S_*$ and $\Phi_0$ are unchanged.
In both problems $\partial_t\beta^0(T,0)=e_2$ and the range of $\mathcal J_*$ is spanned by $e_1$.

Write $\omega=\arctan\theta$ and
\[
 \chi_\theta=\frac1{2\pi}\left(\pi+2\omega+\frac{\pi-4\omega}{1-\theta^2}\right).
\]
Since $\Phi_0(Y)=\min_{z\geq0}\{\tfrac12 z^\top S_*z-Y\cdot z\}$, its Laplacian is $-1$ where one optimal slack is positive and $-2/(1-\theta^2)$ where both are positive.
The corresponding angles total $\pi+2\omega$ and $\pi/2-2\omega$.
Elsewhere the Laplacian vanishes almost everywhere.
Since $D\Phi_0$ is Lipschitz, $\Delta P_1^{I_2}\Phi_0(0)=-\chi_\theta$ and $v^{[2]}(0)=-\alpha\chi_\theta e_1$.

For $L=\mathcal T(I_2,S_*,-I_2;e_1)$, integrate out the radius in the third derivative kernel.
On the unit circle the first component of $\mathcal P_{S_*}(-Y)$ is supported on the two arcs below.
Thus
\[
 \begin{aligned}
 \binom{L_{111}}{L_{112}}
 &=\frac1{2\pi}\bigg(\int_{-\pi/2}^{\omega}\cos l\binom{\cos(3l)}{\sin(3l)}\,dl\\
 &\qquad+\int_{\omega}^{\pi/2-\omega}\frac{\cos l-\theta\sin l}{1-\theta^2}
                       \binom{\cos(3l)}{\sin(3l)}\,dl\bigg)\\
 &=\frac{\theta}{4\pi(1+\theta^2)}\binom{1}{0}.
 \end{aligned}
\]
Since $L$ is trace free, $|L[e]|=\sqrt2\,|L_{111}|\,|e|$. In~\eqref{eq:terminal-rate} and its temporal counterpart,
\begin{equation}\label{eq:box-constants}
 \begin{aligned}
 C_1&=\frac{\alpha|\theta|}{\sqrt2\,\pi(1+\theta^2)},&
 C_2&=\chi_\theta C_1,\\
 C_{1,\mathrm{time}}(d)&=C_1\sqrt{1+\alpha^2(\chi_\theta-d'(0))^2},&
 C_{2,\mathrm{time}}(d)&=C_2\sqrt{1+\alpha^2\chi_\theta^2}.
 \end{aligned}
\end{equation}
For $d(s)=(1+\kappa s)^{-1}$, $F_d(\rho)=\kappa^2\rho/(1+\kappa\rho)^2$.
Hence $\theta\ne0$ gives both orders in~\eqref{eq:discount-joint}, in space and time, on the same box.
For $\theta=0$ the two projections separate and Corollary~\ref{cor:box} gives spatial Lipschitz continuity for every $d$.
\end{remark}

\subsection{Recovery of the discount function}\label{sec:recovery}
Formula~\eqref{eq:terminal-rate} determines $|F_d|$ from the spatial modulus of continuity.
Two pieces of information are still needed to recover $d$ itself.
First, we need the sign of $F_d$.
Second, even if $F_d=0$, the exponential rate $d'(0)$ is undetermined.
We shall obtain the first from signed increments of the Hessian and the second from the location of the two weakly active constraints.

Assume~\eqref{eq:weak-min} and~\eqref{eq:weak-test}. Fix $(\sigma,b,\ell,H)$ and put
\[
 t=T-h,\qquad p_h^d=p(t,0),\qquad \mathcal A_*=\mathcal A_j(x_*).
\]
On the plane $x_*+(\ker B_*)^\perp$, $p_h^d$ is locally the unique point with $\widehat z=0$ in the closure of $\{\widehat z_1,\widehat z_2>0\}$.
Indeed, both multipliers vanish on the closure by continuity, and the unrestricted critical point has derivative $-S^{-1}B$ at $p_h^d$, invertible on the plane.
Thus the feedback determines $p_h^d$.
For nonexponential $d$ and small $h$,~\eqref{eq:local-loss} and~\eqref{eq:tensor-terminal} identify it from $D^2\Theta$ alone as the unique point of the plane in $K_0$ where the spatial Lipschitz bound fails for some $\tau<t$.

\emph{Step 1. The signed coefficient.}
To retain the sign we choose a single component of the tensor after a suitable normalization.
By Lemma~\ref{lem:two-rays}, there exist a unit vector $e$ and a symmetric matrix $N$ such that $2N:\mathcal A_*[e]=1$, where $N:P=\tr(NP)$.
For $r=h^{j+1/2}$, put
\[
 \mathcal Q_{r,e}Y=\tfrac12\bigl(Q_{r,e}Y-Q_{r,-e}Y\bigr).
\]
Then uniformly in $0\leq\rho\leq T-h$,
\begin{equation}\label{eq:recover-coefficient}
 \frac{j!\,N:\mathcal Q_{r,e}D^2\Theta(t-\rho,t,p_h^d)}{h^j\log 2}
 =F_d(\rho)+O(\sqrt h).
\end{equation}
Indeed, by the spatial Zygmund bound for $D^3V$,
\[
 \left|\frac{D^2V(t,x+re)-D^2V(t,x-re)}{2r}-D^3V(t,x)[e]\right|
 \leq\frac1{2r}\int_0^r|\Delta_{le}^2D^3V(t,x)|\,dl\leq Cr.
\]
Thus $\mathcal Q_{r,e}D^2V=O(r)$, giving $O(\sqrt h)$ after division by $h^j$.
For $W$ use~\eqref{eq:two-scales} with $\gamma=3/4$ in opposite directions and~\eqref{eq:tensor-terminal} at $p_0=x_*$.
The normalized error in~\eqref{eq:two-scales} is $O(h^{1-j/4})$, proving~\eqref{eq:recover-coefficient} for $j=1,2$.

\emph{Step 2. Motion of the point $p_h^d$.}
Let $p_h^1$ be the corresponding point for the classical HJB equation~\eqref{eq:classical-hjb} with $\nu\equiv0$. We claim that
\begin{equation}\label{eq:velocity}
 \frac{j!\,(p_h^d-p_h^1)}{h^j}=\zeta_d+O(\sqrt h),\qquad
 B_*\zeta_d=-d'(0)v^{[j]}(x_*),\qquad \zeta_d\perp\ker B_* .
\end{equation}
For $j=1$ the initial slope can be read directly from $p_h^d$.
Differentiating $\beta(t,p(t,0))=0$ and using~\eqref{eq:motion-terminal} gives
\[
 B_*\frac{p_h^d-x_*}h=b_*(x_*)-d'(0)v_H(T,x_*)+O(\sqrt h).
\]
For $H=0$ this term is independent of $d$, so we compare with $p_h^1$ to second order.

Write $V_d=V$, let $V_1$ be the undiscounted value and denote the feedbacks by $u_d,u_1$, respectively.
The difference $V_d-V_1$ comes from two changes.
We can first change the discount while keeping $u_d$ fixed, and then change the feedback in the undiscounted problem.
The first contribution is $W_k$ with $k(l)=d(l)-1$.
We show that the second contribution is of higher order.

Let $Z$ be the undiscounted evaluation of $u_d$ minus $V_1$.
Since the Bellman operator~\eqref{eq:bellman-op} is common to both problems,
\[
 \begin{cases}
 Z_s+\LL_s^{u_d}Z=-E,\qquad Z(T,\cdot)=0,\\
 E(s,x)=\ell(s,x,u_d)+\LL_s^{u_d}V_1-\BB(s,x,\jett V_1).
 \end{cases}
\]
Put $M(t)=\sup_{t\leq s\leq T}\|\jett(V_d-V_1)(s)\|_\infty$. We have
\begin{equation}\label{eq:regret}
 [E(s,\cdot)]_{x;1}\leq C M(t),\qquad
 \|\jett Z(t)\|_\infty\leq C\sqrt h\,M(t).
\end{equation}
Differentiate $E$ in $x$ almost everywhere.
By Lemma~\ref{lem:envelope} the terms with controls fixed involve differences of Hamiltonian derivatives at $u_d,u_1$ times bounded derivatives of $(x,\jett V_1)$.
They are $O(M(t))$ by integration along the minimizing curve over the jet segment, of length at most $CM(t)$.
Moreover,
\[
 D_u\bigl(\ell(s,x,u)+\LL_s^u V_d\bigr)\big|_{u=u_d}\cdot D_i u_d=0.
\]
Indeed, differentiate along the feasible curve $u_d(s,x+le_i)$ with $(s,x,\jett V_d(s,x))$ fixed.
The remaining term $D_u(\LL_s^u(V_1-V_d))|_{u=u_d}\cdot D_i u_d$ is $O(M(t))$.
This gives the first inequality and freezing as in~\eqref{eq:terminal-w-jet} gives the second.

Now $V_d(t)-V_1(t)=W_k(t)+Z(t)$ with $k(l)=d(l)-1$ in~\eqref{eq:k-equation}.
Applying~\eqref{eq:k-terminal},~\eqref{eq:running-jets} and~\eqref{eq:regret} at each starting time in $[t,T]$ gives $M(t)\leq Ch^j+C\sqrt h\,M(t)$, hence $M(t)\leq Ch^j$.
Since $k(l)=d'(0)l+O(l^2)$,~\eqref{eq:k-terminal} and~\eqref{eq:k-running} give
\begin{equation}\label{eq:relative-jet}
 \mathcal J_*\jett(V_d-V_1)(t,p_h^d)
 =\frac{h^j}{j!}d'(0)v^{[j]}(x_*)+O(h^{j+1/2}).
\end{equation}

By~\eqref{eq:reduced-jet} and smoothness in the jet, the difference of the two reduced gradients at $(t,p_h^d)$ equals the left hand side of~\eqref{eq:relative-jet} up to $O(h^{j+1})$.
On the segment from $p_h^1$ to $p_h^d$, the spatial derivative of the undiscounted reduced gradient is $B_*+O(\sqrt h)$ by~\eqref{eq:weak-distance} and the terminal regularity of $B$.
Since each reduced gradient vanishes at its corresponding point, subtraction gives
\[
 (B_*+O(\sqrt h))(p_h^d-p_h^1)
   =-\frac{h^j}{j!}d'(0)v^{[j]}(x_*)+O(h^{j+1/2}).
\]
The restriction of $B_*$ to $(\ker B_*)^\perp$ is invertible. This proves~\eqref{eq:velocity}.

\emph{Step 3. Identification and stability.}
By~\eqref{eq:weak-test} and~\eqref{eq:velocity}, $\zeta_d$ determines $a_d=d'(0)$.
From~\eqref{eq:recover-coefficient} and $d(0)=1$ we obtain
\begin{equation}\label{eq:recover-discount}
 d(s)=e^{a_ds}\left(1+\int_0^s e^{-a_dl}F_d(l)\,dl\right),\qquad 0\leq s\leq T .
\end{equation}
For two discounts with common bounds as in Theorem~\ref{thm:terminal}, we have
\begin{equation}\label{eq:inverse-stability}
 c\|d_1-d_2\|_{C^1[0,T]}
 \leq |\zeta_{d_1}-\zeta_{d_2}|+\|F_{d_1}-F_{d_2}\|_\infty
 \leq C\|d_1-d_2\|_{C^1[0,T]} .
\end{equation}
Indeed $|\zeta_{d_1}-\zeta_{d_2}|\asymp|a_{d_1}-a_{d_2}|$ by~\eqref{eq:velocity}.
Use~\eqref{eq:recover-discount} and $d'=a_dd+F_d$ for the first bound and the definition of $F_d$ for the second.
Even when $F_d=0$, the displacement determined by the feedback gives the exponential rate.

\medskip
\noindent\textit{Recovery from approximate observations.}
Suppose at $t=T-h$ the two slacks on the transverse plane and $D^2\Theta(t-\rho,t,\cdot)$, $0\leq\rho\leq t$, are observed near $x_*$ with uniform errors $\varepsilon_z,\varepsilon_Y$.
Assume the latter observations continuous in $\rho$.
For small $\varepsilon_z>0$ take $\widetilde p_h$ on the plane where both observed slacks belong to $[2\varepsilon_z,4\varepsilon_z]$.
Such a point exists since the unrestricted critical point attains $(3\varepsilon_z,3\varepsilon_z)$ by the implicit function theorem.
At any such point both true slacks are positive and at most $5\varepsilon_z$, so both multipliers vanish and $|\beta(t,\widetilde p_h)|\leq C\varepsilon_z$.
Thus $|\widetilde p_h-p_h^d|\leq C\varepsilon_z$ by~\eqref{eq:weak-distance}.
For exact slacks take $\widetilde p_h=p_h^d$.

Use the observed matrices at $\widetilde p_h\pm re,\widetilde p_h\pm2re$ in~\eqref{eq:recover-coefficient} to define $\widetilde F$ on $[0,t]$, extending it constantly on $[t,T]$.
With $v_*=v^{[j]}(x_*)$, set
\[
 \widetilde a=-\frac{j!\,v_*\cdot B_*(\widetilde p_h-p_h^1)}{h^j|v_*|^2}
\]
and define $\widetilde d$ by~\eqref{eq:recover-discount} with $\widetilde a,\widetilde F$.
For $\varepsilon=\varepsilon_Y+m(\varepsilon_z)$, with $m(0)=0$, we have
\begin{equation}\label{eq:observed}
 \|\widetilde d-d\|_{C^1[0,T]}
 \leq C\left(\sqrt h+\frac{\varepsilon}{h^{2j+1/2}}\right),
 \qquad 0<h\ll1,\quad \varepsilon\leq h^{2j+1/2}.
\end{equation}
Indeed,~\eqref{eq:main-space} bounds the error in each matrix by $C\varepsilon$, giving $C\varepsilon/(rh^j)$ in the normalized quotient.
Constant extension costs $O(h)$ since $F_d$ is Lipschitz continuous.
By~\eqref{eq:velocity} the slope error is $O(\sqrt h+\varepsilon_z/h^j)$.
Thus $\widetilde a,\widetilde F$ remain bounded and variation of constants gives~\eqref{eq:observed}.
Taking $h=\varepsilon^{1/(2j+1)}$ gives error $O(\varepsilon^{1/(4j+2)})$.

\subsection{When the mixed derivative vanishes at the terminal time}\label{sec:exceptional}
Finally, we examine what can happen if the condition $(S_*)_{12}\ne0$ in~\eqref{eq:weak-test} is dropped.
Even for fixed analytic data, two nonexponential discounts may then give different regularity.
The reason is that the position of $\Sigma(t)$ depends on $d$, and the mixed derivative has to be evaluated on this moving set.

Suppose~\eqref{eq:weak-min} holds, $\operatorname{rank} B_*=2$ and $v^{[j]}(x_*)\ne0$.
Let $d\notin\mathcal E$ and choose an open interval $I$ with $\overline I\subset(0,T)$, $\inf_I|F_d|>0$.
Put $C(t)=\max_{p\in\Sigma(t)}|S_{12}(t,p)|$.
On a sufficiently small $K_0$, uniformly for small $h>0$ and $\rho\in I$,
\begin{equation}\label{eq:vanishing-mixed}
 \mathfrak L_{K_0}(t-\rho,t)\asymp h^j|F_d(\rho)|\,C(t).
\end{equation}
If $b_d(x_*)\ne0$, the same estimate holds for $\mathfrak M_{K_0}$.
In particular, $Y(\tau,t,\cdot)$ is Lipschitz continuous on $K_0$ for all $t$ near $T$ and all $\tau<t$ if and only if $C(t)=0$ throughout a terminal interval.

Indeed, at $p=p(t,y)$, $p_0=p(T,y)$,~\eqref{eq:k-terminal} and~\eqref{eq:k-running} give
\[
 \mathcal J(t,p)\jett W(t,p)
 =\frac{h^j}{j!}F_d(\rho)v^{[j]}(p_0)+O(\rho h^{j+1/2}).
\]
Its norm is comparable to $h^j|F_d(\rho)|$ on $I$.
Apply~\eqref{eq:two-rays} and~\eqref{eq:loss-max} at $S(t,p)$ to retain the factor $|S_{12}(t,p)|$ also in the error.
For time increments use~\eqref{eq:two-rays-direction},~\eqref{eq:motion-max} and~\eqref{eq:motion-terminal}.
If $C(t)=0$, the logarithmic terms in~\eqref{eq:local-loss} and~\eqref{eq:motion-local} vanish for all $\tau<t$.
The converse follows from~\eqref{eq:vanishing-mixed} and Proposition~\ref{prop:local-loss}.

To compute the order of $C(t)$, suppose that $S_{12}(T,\cdot)=0$ on $\Sigma(T)$. Write
\[
 R(t,x,\zeta)=f_{z_1z_2}(t,x,0;\zeta),\qquad R^0(t,x)=R(t,x,\jett H(x)).
\]
Let $\widetilde c_d(p_0)\in(\ker B_*)^\perp$ solve $B(T,p_0)\widetilde c_d(p_0)=-b_d(p_0)$ and put
\[
 \begin{aligned}
 \gamma_d(p_0)={}&(\partial_t+\widetilde c_d(p_0)\cdot D_x)R^0(T,p_0)\\
 &-D_\zeta R(T,p_0,\jett H(p_0))\bigl[d'(0)\jett H(p_0)+\jett_F(p_0)\bigr].
 \end{aligned}
\]
Then
\begin{equation}\label{eq:first-mixed}
 S_{12}(t,p(t,y))=-h\,\gamma_d(p_0)+O(h^{3/2}).
\end{equation}
Indeed, differentiating $\beta(t,p(t,y))=0$ and using~\eqref{eq:motion-terminal} gives $\partial_t p(t,y)=\widetilde c_d(p_0)+O(\sqrt h)$.
By the proof of~\eqref{eq:motion-terminal} and the time estimate for $D^3V$,
\[
 \begin{aligned}
 \partial_t\jett V(t,p)&=-d'(0)\jett H(p_0)-\jett_F(p_0)+O(\sqrt h),\\
 D_x\jett V(t,p)&=D_x\jett H(p_0)+O(\sqrt h).
 \end{aligned}
\]
Apply the chain rule along $p(t,y)$ and integrate to obtain~\eqref{eq:first-mixed}.
Thus $\gamma_d$ is affine in $d'(0)$.
Its nonvanishing is independent of the coordinates since a change of slacks multiplies $S_{12}$ by a smooth nonzero factor on the graph.
If $\gamma_d(x_*)\ne0$, the spatial coefficient has order $h^{j+1}$ on $I$, and so does the temporal coefficient if $b_d(x_*)\ne0$.

\emph{An example with time-independent coefficients.}
We construct a problem in which the dependence of $\Sigma(t)$ on $d$ can be computed explicitly.
Take $(x,y)\in\R^2\times\R$, $U=[0,1]^2$, $\phi(y)=(\sin y,\cos y)^\top$ and $0<\alpha<1/2$.
Let
\[
 \begin{aligned}
 \LL^u&=\Delta_x+A(y,u)\partial_{yy}+B(y,u)\partial_y,\\
 A(y,u)&=1+\cos^2y-\alpha(u_1\sin y+u_2\cos y),\\
 B(y,u)&=\sin y\cos y+\alpha(u_1\cos y-u_2\sin y).
 \end{aligned}
\]
Since $A\geq1-\sqrt2\,\alpha$, we may take $\sigma=\diag(\sqrt2,\sqrt2,\sqrt{2A})$. Direct calculation gives
\[
 \LL^u\phi_i=-\nu_i\phi_i+\alpha u_i,\qquad \nu_1=1,\quad \nu_2=2 .
\]
Let $\mu=2-j$, $0<\lambda<\alpha$ and $\theta\in C_b^\infty(\R^2)$ with $\|\theta\|_\infty<1$. Set
\[
 \begin{aligned}
 X_i(x)&=\mu+(\lambda/\alpha)\tanh x_i,\qquad i=1,2,\\
 \ell_0(x,u)&=\tfrac12|u|^2+\theta(x)u_1u_2-\alpha X(x)\cdot u,\\
 H(x,y)&=\mu(\phi_1(y)+\phi_2(y)),\qquad
 \ell(x,y,u)=\ell_0(x,u)+(1-\mu)(\phi_1(y)+\phi_2(y)).
 \end{aligned}
\]
Uniform convexity gives Assumption~\ref{ass:selector} by Remark~\ref{rem:selector-sufficient}.
Let $Q=(Q_1,Q_2)^\top$, $q_d(h)=Q(0,h)$, where
\[
 Q_i(\rho,h)=
 \begin{cases}
 e^{-\nu_i h}d(\rho+h),&j=1,\\
 \displaystyle\int_0^h e^{-\nu_i s}d(\rho+s)\,ds,&j=2 .
 \end{cases}
\]
Let $\widehat u(t,x)$ minimize $\ell_0(x,u)+\alpha q_d(h)\cdot u$ over $U$.
Then $\Theta(\tau,t,x,y)=Q(\rho,h)\cdot\phi(y)+w(\tau,t,x)$, where
\[
 \begin{cases}
 w_t+\Delta_xw+d(\rho)\ell_0(x,\widehat u)+\alpha Q(\rho,h)\cdot\widehat u=0,\\
 w(\tau,T,x)=0 .
 \end{cases}
\]
Indeed, $\widehat u$ is Lipschitz continuous, so this heat equation admits a bounded classical solution.
Since $\partial_t Q_i=\nu_i Q_i-(1-\mu)d(\rho)$ at fixed $\tau$ and $\LL^uw=\Delta_xw$, substitution gives~\eqref{eq:ehjb}.

Both lower bounds are weakly active when $X(x)=q_d(h)$.
For small $h$ this determines a unique $x=p(h)$ near zero and leaves $y$ arbitrary.
There
\[
 \beta=\alpha(q_d(h)-X(x)),\qquad
 S_{12}=\theta(p(h)),\qquad v_{W(t,\cdot)}=\alpha\bigl(Q(\rho,h)-d(\rho)q_d(h)\bigr).
\]
Here $D_x\beta$ is invertible and $q_d'(0)$ equals $(d'(0)-1,d'(0)-2)^\top$ for $j=1$ and $(1,1)^\top$ for $j=2$.
Hence $|\partial_t\beta|$ is bounded away from zero.
By~\eqref{eq:two-rays}--\eqref{eq:two-rays-direction},~\eqref{eq:loss-max} and~\eqref{eq:motion-max}, for $\mathfrak N=\mathfrak L,\mathfrak M$ and $0<\rho\leq t$,
\begin{equation}\label{eq:example-mixed}
 \mathfrak N_{K_0}(t-\rho,t)\asymp
   |\theta(p(h))|\,|Q(\rho,h)-d(\rho)q_d(h)| .
\end{equation}

\emph{Nonzero terminal cost.}
Let $j=1$.
We can express both $h$ and $d(h)$ in terms of the two coordinates $X_i(p(h))$.
This allows us to prescribe the mixed derivative along the moving set.
Given any smooth function $P$ near $(0,1)$, take
\[
 \theta(x)=\varepsilon P\left(\log\frac{X_1(x)}{X_2(x)},\frac{X_1(x)^2}{X_2(x)}\right).
\]
Take $\lambda/\alpha$ small to keep the arguments in a compact subset of the domain of $P$, then take $\varepsilon>0$ small.
The data are independent of $d$ and analytic if $P$ is.
Since $X_i(p(h))=e^{-\nu_i h}d(h)$,~\eqref{eq:example-mixed} gives
\begin{equation}\label{eq:example-arbitrary}
 \mathfrak N_{K_0}(t-\rho,t)\asymp |P(h,d(h))|\,|d(\rho+h)-d(\rho)d(h)|.
\end{equation}
For $d\notin\mathcal E$ the second factor is comparable to $h$ on some interval of $\rho$.
By Propositions~\ref{prop:local-loss} and~\ref{prop:motion}, the Lipschitz condition in~\eqref{eq:terminal-converse} on $K_0$ holds precisely when
\[
 d\in\mathcal E\qquad\text{or}\qquad P(h,d(h))=0\quad\text{for all sufficiently small }h>0 .
\]
In either case $Y$ is jointly Lipschitz continuous. For example, take $P(h,z)=z-(1+h)^{-1}$. In this fixed problem the two discounts
\[
 d_1(s)=(1+s)^{-1},\qquad d_2(s)=(1+2s)^{-1}
\]
give joint Lipschitz continuity and logarithmic loss, respectively.
For $d_2$ both coefficients have order $h^2$ at each fixed $0<\rho<T$.
Taking $P(h,z)=z-1+h$ gives orders $h^3$ and $h^2$, respectively.

For time-dependent $\theta$,~\eqref{eq:example-mixed} holds with $\theta(t,p(h))$.
For $d_1$ compare $\theta=0$ and $\theta(t)=\exp(-1/(T-t)^2)$, extended by zero at $T$.
All terminal derivatives agree.
The first gives joint Lipschitz continuity.
For the second, both coefficients are comparable to $\rho h\exp(-1/h^2)$ for every $0<\rho\leq t$.

\emph{Zero terminal cost.}
Let $j=2$ and prescribe a smooth positive discount $d_*$ with $d_*(0)=1$.
We choose $\theta$ to vanish on the curve traced out by $q_{d_*}$.
More precisely, set
\[
 f=q_{d_*,2}\circ q_{d_*,1}^{-1},\qquad
 \theta(x)=\varepsilon\bigl[X_2(x)-f(X_1(x))\bigr] .
\]
The inverse exists near zero.
Take $\lambda,\varepsilon$ small.
For $d\notin\mathcal E$, integrating $D_\rho$ gives $|Q-d(\rho)q_d|\asymp h^2$ on some interval of $\rho$.
Thus the Lipschitz condition is equivalent to $q_{d,2}=f(q_{d,1})$ near zero.
Differentiation gives
\[
 e^{-h}=f'(q_{d,1}(h))=\exp\bigl(-q_{d_*,1}^{-1}(q_{d,1}(h))\bigr).
\]
Thus $q_{d,1}=q_{d_*,1}$, or equivalently $d=d_*$ near zero. The converse follows by construction.

If $d(s)-d_*(s)=c s^k+O(s^{k+1})$, $k\geq1$, $c\ne0$, Taylor expansion of $f$ at $q_{d_*,1}(h)$ gives
\[
 \begin{aligned}
 q_{d,2}(h)-f(q_{d,1}(h))
 &=\int_0^h e^{-s}(e^{-s}-e^{-h})(d-d_*)(s)\,ds+O(h^{2k+2})\\
 &=\frac{c\,h^{k+2}}{(k+1)(k+2)}+O(h^{k+3}).
 \end{aligned}
\]
By~\eqref{eq:example-mixed}, for each $\rho$ with $F_d(\rho)\ne0$ and $0<\rho<T$, both coefficients have order $h^{k+4}$.

\section{Sharpness of the Estimates}\label{sec:example}

In this section we construct examples in which the logarithms in~\eqref{eq:main-space} and~\eqref{eq:discount-joint} actually occur.
The first example has an explicit equilibrium strategy.
Its cost can be written as the sum of a smooth function and a heat potential in two variables.
This allows us to identify the term responsible for the loss of Lipschitz continuity.
We then keep the data fixed while varying the discount function, as required in Theorem~\ref{thm:discount-iff}(ii).
Finally we discuss the case of one state variable.

\subsection{The data and the solution}
We want the diffusion coefficient to depend on the control and the minimizing strategy to be a projection with a corner.
We introduce an extra state variable $z$ for this purpose.
The controlled entries of the diffusion matrix will all involve $z$, so that they disappear when the operator acts on a function of the other two variables alone.

Let $n=3$, $x=(y,z)\in\R^2\times\R$, $e=(1,0)^\top$ and $\xi=y-te$. Fix $\vartheta=\pi/8$ and let
\[
 U=\{u=(u_1,u_2):0\leq u_1\leq a_*,\quad |u_2|\leq u_1\tan\vartheta\}.
\]
The constant $a_*>0$ will be small. Let $\rho$ be a smooth compactly supported cutoff on $\R^2$ equal to one near zero. Put
\[
 \psi(\xi)=C_0+\rho(\xi)(\xi_1+|\xi|^2/2),\qquad
 \Phi(t,x)=e^{t-T}\psi(\xi)\sin z .
\]
Choose $C_0$ large enough that $\psi\geq1$ and $|\Delta\psi|/\psi\leq1/4$.
Here $\Delta$ is the Laplacian on $\R^2$.
For smooth functions $\omega>0$, $l_0,l_1$ with $\omega(T)=1$ and $l_0(t,t)=l_1(t,t)=1$, take
\begin{equation}\label{eq:ex-cost}
 g(\tau,t,x,u)=\tfrac12 l_0(\tau,t)|u|^2+l_1(\tau,t)u_1,\qquad
 h(\tau,x)=\omega(\tau)\Phi(T,x).
\end{equation}
Set $c(t)=e^{T-t}/\omega(t)$, $b=(e,0)$ and
\begin{equation}\label{eq:ex-matrix}
 a(t,x,u)=
 \begin{pmatrix}
 I_2&-\frac12 c(t)\cos z\,u\\
 -\frac12 c(t)\cos z\,u^\top&
 1+\dfrac{\Delta\psi(\xi)}{\psi(\xi)}
       +c(t)\sin z\,u\cdot D\log\psi(\xi)
 \end{pmatrix},
 \qquad \sigma=(2a)^{1/2}.
\end{equation}
For small $a_*>0$ we have $\tfrac12 I_3\leq a\leq\tfrac32 I_3$ on a neighborhood of the domain.
The positive definite square root is smooth with bounded derivatives there, giving Assumption~\ref{ass:data}.

Let $\Pi_U$ denote the Euclidean projection onto $U$. Completing the square gives $D^2_{uu}H_d=I_2$ and
\begin{equation}\label{eq:ex-projection}
 \chi(t,x,p,P)=\Pi_U\left(c(t)
  \left[\cos z\binom{P_{13}}{P_{23}}
          -\sin z\,P_{33}D\log\psi(\xi)\right]-e\right).
\end{equation}
Thus Assumption~\ref{ass:selector} follows from nonexpansiveness.
In the moving coordinates $\partial_t+\LL^u$ reduces to $\partial_t+\Delta$ on functions of $(t,\xi)$, and
\begin{equation}\label{eq:ex-cancel}
 (\partial_t+\LL^u)\Phi(t,x)=-\frac{u\cdot D\psi(\xi)}{\omega(t)} .
\end{equation}
To verify~\eqref{eq:ex-cancel}, observe that the drift cancels the time derivative of the translation $y-te$.
The terms independent of $u$ in the last diagonal entry of $a$ cancel the contributions from $e^{t-T}$ and $\Delta\psi$.
The mixed derivatives and the $zz$ derivative then give, respectively,
\[
 -\frac{\cos^2 z}{\omega(t)}\,u\cdot D\psi(\xi)
 \qquad\hbox{and}\qquad
 -\frac{\sin^2 z}{\omega(t)}\,u\cdot D\psi(\xi).
\]

The last identity suggests subtracting $\omega(\tau)\Phi$ from $\Theta$.
To write the remaining running cost, introduce the following functions on $\R^2$.
\begin{align*}
 U_*(\xi)&=\Pi_U(D\psi(\xi)-e),\\
 F(\xi)&=(D\psi(\xi)-e)\cdot U_*(\xi)-\tfrac12|U_*(\xi)|^2,\\
 G(\xi)&=(U_*(\xi))_1,\qquad G_1(\xi)=D\psi(\xi)\cdot U_*(\xi).
\end{align*}
By the envelope formula, $F\in C_b^{1,1}$, and $G,G_1$ are bounded Lipschitz functions.
For the heat semigroup $P_s=e^{s\Delta}$ on $\R^2$ put
\[
 L(\tau,t,\xi)=-l_0(\tau,t) F(\xi)
 +(l_1(\tau,t)-l_0(\tau,t))G(\xi)
 +\left(l_0(\tau,t)-\frac{\omega(\tau)}{\omega(t)}\right)G_1(\xi).
\]
Then
\begin{equation}\label{eq:explicit-ex}
 \begin{aligned}
 \widehat u(t,x)&=U_*(y-te),\\
 \Theta(\tau,t,x)&=\omega(\tau)\Phi(t,x)
       +\int_0^{T-t}P_s L(\tau,t+s,\cdot)(y-te)\,ds .
 \end{aligned}
\end{equation}
Indeed, by~\eqref{eq:ex-cancel} subtracting $\omega(\tau)\Phi$ leaves the running term $\tfrac12 l_0|U_*|^2+l_1G-\omega(\tau)G_1/\omega(t)=L$.
The heat potential in~\eqref{eq:explicit-ex} solves the resulting equation with zero terminal data.
It is independent of $z$, so only $\omega(t)D^2\Phi$ contributes to~\eqref{eq:ex-projection}, giving $U_*(\xi)$.
Near $\xi=0$ the argument of the projection equals $\xi$.
Thus $U_*(re)=r_+e$ for small $|r|$, so the feedback is not differentiable at $y=te$.

\subsection{The singular part of the heat potential}

Only small values of $s$ in~\eqref{eq:explicit-ex} can affect the local regularity.
We first replace the time-dependent coefficients of $F,G,G_1$ by their values at $s=0$ in the integrand.
The error acquires a factor $s$, which allows two additional spatial differentiations.
Let $d_0=T-t>0$ and $K_{d_0}f=\int_0^{d_0}P_s f\,ds$. By cancellation and~\eqref{eq:gauss-moment},
\[
 \|D^kP_s f\|_\infty\leq C_k s^{(1-k)/2}[f]_{x;1},\qquad k\geq1.
\]
Applied to $G,G_1,DF$, this gives $K_{d_0}G,K_{d_0}G_1\in C^2$ and $K_{d_0}F\in C^3$. Freezing the time in $L$ gives
\begin{equation}\label{eq:ex-leading}
 \Theta(\tau,t,x)=\omega(\tau)\Phi(t,x)
          +K_{d_0}L(\tau,t,\cdot)(\xi)+E(\tau,t,\xi).
\end{equation}
Here $E=\int_0^{d_0}P_s[L(\tau,t+s,\cdot)-L(\tau,t,\cdot)]\,ds$.
Since the differences of the coefficients are $O(s)$, the preceding estimate gives, for $2\leq k\leq4$ and any $j\geq0$,
\begin{equation}\label{eq:ex-smooth}
 \|D^k\partial_\tau^j E(\tau,t,\cdot)\|_\infty
      \leq C_{T,j}d_0^{(5-k)/2}.
\end{equation}
Dominated convergence gives continuity and, away from $T$, differentiability in $t$ at fixed $\xi$ since the differentiated coefficient differences are still $O(s)$.
In particular
\begin{equation}\label{eq:ex-V}
 V(t,x)=\omega(t)\Phi(t,x)-K_{d_0}F(\xi)+E(t,t,\xi).
\end{equation}

Near the origin the truncation $u_1\leq a_*$ is inactive and $D\psi-e=\xi$. Projection onto the infinite cone then gives
\[
 F=\tfrac12|U_*|^2,\qquad G=\partial_1F,\qquad G_1=G+2F.
\]
Write $\xi=r(\cos\theta,\sin\theta)$. The angular profile of $F$ is even and, for $0\leq\theta\leq\pi$,
\begin{equation}\label{eq:ex-angular}
 r^{-2}F(\xi)=
 \begin{cases}
  1/2,&0\leq\theta\leq\vartheta,\\
  \tfrac12\cos^2(\theta-\vartheta),
       &\vartheta<\theta<\vartheta+\pi/2,\\
  0,&\vartheta+\pi/2\leq\theta\leq\pi .
 \end{cases}
\end{equation}
The fourth cosine coefficient of this profile is
\begin{equation}\label{eq:ex-constant}
 c_4=\frac1\pi\left(\int_0^\vartheta\cos(4\theta)\,d\theta+
       \int_0^{\pi/2}\cos^2 s\cos(4s+4\vartheta)\,ds\right)
       =-\frac{\sin(4\vartheta)}{12\pi}\ne0.
\end{equation}
Since $G=\partial_1F$, integration by parts in $\theta$ gives $c_3=3c_4$ for the third cosine coefficient of $G/r$.
The relevance of these two coefficients can be seen from $\Delta K_{d_0}f=P_{d_0}f-f$.
A term $r^{k-2}\cos(k\theta)$ in $f$ cannot be obtained by applying $\Delta$ to a multiple of $r^k\cos(k\theta)$, since the latter is harmonic.
It is this term that introduces a logarithm.

\begin{lemma}[Local expansion]\label{lem:angular}
Take $(f,k)=(F,4)$ or $(G,3)$. For every $d_0>0$ the heat potential has the expansion near the origin
\begin{equation}\label{eq:ex-resonance}
 K_{d_0} f(\xi)=
  \frac{c_k}{2k}\,r^k\cos(k\theta)\log(1/r)
      +r^k a_k(\theta)+S_{d_0}(\xi),
\end{equation}
where $a_k$ is periodic and belongs to $C^{k-1,1}$, and $S_{d_0}$ is smooth near zero.
The smooth part depends smoothly on $d_0>0$ there.
\end{lemma}
\begin{proof}
Locally $f(\xi)=r^{k-2}b_k(\theta)$ with even $b_k\in C^{k-3,1}$.
The function $-b_k+c_k\cos(k\theta)$ is orthogonal to $\cos(k\theta)$ and $\sin(k\theta)$ on the circle.
Therefore
\[
 a_k''+k^2a_k=-b_k+c_k\cos(k\theta)
\]
has a periodic solution in $C^{k-1,1}$ by variation of constants. Since
\[
 \Delta\bigl(r^k\cos(k\theta)\log(1/r)\bigr)
   =-2k r^{k-2}\cos(k\theta),
\]
the first two terms of~\eqref{eq:ex-resonance} have Laplacian $-f$, also at zero since $k\geq3$.
As $\Delta K_{d_0}f=P_{d_0}f-f$, interior regularity gives smoothness of the difference.
Its derivative in $d_0$ is $P_{d_0}f$.
\end{proof}

For later use put $\lambda_k=k!c_k/(2k)$. On the positive $\xi_1$-axis,~\eqref{eq:ex-resonance} gives
\begin{align}
 &\partial_1^{k-1}K_{d_0} f(re)-\partial_1^{k-1}K_{d_0} f(0)
    =\lambda_k r\log(1/r)+C_{d_0}r+O_{d_0}(r^2),\label{eq:ex-axis}\\
 &\Delta^2_{re}\partial_1^{k-1}K_{d_0} f(re)
    =-2\lambda_k(\log 2)\,r+O_{d_0}(r^2).\label{eq:ex-axis2}
\end{align}
On the negative axis the leading term changes sign since $r^k\cos(k\theta)=\operatorname{Re}(\xi_1+\mathrm i\xi_2)^k$.
All components of $D^{k-1}K_{d_0}f$ have such expansions on either ray.
The logarithmic coefficient comes from differentiating the polynomial alone, and $D^{k-1}(r^ka_k)$ is linear in $r$ along each ray.

\subsection{Optimality for general additive costs}\label{thm:sharp}
\begin{proof}[Proof of sharpness in Theorem~\ref{thm:optimal}]
\emph{Step 1. Interior increments.}
Fix $T>0$. In~\eqref{eq:ex-cost} take $\omega=1$, $l_0=1$, $l_1(\tau,t)=e^{t-\tau}$. Then
\begin{align*}
 \Theta(\tau,t,x)&=\Phi(t,x)-K_{d_0}F(\xi)
              +(e^{t-\tau}-1)K_{d_0}G(\xi)+E(\tau,t,\xi),\\
 Z_j(\tau,t,x)&=(-1)^j e^{t-\tau}K_{d_0}G(\xi)
                    +\partial_\tau^j E(\tau,t,\xi),\qquad j\geq1 .
\end{align*}
Let $x_*(t)=(te,0)$ and $e_1=(e,0)$.
For $\mathcal W=D^3V,D^2\Theta(\tau),D^2Z_j(\tau)$, $j\geq1$, put $\beta=-1,e^{t-\tau}-1,(-1)^j e^{t-\tau}$, respectively, and $b_{\mathcal W}(t)=|\beta(t)|$.
For each $t<T$ in the domain of $\mathcal W$, the limits
\begin{equation}\label{eq:sharp-interior}
 \lim_{r\downarrow0}\frac{|\Delta_{re_1}\mathcal W(t,x_*(t))|}{m(r)},\quad
 \lim_{r\downarrow0}\frac{|\Delta_{re_1}^2\mathcal W(t,x_*(t)+re_1)|}{r},\quad
 \lim_{\delta\downarrow0}\frac{|\delta_t \mathcal W(t,x_*(t))|}{m(\delta)}
\end{equation}
exist and are bounded below by $c\,b_{\mathcal W}(t)$ uniformly in $t,\tau$.
Indeed, apply~\eqref{eq:ex-axis}--\eqref{eq:ex-axis2} with $(f,k)=(F,4)$ for~\eqref{eq:ex-V} and $(G,3)$ for the Hessians.
The remaining terms are $C^1$ at the indicated derivative order by~\eqref{eq:ex-smooth} and the $C^3$ regularity of $K_{d_0}F$.
Their first differences are $O_t(r)$ and centered second differences $o_t(r)$.
At fixed $x_*(t)$ the time increment translates $\xi$ to $-\delta e$ with $O_t(\delta)$ error from the explicit time dependence.
The pure $\xi_1$ derivatives give lower bounds $|\lambda_k| b_{\mathcal W}(t)$ times $1,2\log 2,1$, respectively.
Since $e^{t-\tau}-1\asymp t-\tau$, the factor $t-\tau$ in~\eqref{eq:gap-space}--\eqref{eq:gap-time} is optimal.

\emph{Step 2. Uniform bounds up to $T$.}
We prove
\begin{align}
 |\Delta_{re_1}\mathcal W(t,x_*(t))|&\geq c\,b_{\mathcal W}(t)m_t(r)-Cr,\label{eq:sharp-scale-x}\\
 |\delta_t \mathcal W(t,x_*(t))|&\geq c\,b_{\mathcal W}(t)N(t,\delta)-C\delta,\label{eq:sharp-scale-t}
\end{align}
with $c,C>0$ independent of $t,\tau,r,\delta$.
Let $f_0$ be the homogeneous continuation of $f$ near zero, with $(f,k)$ as in Step~1.
By Gaussian decay $K_{d_0}(f-f_0)$ is smooth on a smaller ball with uniform bounds for $0\leq d_0\leq T$.
Scaling gives
\[
 D^{k-1}K_{d_0} f_0(\xi)=\sqrt{d_0}\,W(\xi/\sqrt{d_0}),
 \qquad W=D^{k-1}K_1 f_0 .
\]
Thus the horizontal components of $\mathcal W$ are locally of the form
\begin{equation}\label{eq:parabolic-profile}
 \beta(t)\sqrt{d_0}\, W(\xi/\sqrt{d_0})+B(t,\xi),
\end{equation}
where $B$ is uniformly Lipschitz continuous.
Indeed, differentiating $E$ at fixed $\xi$ adds an upper-limit term bounded by $Cd_0\,d_0^{(1-l)/2}$ for $l\leq3$ spatial derivatives.
Use~\eqref{eq:ex-smooth} for the other terms.
In the Hessian case $D^2K_{d_0}F$ has bounded derivative in $d_0$ since $DF$ is Lipschitz continuous.

By~\eqref{eq:ex-resonance} at unit time,
\[
 W(\pm r e)=W(0)\pm L r\log(1/r)+O(r)
\]
for a nonzero tensor $L$ of zero trace since the polynomial in~\eqref{eq:ex-resonance} is harmonic.
Write $G_0$ for the homogeneous continuation of $G$ near zero.
It is nonnegative, nonzero and agrees with $\partial_1 F_0$ for the homogeneous continuation $F_0$ of $F$.
By $\Delta K_1=P_1-I$ and Gaussian scaling the trace of $W(0)$ for $k=3$, or its first component for $k=4$, equals
\begin{equation}\label{eq:ex-time-lower}
 c_*:=P_1G_0(0)=\lim_{d_0\downarrow0}\frac{P_{d_0}G(d_0e)-G(d_0e)}{\sqrt{d_0}}>0 .
\end{equation}
Thus $W(0)$ and $L$ are linearly independent.
For small $r/\sqrt{d_0}$,~\eqref{eq:parabolic-profile} gives a spatial increment $\beta(t)Lr\log(\sqrt{d_0}/r)+O(r)$ in direction $e$.
Otherwise $m_t(r)\leq Cr$, proving~\eqref{eq:sharp-scale-x}.

For $\delta\leq d_0/2$, put $d_1=d_0-\delta$. The time increment at $x_*(t)$ is
\[
 \beta(t)\left[(\sqrt{d_1}-\sqrt{d_0})W(0)
            -L\delta\log(\sqrt{d_1}/\delta)\right]+O(\delta).
\]
Since $\delta/\sqrt{d_1}\leq\sqrt\delta$ and $\log(\sqrt{d_1}/\delta)\geq\tfrac12\log(1/\delta)$, linear independence gives~\eqref{eq:sharp-scale-t}.
For $d_0/2<\delta\leq d_0$ use the trace.
At $-\delta e$ the relevant component equals
\[
 P_{d_1}G_0(-\delta e)-G_0(-\delta e)=c_*\sqrt{d_1}+O(\delta)
\]
by the Lipschitz bound on $G_0$, also for $d_1=d_0-\delta=0$.
Now $\sqrt{d_0}-\sqrt{d_1}\geq\delta/(2\sqrt{d_0})$ and $m(\delta)\leq C\delta/\sqrt{d_0}$, proving~\eqref{eq:sharp-scale-t}.
Increasing $C$ covers increments bounded away from zero.

Take $t=T-\delta$ in~\eqref{eq:sharp-scale-t}.
Moving the base point from $x_*(t)$ to $x_*(T)$ costs $O(m(\delta))=o(\sqrt\delta)$ by~\eqref{eq:end-space}.
Thus for each fixed $\tau<T$ when applicable,
\begin{equation}\label{eq:sharp-terminal}
 \liminf_{\delta\downarrow0}
 \frac{|\mathcal W(T,x_*(T))-\mathcal W(T-\delta,x_*(T))|}{\sqrt{\delta}}\geq c\,b_{\mathcal W}(T).
\end{equation}
\end{proof}

\subsection{Optimality under discounting}\label{sec:sharp-discount}
\begin{proof}[Proof of sharpness in Theorem~\ref{thm:discount-upper}]
Let $d(s)=(1+\kappa s)^{-1}$, $\kappa>0$, and take $l_0(\tau,t)=l_1(\tau,t)=d(t-\tau)$, $\omega(\tau)=d(T-\tau)$ in~\eqref{eq:ex-cost}.
Then~\eqref{eq:discount-cost} holds with $\ell(u)=|u|^2/2+u_1$ and terminal function $\Phi(T,x)$.
For $a_0=t-\tau$, $d_0=T-t$, the coefficient of $G_1$ in~\eqref{eq:ex-leading} is
\begin{equation}\label{eq:discount-gap}
 d(a_0)-\frac{d(a_0+d_0)}{d(d_0)}
       =-\frac{\kappa^2 a_0 d_0}
         {(1+\kappa a_0)(1+\kappa(a_0+d_0))}.
\end{equation}
Since $G_1-G=2F$ near zero, $K_{d_0}(G_1-G)$ is locally $C^3$ by Gaussian decay.
Thus the logarithmic term for $D^2\Theta(\tau)$ comes from $K_{d_0}G$ with coefficient~\eqref{eq:discount-gap}.
By~\eqref{eq:ex-axis}--\eqref{eq:ex-axis2} and the same translation in time, all three limits in~\eqref{eq:sharp-interior} are bounded below by $c(t-\tau)(T-t)$.
By~\eqref{eq:ex-V} and~\eqref{eq:ex-time-lower} the terminal lower bound for $D^3V$ still holds.
For $H=0$ both space and time bounds are attained in Remark~\ref{rem:coupled-box}.

For higher parameter derivatives take $d(s)=1-p+p e^{-\kappa s}$, $0<p<1$. The coefficient replacing~\eqref{eq:discount-gap} is
\[
 -\frac{p(1-p)(1-e^{-\kappa a_0})(1-e^{-\kappa d_0})}{d(d_0)}.
\]
For every $j\geq1$ its $j$th parameter derivative equals
$p(1-p)\kappa^j e^{-\kappa a_0}(1-e^{-\kappa d_0})/d(d_0)$,
which is comparable to $T-t$ with constants depending on $j$.
By~\eqref{eq:ex-smooth} the same argument gives the three lower bounds in~\eqref{eq:sharp-interior} with $c_j(T-t)$ for $D^2Z_j(\tau)$.
\end{proof}

\begin{remark}[Behavior on the diagonal]\label{rem:diagonal-sharp}
In both examples $|\Delta_{re_1}^2D^2V|$ attains order $r\,m(r)$ at $x_*(t)$ for fixed $t<T$.
Differentiating the $k=4$ term of~\eqref{eq:ex-resonance} twice along the first axis gives absolute leading coefficient $3|c_4|$ for $r^2\log(1/r)$.
All other terms contribute $O_t(r^2)$ by homogeneity and~\eqref{eq:ex-smooth}.
For exponential discounting the coefficient of $G_1$ in~\eqref{eq:ex-leading} vanishes, in agreement with Remark~\ref{rem:exponential}.
\end{remark}

\subsection{Two-dimensional examples and fixed data for all discounts}\label{sec:two-dim}

We first show that two state variables suffice for both spatial estimates in~\eqref{eq:main-space} to be sharp at the same point.
Here we may choose the data after fixing the pair of times.
We subsequently give a construction which works simultaneously for all pairs and all discount functions.
\begin{proposition}\label{prop:two}
For $n=2$ and any $0\leq\tau_0<t_0<T$, there are data satisfying Assumptions~\ref{ass:data} and~\ref{ass:selector} for which $D^3V(t_0,\cdot)$ and $D^2\Theta(\tau_0,t_0,\cdot)$ both have spatial increments of exact order $r\log(1/r)$ at the same point.
\end{proposition}
\begin{proof}
Use the triangle $U$ from the beginning of this section and a smooth compactly supported $\zeta:\R^2\to\R^2$ equal to $x$ on $|x|\leq1$.
For small $\epsilon>0$ take
\[
 a=(1+\epsilon u_1)I_2,\qquad \sigma=(2a)^{1/2},\qquad b=0,\qquad h=0,
 \qquad
 g=\tfrac12|u|^2-\zeta(x)\cdot u+(e^{t-\tau}-1)u_1 .
\]
Then $\chi=\Pi_U(\zeta(x)-\epsilon\,\tr(P)e)$.
Write $V_\epsilon,\Theta_\epsilon$ for the solution.
By~\eqref{eq:target-bound} with uniform structural bounds, $x\mapsto\epsilon\,\Delta V_\epsilon(t_0,x)e$ is a contraction of the closed unit ball into itself.
At its fixed point $x_\epsilon$ the two faces through the origin are weakly active, $\widehat u=0$ and $A_0=I_2$.
Write $u=Mz$ locally with $z\in\R_+^2$ and columns of $M$ given by $(\cos\vartheta,\pm\sin\vartheta)^\top$.
Then $S=M^\top M$, $S_{12}=\cos(2\vartheta)\ne0$ and
\[
 B=M^\top(\epsilon e\otimes D\Delta V_\epsilon(t_0,x_\epsilon)-I_2)
    =-M^\top+O(\epsilon).
\]
Thus~\eqref{eq:weak-tangent} holds by the same complementarity calculation at $(t_0,x_\epsilon)$.
For $w=D_1V_\epsilon,\Theta_\epsilon(\tau_0)$ the vectors~\eqref{eq:ell-w} are $e+O(\epsilon)$ and $-(e^{t_0-\tau_0}-1)e+O(\epsilon)$, respectively.
Their images under $M^\top$ are nonzero.
Lemma~\ref{lem:two-rays} and Corollary~\ref{cor:tangent} give both assertions.
Independent Brownian coordinates extend the example to $n>2$.
\end{proof}

We next fix the coefficients once and for all.
The idea is to arrange for two constraints to be weakly active at a sequence of points.
Each such point gives a linear functional of the weight $k$ in~\eqref{eq:k-equation}.
The limiting values of these functionals determine the Laplace transform of $k$ on an interval.

\begin{proof}[Proof of Theorem~\ref{thm:discount-iff}(ii)]
Fix $0\leq t<T$, $h=T-t$ and $d_t(l)=\mathcal D(t,t+l)$.
We construct data independent of $t,\mathcal D$ for which every smooth $k$ on $[0,h]$ satisfies
\begin{equation}\label{eq:kernel-k}
 D^2W_k(t,\cdot)\text{ is Lipschitz continuous}
 \quad\Longleftrightarrow\quad k(l)=k(0)d_t(l),\quad 0\leq l\leq h .
\end{equation}
Here $W_k$ is given by~\eqref{eq:k-equation} with the equilibrium feedback fixed.
Replacing $k$ by $k-k(0)d_t$ subtracts $k(0)V(t,\cdot)$ from $W_k(t,\cdot)$.
Since $D^2V$ is Lipschitz continuous, we may assume $k(0)=0$.
The proof of Corollary~\ref{cor:tangent} applies to $W_k$ with
\[
 \ell_{W_k}(t,x)=-D_u(\LL_t^u W_k(t,x))\big|_{u=\widehat u(t,x)},
\]
since the running term is Lipschitz continuous and vanishes at $t$.

\emph{Step 1. Analytic data in dimension two.}
Let $U=[0,1]^2$, $e_1=(1,0)^\top$ and
\begin{equation}\label{eq:single-data}
 \begin{aligned}
 \alpha(v)&=\epsilon(1+v^2)^{-1},&
 \varphi(v)&=\int_0^v\bigl(2+\sin(\log(1+l^2))\bigr)\,dl,\\
 S&=\begin{pmatrix}2&1\\1&2\end{pmatrix},&
 b&=0,\qquad H=0,\qquad a=(1+\alpha(x_1)u_1)I_2,\\
 \sigma&=(2a)^{1/2},&
 \ell(x,u)&=\tfrac12u^\top S u-\sin x_1\,u_1-\sin x_2\,u_2+\cos\varphi(x_1).
 \end{aligned}
\end{equation}
For $0<\epsilon\leq1$ these analytic data satisfy Assumptions~\ref{ass:data} and~\ref{ass:selector} since the positive order derivatives of $\varphi$ are bounded, the diffusion is uniformly elliptic and $S\geq I_2$.
For $s_m=2\pi m$, $y_m=s_me_1$, $m\geq1$, consider the control gradient at zero
\[
 \beta(t,x)=-(\sin x_1,\sin x_2)^\top+\alpha(x_1)\Delta V(t,x)e_1 .
\]
By~\eqref{eq:target-bound}, $\beta(t,y_m+\cdot)\to-(\sin x_1,\sin x_2)^\top$ locally in $C^1$.
Thus for large $m$ there is a unique zero $x_m=y_m+o(1)$ in a fixed small ball about $y_m$, with $B_m=D_x\beta(t,x_m)\to-I_2$.
At $x_m$ both lower constraints are weakly active, $A_0=I_2$ and the tangent is $\mathcal P_S(B_m\,\cdot)$ by~\eqref{eq:weak-tangent}.
Put $\alpha_m=\alpha((x_m)_1)$.
By Lemma~\ref{lem:two-rays} choose $|e|=1$ and $N\in\Ssym^2$ with $2N:\mathcal T(I_2,S,-I_2;e_1)[e]=1$.
Since $\ell_{W_k}=-\alpha_m\Delta W_k(t,x_m)e_1$, Corollary~\ref{cor:tangent} gives
\begin{equation}\label{eq:discount-log}
 L_m:=\lim_{r\downarrow0}\frac{N:\Delta_{re}D^2W_k(t,x_m)}
          {\alpha_m r\log(1/r)}
 =2N:\mathcal T(I_2,S,B_m;e_1)[e]\,\Delta W_k(t,x_m).
\end{equation}
Since $B_m\to-I_2$ and $D^2W_k$ is bounded, $L_m=\Delta W_k(t,x_m)+o(1)$ as $m\to\infty$.

\emph{Step 2. Limits of the translated data.}
The choice of $\varphi$ allows us to vary the frequency and phase independently in the limit.
More precisely, the limit set of $(\varphi'(s_m),e^{i\varphi(s_m)})$ is $[1,3]\times\{z\in\mathbb C:|z|=1\}$.
Indeed $\log(1+s_m^2)$ increases to infinity with increments tending to zero, giving every limiting frequency $\lambda\in[1,3]$.
For irrational $\lambda$ take a subsequence with limiting phase $e^{i\theta}$.
Replacing $m$ by $m+j$ for any fixed integer $j$ leaves the frequency unchanged and gives phase $e^{i(\theta+2\pi j\lambda)}$ since $\varphi''(v)\to0$.
Density of these phases and closedness give the assertion.

Along any subsequence with limit $(\lambda,e^{i\theta})$, the translated data converge locally in $C^\infty$ to those with $a=I_2$ and $\cos\varphi(x_1)$ replaced by $\cos(\lambda x_1+\theta)$, since $\varphi^{(j)}(v)\to0$ for $j\geq2$.
In the limit only the first three terms of $\ell$ enter the minimization.
Denote their minimum by $F_0(x)$.
By Theorem~\ref{thm:main}(iii) the translated feedbacks converge locally uniformly with common Lipschitz bounds.
The Schauder estimate, local compactness and uniqueness in~\eqref{eq:k-equation} give local convergence of the jets of $W_k$.
Thus $x_m-y_m\to0$,~\eqref{eq:discount-log} and the heat representation give
\begin{equation}\label{eq:discount-test}
 \begin{aligned}
 \lim_m L_m&=C_k-\lambda^2\cos\theta
              \int_0^h k(l)e^{-\lambda^2l}\,dl,\\
 C_k&=\int_0^h k(l)\Delta P_l^{I_2}F_0(0)\,dl .
 \end{aligned}
\end{equation}
Here $DF_0$ is Lipschitz continuous by Lemma~\ref{lem:envelope}.
Subtracting the limits for $\theta=0,\pi$ determines the Laplace transform of $k$ on $[1,9]$.
In particular,
\[
 \limsup_{m\to\infty}L_m-\liminf_{m\to\infty}L_m
 =2\max_{1\leq\lambda\leq3}\lambda^2
       \left|\int_0^h k(l)e^{-\lambda^2 l}\,dl\right| .
\]
If this is zero, differentiation at an interior point shows that all polynomial moments of $k$ times a positive exponential vanish.
Hence $k=0$ by polynomial approximation.
For $k\ne0$, infinitely many $L_m$ are nonzero.
Since $\alpha_m>0$, the order $r\log(1/r)$ is attained at every such point.
This proves~\eqref{eq:kernel-k} for $n=2$.
Independent Brownian coordinates give the same conclusion for $n>2$.

\emph{Step 3. A test in every neighborhood of the origin.}
The preceding sequence escapes to infinity.
In dimension three we can arrange for the observation points to converge to the origin by introducing an additional variable.
Let $x=(y,w,z)\in\R^3$, retain $S,U$ from~\eqref{eq:single-data} and set
\[
 \begin{aligned}
 \psi_0(w)&=w e^{-w^2},\qquad \chi_2(w)=e^{-1/w^2}\sin(1/w)\ (w\ne0),\qquad \chi_2(0)=0,\\
 a&=\diag(1,1,1+\epsilon u_1\sin z),\qquad
 b=(0,0,-\epsilon u_1\cos z)^\top,\qquad \sigma=(2a)^{1/2},\\
 \ell(x,u)&=\tfrac12u^\top S u-\sin y\,u_1-\chi_2(w)u_2+\psi_0(w)\sin z,\qquad H=0,
 \end{aligned}
\]
where $0<\epsilon<1/2$. Both standing assumptions hold. Since $\LL^u\sin z=-\sin z-\epsilon u_1$, put
\[
 R(\tau,s,w)=\int_0^{T-s}\mathcal D(\tau,s+l)e^{-l}P_l^1 \psi_0(w)\,dl .
\]
Then $\Theta(\tau,s,x)=R(\tau,s,w)\sin z+w_0(\tau,s,y,w)$, where $\widehat u$ minimizes
\[
 \tfrac12u^\top S u-(\sin y+\epsilon R(s,s,w))u_1-\chi_2(w)u_2
\]
over $U$, and $w_0$ solves the backward heat equation in $(y,w)$ with zero terminal data and running cost
\[
 \mathcal D(\tau,s)\bigl[\tfrac12\widehat u^\top S\widehat u
 -\sin y\,\widehat u_1-\chi_2(w)\widehat u_2\bigr]
 -\epsilon R(\tau,s,w)\widehat u_1 .
\]
Indeed, this minimizer is Lipschitz continuous and independent of $z$.
Since $R_s+R_{ww}-R=-\mathcal D(\tau,s)\psi_0(w)$, substitution gives~\eqref{eq:ehjb}.
At time $t$ the coefficient of $\sin z$ in $W_k$ is obtained by replacing $\mathcal D(\tau,t+l)$ by $k(l)$ in $R(\tau,t,w)$.

Now $R(t,t,0)=0$ by oddness. For $w_m=1/(m\pi)$ and all large $m$ the two lower constraints are weakly active at
\[
 p_m=\bigl(-\arcsin(\epsilon R(t,t,w_m)),w_m,0\bigr)\longrightarrow0.
\]
The two rows of the derivative of the control gradient are independent since $\chi_2'(w_m)\ne0$ and the cosine of the first coordinate is nonzero.
Gaussian convolution of $\psi_0$ gives
\[
 \ell_{W_k}(t,p_m)=\epsilon w_m e_1\int_0^h
 \frac{k(l)e^{-l}}{(1+4l)^{3/2}}\exp\!\left(-\frac{w_m^2}{1+4l}\right)\,dl .
\]
By Corollary~\ref{cor:tangent} and Lemma~\ref{lem:two-rays}, the logarithmic coefficient vanishes precisely when this integral vanishes.
The integral is analytic in $w_m^2$.
If zero on an infinite subsequence, all its derivatives at zero vanish.
Thus $k(l)e^{-l}(1+4l)^{-3/2}$ is orthogonal to all polynomials in $(1+4l)^{-1}$, dense in $C[0,h]$.
Hence $k=0$.
For $k\ne0$ the logarithmic order therefore occurs for all large $m$.
Adjoining independent Brownian coordinates gives the same conclusion for $n>3$.

Adding an independent coordinate $y_2$ with generator $\partial_{y_2y_2}$ and replacing $\chi_2(w)$ by $\sin y_2$ gives analytic data in dimension four.
Take $y_2=0$ at the same points and use the independent directions $y,y_2$.

\emph{Step 4. The evaluation Hessian and the diagonal source.}
For $\tau<t$ take $k(l)=\mathcal D(\tau,t+l)$ in~\eqref{eq:kernel-k}.
Then $W_k(t,\cdot)=\Theta(\tau,t,\cdot)$, and subtracting $k(0)d_t$ gives exactly~\eqref{eq:weight-defect}.
Thus failure of~\eqref{eq:discount-mult} gives the claimed increments.
Taking $k(l)=\partial_1\mathcal D(t,t+l)$ gives $W_k(t,\cdot)=q(t,\cdot)$ by~\eqref{eq:Z}, hence
\[
 D^2q(t,\cdot)\text{ is Lipschitz continuous}
 \quad\Longleftrightarrow\quad
 \partial_1\mathcal D(t,s)=\partial_1\mathcal D(t,t)\mathcal D(t,s),\quad t\leq s\leq T .
\]
If this holds for every $t$, integration in the first variable using $\mathcal D(s,s)=1$ gives the representation in Remark~\ref{rem:exponential}.
For stationary discounts the condition at $t=0$ is $d'=d'(0)d$ on $[0,T]$.
For $d\notin\mathcal E$ the same construction gives increments of order $r\log(1/r)$ for $D^2q(0,\cdot)$.
Together with Remark~\ref{rem:exponential} this proves~\eqref{eq:one-slice}.
\end{proof}

\begin{remark}[A bounded observation set in dimension two]
In~\eqref{eq:single-data} one can fix $\epsilon>0$ so that for every closed ball $K$ and every $\tau<t<T$ there are smooth positive strictly decreasing discounts arbitrarily close to $d_0(s)=e^{-s}$ in $C^\infty[0,T]$ for which~\eqref{eq:discount-mult} fails, although $D^2\Theta(\tau,t,\cdot)$ is Lipschitz continuous on $K$.

Let $V_0$ be the solution for $d_0$.
By~\eqref{eq:target-bound} choose $\epsilon$ independently of $K,\tau,t$ with $\|\alpha\Delta V_0\|_\infty+\|D(\alpha\Delta V_0)\|_\infty<1/4$.
The control derivative at each upper face is strictly positive.
When both lower constraints are weakly active, $\sin x_2=0$, $|\sin x_1|\leq1/4$ and $D_x\beta$ is invertible.
Hence at time $t$ there are only finitely many such points $p_1,\ldots,p_N$ in $K$.

Put $\rho=t-\tau$, $h=T-t$ and $d=d_0+\varepsilon k$ with $k\in C_c^\infty((\max\{\rho,h\},\rho+h))$.
For small $|\varepsilon|$ this discount is positive and strictly decreasing.
Since $d=d_0$ on $[0,h]$, uniqueness gives the same diagonal value and feedback on $[t,T]$.
Also $D_\rho(l)=\varepsilon k(\rho+l)$.
By~\eqref{eq:discount-W} the vector $(\Delta W(t,p_i))_{i=1}^N$ is linear in $\varepsilon k$.
Choose $k\ne0$ in the kernel of this finite dimensional map and take $\varepsilon\ne0$.

At each $p_i$ the vector~\eqref{eq:ell-w} for the evaluation slice vanishes.
It is $C^\eta$ in space, so its contribution to~\eqref{eq:criterion-tensor} for lags from $|x-p_i|^2$ to $h$ is bounded near $p_i$ by $C|x-p_i|^\eta\log(h/|x-p_i|^2)$, with value zero at $p_i$.
For shorter lags use Step~4 of Proposition~\ref{prop:local-loss} and invertibility of $D_x\beta(t,p_i)$.
Elsewhere at most one constraint is weakly active.
A finite cover and Proposition~\ref{thm:criterion} give the Lipschitz bound on $K$, while~\eqref{eq:discount-test} gives logarithmic loss outside $K$.
\end{remark}

\subsection{The one-dimensional endpoint}\label{sec:one-dim}

By Corollary~\ref{cor:box}, the logarithmic loss in space disappears in dimension one.
Two questions remain.
Can we differentiate the spatial Hessian once more at every point?
Does the improved spatial regularity imply Lipschitz continuity in time?
The following examples give negative answers to both questions.
\begin{proposition}\label{prop:one}
Let $0\leq\tau_0<t_0<T$.
In one state dimension with $U=[0,1]$ there are data satisfying the standing assumptions for which $V_{xxx}(t_0,\cdot)$ and $\Theta_{xx}(\tau_0,t_0,\cdot)$ are Lipschitz but fail to be differentiable at the same point.
For a second choice of data the time increments of $\Theta_{xx}(\tau_0,\cdot,0)$ and $\Theta_t(\tau_0,\cdot,0)$ at $t_0$ have exact order $\delta\log(1/\delta)$.
\end{proposition}
\begin{proof}
\emph{Step 1. A spatial corner with controlled diffusion.}
Use the scalar version of Proposition~\ref{prop:two}, namely
\[
 a=1+\epsilon u,\quad b=0,\quad h=0,\quad
 g=\tfrac12u^2-\zeta(x)u+(e^{t-\tau}-1)u,
\]
with $\zeta(x)=x$ near zero and a smooth bounded cutoff elsewhere.
In both steps use $\sigma=\sqrt{2a}$.
Then $\widehat u=\Pi_{[0,1]}(\zeta-\epsilon V_{xx})$.
At the point $x_\epsilon=\epsilon V_{xx}(t_0,x_\epsilon)$ near zero, obtained by the same contraction, the left and right derivatives of $\widehat u(t_0,\cdot)$ are $0$ and $1-\epsilon V_{xxx}(t_0,x_\epsilon)>0$.

For $w=V_x$ or $w=\Theta(\tau_0)$, $w_t(t_0,\cdot)$ is continuously differentiable near $x_\epsilon$.
Indeed, the time quotients in Step~4 of Lemma~\ref{lem:endpoint-linear}, divided by $\delta$, are bounded and solve linear equations with uniformly bounded continuous sources.
The first estimate in (E3) with a single control gives a uniform interior $W^{1,2}_p$ bound for $p>n+2$.
Parabolic Sobolev embedding and compactness give the assertion.
At fixed control the remaining coefficients and sources in~\eqref{eq:linear-lip} are differentiable in space.
Hence the right derivative of $w_{xx}=(f-w_t)/a$ minus the left derivative at $x_\epsilon$ is
\[
 \ell_w(t_0,x_\epsilon)\bigl(1-\epsilon V_{xxx}(t_0,x_\epsilon)\bigr)
\]
because $a=1$ there.
The two factors $\ell_w$ in~\eqref{eq:ell-w} are $1+O(\epsilon)$ and $-(e^{t_0-\tau_0}-1)+O(\epsilon)$ respectively.
This proves the first assertion.

\emph{Step 2. A logarithmic time increment.}
Take $a=1$, $b=h=0$ and replace $\zeta(x)$ by a smooth bounded $\zeta(t,x)$ equal to $t-t_0-x^2$ near $(t_0,0)$.
Then $\widehat u=\Pi_{[0,1]}\zeta$ and locally
\[
 \widehat u=(t-t_0-x^2)_+,\qquad
 g(\tau_0,t,x,\widehat u)=-\tfrac12\widehat u^2+(e^{t-\tau_0}-1)\widehat u .
\]
In the heat potential the contribution of lags $s\geq a_1$ to the Hessian increment is $O(\delta)$ for any small fixed $a_1>0$, by Lipschitz continuity in time.
For $s<a_1$ extend the local formula to the whole line.
The error in the increment is $O(\delta)$ since the difference vanishes near zero, has time increment $O(\delta)$ and the differentiated kernel has Gaussian decay.

Let $p_1$ be the one-dimensional heat kernel at unit time. Scaling at the point $x=0$ gives, for $s>0$,
\[
 \partial_{xx}P_s[(s+\delta-y^2)_+](0)
   =Q(\delta/s),\qquad Q(v)=\int_{\R}p_1''(y)(1+v-y^2)_+\,dy .
\]
Subtracting $1+v$ inside the convolution shows that $Q$ is bounded on $[0,\infty)$.
It is smooth near zero with $Q'(0)=2p_1'(1)\ne0$.
For the squared positive part we obtain $sQ_2(\delta/s)$, $Q_2'=2Q$.
Thus its increment and the change in the exponential coefficient contribute $O(\delta)$.
Splitting at $s=\delta$ and expanding $Q$ on $[0,1]$ give
\[
 \int_0^{a_1}\bigl(Q(\delta/s)-Q(0)\bigr)\,ds
      =Q'(0)\delta\log(1/\delta)+O(\delta).
\]
Replacing $e^{t_0+s-\tau_0}-1$ by $e^{t_0-\tau_0}-1$ here costs $O(\delta)$ since $|Q(\delta/s)-Q(0)|\leq C\min\{1,\delta/s\}$.
This proves the time lower bound for the Hessian.
The evaluation equation gives the same order for $\Theta_t$, since the running cost is Lipschitz in time.
\end{proof}

\fi 

\appendix

\section{Auxiliary Parabolic Estimates}\label{sec:scalar}

We collect here the parabolic estimates used in the proof of Theorem~\ref{thm:main}.
Two uniformity issues arise.
First, the estimate for the derivative with respect to $\tau$ must be independent of the modulus of continuity of the feedback.
Second, the time interval $[\tau,T]$ shrinks to a point as $\tau$ increases to $T$.
We therefore keep track of the dependence of the constants on the coefficients and on the length of the time interval.

\subsection{Preliminaries}\label{subsec:external}
For terminal time $S$, write $\bar z(s,x)=z(S-s,x)$ and reverse the coefficients in the same way. In forward time put
\[
 \rho((s,x),(s',y))=|s-s'|^{1/2}+|x-y|,\qquad
 Q_R(s_0,x_0)=(s_0-R^2,s_0]\times B_R(x_0).
\]
On a cylinder $Q$ restrict the norms of Section~\ref{sec:norms} to $Q$ and write
\[
 \|w\|_{W^{1,2}_p(Q)}
 =\|w\|_{L^p(Q)}+\|w_s\|_{L^p(Q)}
   +\|Dw\|_{L^p(Q)}+\|D^2w\|_{L^p(Q)},
\]
where the derivatives are distributional.
Write $[z]_{\gamma;Q}$ for the H\"older seminorm with respect to $\rho$.
Splitting an increment at $(s',x)$ gives
\[
 \max\{[z]_{t;\gamma/2},[z]_{x;\gamma}\}
 \leq[z]_{\gamma;Q}\leq[z]_{t;\gamma/2}+[z]_{x;\gamma}.
\]
We use the following results with common ellipticity bounds $\lambda I\leq A^u\leq\Lambda I$ and moduli of continuity taken with respect to $\rho$.
\begin{enumerate}[label=(E\arabic*),leftmargin=2.7em]
\item \emph{Krylov--Safonov estimate}~\cite{KS}.
Suppose $A,B,f$ are bounded and measurable on $Q_R$, $0<R\leq1$, and $\lambda I\leq A\leq\Lambda I$.
Every bounded classical solution of
$z_s-\tr(AD^2z)-B\cdot Dz=f$ satisfies
\[
 [z]_{\beta_0;Q_{R/2}}
 \leq CR^{-\beta_0}
       \bigl(\operatorname{osc}_{Q_R}z+R^2\|f\|_{L^\infty(Q_R)}\bigr),
\]
where $\beta_0\in(0,1)$ and $C$ depend only on $n,\lambda,\Lambda$ and $\|B\|_\infty$.
Thus no continuity modulus of the feedback enters the estimate.
See Appendix~\ref{subsec:rough} for the extension to $T$.

\item \emph{Interior linear Schauder estimate}~\cite[Chapter IV]{Lieb}.
Let $0<\eta<1$, $Q=(s_1,s_2]\times B_R(x_0)$, and
$Q'=(s_1',s_2]\times B_{R'}(x_0)$, where $s_1<s_1'<s_2$ and $R'<R$.
If $A,B,f\in\Y\eta(Q)$ and $\lambda I\leq A\leq\Lambda I$, every
bounded classical solution of $z_s-\tr(AD^2z)-B\cdot Dz=f$ satisfies
\[
 \|z\|_{\X\eta(Q')}
 \leq C\bigl(\|z\|_{L^\infty(Q)}+\|f\|_{\Y\eta(Q)}\bigr).
\]
Here the constant depends only on the cylinders, $n,\eta$, the ellipticity constants and the $\Y\eta$ norms of $A,B$.
The estimate applies up to the top of the forward cylinder by continuity.

For the Cauchy problem with bounded coefficients we use the whole-space estimate of Krylov and Priola~\cite[Theorem 2.8 and Remark 2.9 in the preprint]{KryPri}.
It gives a solution in the integrated sense in time with a uniform spatial $C_b^{2+\eta}$ bound.
See Appendix~\ref{subsec:linear} for the parabolic estimate.

\item \emph{Interior Bellman estimates}~\cite[Theorems 5.1--5.2]{Mou}. See also~\cite[Chapter XIV]{Lieb} and~\cite{WangI,WangII}.
On a bounded open cylinder $Q$, let $w$ be a bounded continuous viscosity solution of
\[
 w_s=\inf_{u\in U}
 \{\tr(A^uD^2w)+b^u\cdot Dw+c^u\},
 \qquad A^u=\tfrac12\sigma^u(\sigma^u)^\top.
\]
Assume uniform ellipticity, a common bound for $b^u$ and a common modulus of continuity for $\sigma^u,b^u,c^u$.
For every $p>n+2$ and $Q'\Subset Q$,
\[
 \|w\|_{W^{1,2}_p(Q')}
 \leq C\left(\|w\|_{L^\infty(Q)}
          +\left\|\sup_{u\in U}|c^u|\right\|_{L^p(Q)}\right).
\]
Here $C$ depends on the cylinders, $p,n,\lambda,\Lambda$, the drift bound and a common continuity modulus for $\sigma^u$.

When $b^u=0$, there is an exponent threshold $\bar\gamma\in(0,1)$ such that, for $0<\gamma<\bar\gamma$ and common $\Y\gamma$ bounds for $A^u,c^u$,
\[
 \|w\|_{\X\gamma(Q')}
 \leq C\left(\|w\|_{L^\infty(Q)}
              +\sup_{u\in U}\|c^u\|_{\Y\gamma(Q)}\right).
\]
Here $C$ depends on the cylinders, $n,\gamma$, ellipticity and the common $\Y\gamma$ bound for $A^u$.
We apply~\cite{Mou} after reversing time, with zero zeroth order coefficient and ellipticity bounds $2\lambda,2\Lambda$ for $\sigma^u(\sigma^u)^\top$.
Bound the boundary supremum by the supremum on a slightly larger interior cylinder.
Both estimates allow infinite $U$.
Appendix~\ref{subsec:bellman} uses the first to include $b^u\cdot Dw$ in the source of the second.

\item \emph{Viscosity comparison and Perron's method}~\cite[Sections 4, 5.D, 6 and 8]{CIL}.
Consider
\[
 \begin{cases}
 w_s-H(s,x,Dw,D^2w)=0\quad\hbox{on }(0,L]\times\R^n,\\
 w(0,\cdot)=\phi,
 \end{cases}
\]
where $H$ is continuous, nondecreasing in its matrix argument, and satisfies
\[
 \begin{aligned}
 |H(s,x,p,P)-H(s,x,q,P)|&\leq K|p-q|,\\
 H(s,x,p,P+N)-H(s,x,p,P)&\leq\Lambda\tr N\quad(N\geq0).
 \end{aligned}
\]
The spatial structure condition is
\[
 H\left(s,x,\frac{x-y}{\delta},X\right)
 -H\left(s,y,\frac{x-y}{\delta},Y\right)
 \leq\omega_H\left(\frac{|x-y|^2}{\delta}+|x-y|\right)
\]
whenever $\delta>0$ and
\[
 \begin{pmatrix}X&0\\0&-Y\end{pmatrix}
 \leq\frac3\delta\begin{pmatrix}I&-I\\-I&I\end{pmatrix},
\]
for a modulus $\omega_H$ with $\omega_H(0+)=0$.
Then bounded upper semicontinuous subsolutions and bounded lower semicontinuous supersolutions are ordered if their initial values are ordered.
Given bounded continuous sub- and supersolutions attaining $\phi$, Perron's method yields the unique bounded continuous viscosity solution.
See Appendix~\ref{subsec:bellman} for the whole-space Bellman equation.
\end{enumerate}

\subsection{Whole-space comparison and elementary norm estimates}
\label{subsec:elementary}

\paragraph{Maximum principle on $\R^n$.}
In forward time let $Pz=z_s-\tr(AD^2z)-B\cdot Dz$ with $A,B$ bounded and $A\geq0$.
For $c$ large, $P(e^{cs}\sqrt{1+|x|^2})>0$.
If $z$ is bounded, $Pz\leq0$ and $z(0,\cdot)\leq0$, a positive maximum of $z-\delta e^{cs}\sqrt{1+|x|^2}$ would occur at a finite point and positive time, contradicting the differential inequality.
Let $\delta\downarrow0$.
Applying this to $\pm z-\|\phi\|_\infty-s\|f\|_\infty$ when $Pz=f$, $z(0,\cdot)=\phi$, gives
\begin{equation}\label{eq:whole-space-sup}
 \|z(s,\cdot)\|_\infty
 \leq\|\phi\|_\infty+s\|f\|_\infty.
\end{equation}
For Bellman viscosity solutions we use (E4).

\paragraph{Products and compositions.}\label{rem:data}
Taking differences in each factor gives
\begin{equation}\label{eq:holder-product}
 \|FG\|_{\Y\eta(I)}
 \leq C\|F\|_{\Y\eta(I)}\|G\|_{\Y\eta(I)}.
\end{equation}
For $v\in\Y\eta$, a smooth coefficient $F$ composed with $v$ belongs to $\Y\eta$.
Multiply its extension by a cutoff in $u$ equal to one near $U$ and extend by zero.
The mean value theorem then applies even for nonconvex $U$, with a constant depending on the extension.
Ellipticity is needed only on $U$.
For $v=\chi(t,x,J(t,x))$, $J=(p,P)$, $|p|+|P|\leq R$, integrate along the curves in Lemma~\ref{lem:envelope} to obtain
\[
 \|F(\cdot,v)\|_{\Y\eta(I)}\leq C_R(1+\|J\|_{\Y\eta(I)}),\qquad
 |F(t,x,v_1)-F(t,x,v_2)|\leq C_R|J_1(t,x)-J_2(t,x)|.
\]
These estimates are uniform over the slices with constants depending only on the primitive bounds, $L_R,R$ and $\eta$.

\subsection{An estimate up to the terminal time for measurable coefficients}\label{subsec:rough}
\begin{proof}[Proof of Lemma~\ref{lem:linear-estimates}(i)]
Put $L=S-s$, $r=S-t$, $v(r,x)=z(S-r,x)-\phi(x)$. Then
\[
 \begin{cases}
 v_r-\tr(\bar AD^2v)-\bar B\cdot Dv=F,\qquad
 F=\bar f+\tr(\bar A D^2\phi)+\bar B\cdot D\phi,\\
 v(0,\cdot)=0 .
 \end{cases}
\]
With $K=\|f\|_\infty+C\|\phi\|_{C_b^2}$ we have $\|F\|_\infty\leq K$, so~\eqref{eq:whole-space-sup} gives
\begin{equation}\label{eq:rough-barrier}
 |v(r,x)|\leq Kr,\qquad 0\leq r\leq L.
\end{equation}

Fix $0<\beta<\beta_0$.
For $0\leq r'\leq r$, put $d=\sqrt{r-r'}+|x-y|$ and $R=\frac12\min\{1,\sqrt r\}$.
By~\eqref{eq:rough-barrier} it suffices to take $0<d<1$ and $r>0$.
If $d\leq R/4$, both points lie in $Q_{R/2}(r,x)$ and $\operatorname{osc}_{Q_R(r,x)}v\leq2Kr$.
By (E1) after scaling,
\[
 |v(r,x)-v(r',y)|\leq CR^{-\beta}(2Kr+KR^2)d^\beta\leq C_TKd^\beta.
\]
If $d>R/4$, then $r<64d^2$ for $r\leq1$, and $d>1/8$ otherwise.
In either case~\eqref{eq:rough-barrier} gives the same bound, including $r'=0$.
Adding back $\phi$ proves~\eqref{eq:KS} uniformly in $0<L\leq T$.
\end{proof}

\subsection{Schauder estimates independent of the length of the interval}\label{subsec:linear}
\begin{proof}[Proof of Lemma~\ref{lem:linear-estimates}(ii)]
In backward time put $L=\tr(AD^2)+B\cdot D$ and $K=\|\phi\|_{C_b^{2+\eta}}+\|f\|_{\Y\eta([s,S])}$.
To apply (E2) with positive discount, solve
\[
 \begin{cases}
 v_t+Lv-v=-e^{t-S}f,\\
 v(S,\cdot)=\phi .
 \end{cases}
\]
The coefficients and source are bounded, measurable in time and uniformly $\eta$-H\"older continuous in space, with both source constants bounded by $CK$.
The whole-space result in (E2) gives a continuous solution with spatial $C_b^{2+\eta}$ norm bounded by $CK$ independently of $S-s$.
Returning to $z(t)=e^{S-t}v(t)$ gives
\begin{equation}\label{eq:fixed-linear-estimate}
 \sup_{s\leq t\leq S}\|z(t)\|_{C_b^{2+\eta}}\leq C_T K,\qquad
 z(t',x)-z(t,x)=-\int_t^{t'}(Lz+f)(l,x)\,dl
\end{equation}
for $s\leq t<t'\leq S$.
The integrand has spatial $C_b^\eta$ norm bounded by $C_TK$ by~\eqref{eq:holder-product}.
Hence for $H=z(t')-z(t)$ and $\delta=t'-t$,
$\|H\|_{C_b^\eta}\leq C_TK\delta$ and $\|H\|_{C_b^{2+\eta}}\leq C_TK$.
Centered first and second differences in any unit direction $e$ give
\begin{align*}
 |D_eH(x)|&\leq C_TK\bigl(\delta r^{\eta-1}+r^{1+\eta}\bigr),\\
 |D^2_{ee}H(x)|&\leq C_TK\bigl(\delta r^{\eta-2}+r^\eta\bigr).
\end{align*}
Taking $r=\sqrt\delta$ and polarizing yields the time exponents $(1+\eta)/2$ for $Dz$ and $\eta/2$ for $D^2z$.
Thus $Lz+f\in\Y\eta$ with norm at most $C_TK$.
By~\eqref{eq:fixed-linear-estimate}, $z_t=-Lz-f$ classically with one-sided derivatives at the endpoints.
This proves~\eqref{eq:schauder}.
Uniqueness follows from comparison.
\end{proof}

\subsection{Parameter regularity for a fixed feedback}\label{subsec:parameter}
\begin{lemma}[Fixed-feedback evaluation family]\label{lem:fixed-feedback}
Let Assumption~\ref{ass:data} hold and let $v\in\Y\eta$, $0<\eta<1$, be a $U$-valued feedback.
The solution $\Theta^v$ of~\eqref{eq:Z} for $j=0$ has parameter derivatives of all orders with continuous parabolic jets on $\D\times\R^n$.
For every integer $k\geq0$ and $0\leq j\leq k$, $Z_j^v=\partial_\tau^j\Theta^v$ solves~\eqref{eq:Z} and
\begin{equation}\label{eq:fixed-parameter}
 \partial_\tau^j\mathcal J\Theta^v=\mathcal J Z_j^v,
 \qquad\mathcal J\in\{1,D_x,D_x^2,\partial_t\}.
\end{equation}
Moreover,
\begin{equation}\label{eq:fixed-family-bound}
 \sum_{j=0}^k\norm{\partial_\tau^j\Theta^v}_{\mathfrak X_\eta}
 \leq C_{T,k},
\end{equation}
and, for $0\leq\tau_1<\tau_2<T$,
\begin{equation}\label{eq:parameter-lipschitz}
 \norm{\partial_\tau^j\Theta^v(\tau_2)
             -\partial_\tau^j\Theta^v(\tau_1)}_{\X\eta([\tau_2,T])}
 \leq C_{T,k}|\tau_2-\tau_1|,
 \qquad 0\leq j\leq k.
\end{equation}
The constants depend on $k,\eta,T$, ellipticity, the $\Y\eta$ norms of the composed coefficients and differentiated running costs, and the corresponding $C_b^{2+\eta}$ terminal norms.
Parameter orders through $k$ suffice in~\eqref{eq:fixed-family-bound}, through $k+1$ in~\eqref{eq:parameter-lipschitz}.
The bounds are independent of the slice length.
At the endpoints of $[0,t]$ take one-sided derivatives for $t>0$ and continuous traces at $t=0$.
\end{lemma}
\begin{proof}
For $j\geq0$ denote the solution of~\eqref{eq:Z} with data $g_j=\partial_\tau^jg(\tau,t,x,v(t,x))$, $h_j=\partial_\tau^j h$ by $F_j$, so $F_0=\Theta^v$.
Composition and~\eqref{eq:schauder} give
\[
 \|F_j\|_{\mathfrak X_\eta}\leq C_T\sup_{\tau<T}
 \bigl(\|g_j(\tau)\|_{\Y\eta([\tau,T])}+\|h_j(\tau)\|_{C_b^{2+\eta}}\bigr).
\]
For $\tau_1<\tau_2<T$ the two slices have the same operator on $[\tau_2,T]$.
Their data differ by the integrals of $g_{j+1},h_{j+1}$ from $\tau_1$ to $\tau_2$.
Hence, using data through order $k+2$,
\begin{equation}\label{eq:parameter-comparison}
 \|F_j(\tau_2)-F_j(\tau_1)\|_{\X\eta([\tau_2,T])}
 \leq C_{T,k}|\tau_2-\tau_1|,
 \qquad 0\leq j\leq k+1.
\end{equation}
For $j\leq k$,~\eqref{eq:parameter-comparison} permits integration of $F_{j+1}$ in $\X\eta([\tau_2,T])$.
Its integral solves the equation for $F_j(\tau_2)-F_j(\tau_1)$ with the same terminal data.
Thus by uniqueness
\begin{equation}\label{eq:parameter-jet-integral}
 \mathcal JF_j(\tau_2,t,x)-\mathcal JF_j(\tau_1,t,x)
 =\int_{\tau_1}^{\tau_2}\mathcal JF_{j+1}(r,t,x)\,dr,
 \quad t\geq\tau_2,
 \quad \mathcal J\in\{1,D_x,D_x^2,\partial_t\}.
\end{equation}
Differentiation on $[0,t]$ for $0<t<T$ identifies $F_j=Z_j^v$ and gives~\eqref{eq:fixed-parameter}.
The preceding estimates then give~\eqref{eq:fixed-family-bound} and~\eqref{eq:parameter-lipschitz}, the latter using data only through $k+1$ for $j\leq k$.

For $t\leq s$ and $\tau,\tau'<T$, split the increment at $(\tau,s,y)$.
By the slice estimates and~\eqref{eq:parameter-comparison}, for $j\leq k+1$,
\[
 |\mathcal JF_j(\tau,t,x)-\mathcal JF_j(\tau',s,y)|
 \leq C_{T,k}\bigl(|t-s|^{\eta/2}+|x-y|^\eta+|\tau-\tau'|\bigr).
\]
Thus the jets extend to $(T,T,x)$, with spatial values given by $h_j(T,\cdot)$ and time derivative by~\eqref{eq:Z}.
Letting $\tau_2\uparrow T$ at $t=T$ in~\eqref{eq:parameter-jet-integral} gives the left derivative there.
At $(0,0,x)$ the same continuity gives the trace.
\end{proof}

\subsection{Compactness on the closed time triangle}\label{subsec:compactness}
\begin{proof}[Proof of Lemma~\ref{lem:family-compactness}]
The identity $\partial_\tau\mathcal JF_k=\mathcal JG_k$ gives a common Lipschitz bound in $\tau$ for the four jets.
Splitting increments as in Lemma~\ref{lem:fixed-feedback} gives joint equicontinuity.
By Arzel\`a--Ascoli and a diagonal selection over closed balls the jets converge locally uniformly along a common subsequence.
Passing to the limit in the spatial and temporal integral identities on each nondegenerate slice identifies the limits as the jets of $F$, with boundary values given by continuity.
Passing to individual H\"older quotients gives $\|F\|_{\mathfrak X_\alpha}\leq M$.

On any metric set, $|H(z)-H(z')|\leq\min\{2\varepsilon,Ld(z,z')^\gamma\}$ for $\|H\|_\infty\leq\varepsilon$, $[H]_\gamma\leq L$.
Thus, for $0<\gamma'<\gamma\leq1$,
\begin{equation}\label{eq:metric-interpolation}
 [H]_{\gamma'}\leq
 C\varepsilon^{1-\gamma'/\gamma}L^{\gamma'/\gamma}.
\end{equation}
The constant is independent of the diameter.
Let $\varepsilon_k$ be the largest supremum norm of the jet differences on $\D\times\overline B_R$ and $M_*=2M$.
Apply~\eqref{eq:metric-interpolation} to $D_x^2(F_k-F),(F_k-F)_t$ in space and time, and to $D_x(F_k-F)$ in time with exponents $(1+\alpha')/2,(1+\alpha)/2$.
This gives
\begin{equation}\label{eq:uniform-slice-interpolation}
 \begin{split}
 &\sup_{0\leq\tau<T}
  \|F_k(\tau)-F(\tau)\|_{C^{1+\alpha'/2,2+\alpha'}
                         ([\tau,T]\times\overline B_R)}\\
 &\quad\leq C\left[\varepsilon_k
    +\varepsilon_k^{1-\alpha'/\alpha}M_*^{\alpha'/\alpha}
    +\varepsilon_k^{(\alpha-\alpha')/(1+\alpha)}
                        M_*^{(1+\alpha')/(1+\alpha)}\right].
 \end{split}
\end{equation}
Since $\varepsilon_k\to0$, the same subsequence works for all $\alpha'<\alpha$. Omitting $\tau$ gives the last assertion.
\end{proof}

\subsection{Interior and terminal estimates for the Bellman equation}\label{subsec:bellman}

We prove Lemma~\ref{lem:endpoint} in two stages.
First we derive an interior estimate which is independent of the minimizing selector.
We then extend the problem past the initial time in the reversed time variable, so that the same interior estimate applies at the original terminal time.
\paragraph{Structure of the Bellman operator.}
For $z=(t,x)$,~\eqref{eq:bellman-op} gives
\begin{align}
 \lambda\tr N
 &\leq\BB(t,x,p,P+N)-\BB(t,x,p,P)
 \leq\Lambda\tr N,\qquad N\geq0,\label{eq:B-structure1}\\
 |\BB(z,p,P)-\BB(z,p',P)|
 &\leq K|p-p'|,\label{eq:B-structure2}\\
 |\BB(z,p,P)-\BB(z',p,P)|
 &\leq K\rho(z,z')^\beta(1+|p|+|P|).
 \label{eq:B-structure3}
\end{align}
Indeed, the bounds hold for each $u$ with common constants and hence for the minimum.
Also $\BB$ is concave in $(p,P)$ as an infimum of affine functions, and $|\BB(z,0,0)|\leq\|g\|_\infty$.
Only primitive bounds enter here.

\paragraph{Interior regularity in the presence of a drift.}
Consider nested cylinders
\[
 Q_{r_i}=(s_0-r_i^2,s_0+r_i^2)\times B_{r_i}(x_0),
 \qquad 0<r_0<r_1<r_2<r_3,
\]
and a bounded continuous viscosity solution of
\begin{equation}\label{eq:local-bellman-forward}
 w_s=\inf_{u\in U}
       \{\tr(A^uD^2w)+b^u\cdot Dw+c^u\}+f
\end{equation}
on $Q_{r_3}$. Assume uniform ellipticity, common $\Y\beta$ bounds for
$A^u,b^u,c^u,\sigma^u$, with $A^u=\tfrac12\sigma^u(\sigma^u)^\top$, and
$f\in\Y\beta$. Set $d^u=c^u+f$ and choose $p$ with $1-(n+2)/p>\beta$. By (E3),
\begin{align}
 \|w\|_{W^{1,2}_p(Q_{r_2})}
 &\leq C\left(\|w\|_{L^\infty(Q_{r_3})}
       +\left\|\sup_{u\in U}|d^u|\right\|_{L^p(Q_{r_3})}\right)\notag\\
 &\leq C\bigl(1+\|w\|_{L^\infty(Q_{r_3})}
                  +\|f\|_{L^\infty(Q_{r_3})}\bigr).
 \label{eq:bellman-wp}
\end{align}
Parabolic Sobolev embedding~\cite[Chapter VII]{Lieb} gives
\begin{equation}\label{eq:bellman-grad-holder}
 \|Dw\|_{\Y\beta(Q_{r_1})}
 \leq C\|w\|_{W^{1,2}_p(Q_{r_2})}.
\end{equation}
The continuous representative is the classical gradient by the spatial integral identity.
For $k^u=b^u\cdot Dw+c^u+f$,~\eqref{eq:holder-product} yields
\begin{equation}\label{eq:bellman-frozen-source}
 \sup_{u\in U}\|k^u\|_{\Y\beta(Q_{r_1})}
 \leq C\bigl(1+\|w\|_{L^\infty(Q_{r_3})}
                  +\|f\|_{\Y\beta(Q_{r_3})}\bigr).
\end{equation}
Each test function touching $w$ has gradient $Dw$ at the contact point.
Hence $w$ solves $w_s=\inf_u\{\tr(A^uD^2w)+k^u\}$ in the viscosity sense on $Q_{r_1}$.
Choose $0<\alpha<\beta$ below the threshold in (E3).
Its second estimate gives
\begin{align}
 \|w\|_{\X\alpha(Q_{r_0})}
 &\leq C\left(\|w\|_{L^\infty(Q_{r_1})}
                +\sup_{u\in U}\|k^u\|_{\Y\alpha(Q_{r_1})}\right)\notag\\
 &\leq C\bigl(1+\|w\|_{L^\infty(Q_{r_3})}
                  +\|f\|_{\Y\beta(Q_{r_3})}\bigr).
 \label{eq:interior-bellman}
\end{align}
Thus the equation holds pointwise. For $\BB$ the constants use only the primitive bounds and the source.

\medskip\noindent\textbf{The scalar Cauchy problem.}\enspace
In forward time, let $B_+(s,x,p,P)=\BB(T-s,x,p,P)$ and consider
\[
 \begin{cases}
 w_s-B_+(s,x,Dw,D^2w)=f,\\
 w(0,\cdot)=\phi.
 \end{cases}
\]
For matrices $X,Y$ as in (E4), take the trace of the block inequality against $\Sigma\Sigma^\top$, where $\Sigma$ has blocks $\sigma(s,x,u),\sigma(s,y,u)$ in forward time.
Then
\[
 \tr(a(s,x,u)X-a(s,y,u)Y)
 \leq\frac C\delta
       \|\sigma(s,x,u)-\sigma(s,y,u)\|^2
 \leq C\frac{|x-y|^2}{\delta}.
\]
For $p=(x-y)/\delta$ the drift difference has the same bound.
The running cost and $f$ contribute their spatial continuity modulus.
Taking the infimum verifies the structure condition in (E4).
The other conditions follow from~\eqref{eq:B-structure1}--\eqref{eq:B-structure2}.

The penalization $\varepsilon\sqrt{1+|x|^2}$ localizes comparison on $\R^n$ with an $O(\varepsilon)$ error since its first two derivatives are $O(\varepsilon)$.
For $C\geq\|B_+(\cdot,\cdot,D\phi,D^2\phi)+f\|_\infty$, $\phi\pm Cs$ are barriers.
Perron's method and comparison give the unique bounded continuous viscosity solution.

\begin{proof}[Proof of Lemma~\ref{lem:endpoint}]
Write $s=T-t$, $w(s,x)=v(T-s,x)$ and $f(s,x)=-q(T-s,x)$.
Freeze $B_+,f$ at $s=T$ to extend the Cauchy problem to $[0,T+1]$.
Comparison identifies its restriction with $w$.

\emph{Step 1. Extension across $s=0$.}
Since $f(0,x)=-h_\tau(T,x)$, the required initial slope is
\begin{equation}\label{eq:r-terminal}
 r(x)=B_+(0,x,D\phi(x),D^2\phi(x))+f(0,x).
\end{equation}
By~\eqref{eq:B-structure3}, $\|r\|_{C_b^\beta}$ depends only on the primitive bounds and $M$. On $[-1,0]$ solve
\[
 \begin{cases}
 U_s+\Delta U=r(x),&-1\leq s<0,\\
 U(0,x)=0.
 \end{cases}
\]
Lemma~\ref{lem:linear-estimates}(ii) gives a bounded $\X\beta([-1,0])$ norm and $U_s(0,x)=r(x)$. For $s<0$ set
\begin{align}
 \widetilde w(s,x)&=\phi(x)+U(s,x),\label{eq:extension-w}\\
 \widetilde B(s,x,p,P)&=B_+(0,x,p,P),\notag\\
 \widetilde f(s,x)&=\widetilde w_s(s,x)
        -B_+(0,x,D\widetilde w(s,x),D^2\widetilde w(s,x)).
 \label{eq:extension-f}
\end{align}
For $s\geq0$ use $w,B_+,f$.
By~\eqref{eq:B-structure1}--\eqref{eq:B-structure3}, $\widetilde f\in\Y\beta([-1,0])$.
Since $\jett U(0,\cdot)=0$,~\eqref{eq:r-terminal} gives
\[
 \widetilde f(0-,x)=r(x)-B_+(0,x,D\phi,D^2\phi)=f(0,x).
\]
Splitting time increments at zero gives $\widetilde f\in\Y\beta([-1,T+1])$ with norm controlled by $M$ and the primitive bounds.
The frozen coefficients retain their common H\"older bounds.

\emph{Step 2. The equation at $s=0$ and the estimate.}
If $\psi$ touches $\widetilde w$ from above at $(0,x_0)$, restriction to $s\leq0$ gives $\psi_s\leq r(x_0)$ there.
On $s=0$, $D\psi=D\phi$ and $D^2\psi\geq D^2\phi$.
Thus
\[
 \psi_s(0,x_0)-\widetilde B(0,x_0,D\psi,D^2\psi)
 \leq\widetilde f(0,x_0).
\]
A contact from below gives the reverse inequality.
Hence $\widetilde w$ solves the extended equation in the viscosity sense.
By comparison and~\eqref{eq:extension-w},
\[
 \|\widetilde w\|_\infty\leq\|\phi\|_\infty+\|r\|_\infty
       +(T+1)(\|g|_{\diag}\|_\infty+M).
\]
Apply~\eqref{eq:interior-bellman} with $r_i=(i+1)/8$, $0\leq i\leq3$, at each $(s,x)\in[0,T]\times\R^n$.
All these cylinders lie in $(-1,T+1)\times\R^n$, so the bound is uniform.
Nearby points lie in a common smaller cylinder.
For separated points use the supremum bounds on the jets.
Reversing time proves~\eqref{eq:bellman-est} up to both endpoints.
\end{proof}

\end{document}